\documentclass[11pt,reqno]{amsart}

\usepackage{amssymb, amsmath, amsthm}
\usepackage{tikz-cd}
\usepackage[dvipsnames]{xcolor}
\usepackage[pagebackref]{hyperref}
\hypersetup{colorlinks=true, linkcolor=Maroon, citecolor=Green}
\usepackage[alphabetic,lite]{amsrefs}
\usepackage{verbatim}
\usepackage{amscd}   
\usepackage[all]{xy} 
\usepackage{youngtab} 
\usepackage{young} 
\usepackage{ytableau}
\usepackage{tikz}
\usepackage{mathrsfs}
\usepackage{cases}
\usepackage{array}
\usepackage{cellspace}
\usepackage{tabu}
\usepackage{calligra,mathrsfs}
\usepackage{bm}
\usepackage{float}

\DeclareMathOperator{\ShHom}{\mathscr{H}\text{\kern -3pt {\calligra\large om}}\,}

\newcommand{\D}{\mathcal{D}}

\renewcommand{\t}{\underline{t}}

\newcommand{\X}{\mathscr{X}}
\newcommand{\Y}{\mathscr{Y}}

\newcommand{\Z}{\mathscr{Z}}

\newcommand{\GL}{\operatorname{GL}}

\newcommand{\Sym}{\operatorname{Sym}}

\newcommand{\codim}{\operatorname{codim}}

\renewcommand{\det}{\operatorname{det}}

\newcommand{\C}{\mathbb{C}}

\newcommand{\bb}[1]{\mathbb{#1}}

\renewcommand{\rm}[1]{\textrm{#1}}

\def\lra{\longrightarrow}

\newtheorem{introthm}{Theorem}

\newtheorem{theorem}{Theorem}[section]
\newtheorem*{theorem*}{Theorem}
\newtheorem*{problem*}{Problem}
\newtheorem{lemma}[theorem]{Lemma}
\newtheorem{claim}[theorem]{Claim}

\newtheorem{proposition}[theorem]{Proposition}
\newtheorem{corollary}[theorem]{Corollary}
\newtheorem*{corollary*}{Corollary}

\newtheorem*{main-thm*}{Main Theorem}
\newtheorem*{linear-resolutions*}{Theorem on Linear Resolutions}
\newtheorem*{regularity-powers*}{Theorem on Regularity}
\newtheorem*{injectivity-Ext*}{Theorem on Injectivity of Maps of Ext Modules}
\newtheorem*{Kodaira*}{Kodaira Vanishing for Determinantal Thickenings}

\theoremstyle{definition}
\newtheorem{definition}[theorem]{Definition}
\newtheorem*{definition*}{Definition}

\theoremstyle{remark}
\newtheorem{remark}[theorem]{Remark}
\newtheorem*{remark*}{Remark}

\numberwithin{equation}{section}

\newcommand{\RR}{\mathbb{R}}
\newcommand{\CC}{\mathbb{C}}

\newcommand{\ZZ}{\mathbb{Z}}

\newcommand{\cD}{\mathcal{D}}
\newcommand{\cE}{\mathcal{E}}

\newcommand{\cH}{\mathcal{H}}

\newcommand{\cJ}{\mathcal{J}}

\newcommand{\cM}{\mathcal{M}}

\newcommand{\cO}{\mathcal{O}}

\newcommand{\cQ}{\mathcal{Q}}

\newcommand{\cZ}{\mathcal{Z}}

\newcommand{\lsta}{_{*}}

\newcommand{\dual}{^{\vee}}

\DeclareMathOperator{\Gr}{Gr}

\DeclareMathOperator{\SheafHom}{\mathcal{H}om}

\newcommand{\duBois}{\underline{\Omega}}

\DeclareMathOperator{\DR}{DR}

\DeclareMathOperator{\MHM}{MHM}

\author{Hyunsuk Kim}
\address{Department of Mathematics, Imperial College London, London SW7 2AZ, UK}
\email{h.kim2@imperial.ac.uk}

\author{Michael Perlman}
\address{Department of Mathematics, The University of Alabama, Tuscaloosa, AL 35401, USA}
\email{mperlman@ua.edu}

\author{Debaditya Raychaudhury}
\address{Department of Mathematics and Statistics, University of New Mexico, Albuquerque, NM 87131, USA}
\email{draychaudhury@unm.edu}

\thanks{Kim acknowledges the support of the Simons grant \textit{Moduli of Varieties}.}
\thanks{Perlman acknowledges the support of the National Science Foundation under Grant No. DMS-2601624.}

\title{Higher Du Bois singularities for determinantal varieties}

\begin{document}

\begin{abstract}
In this article, we study the Du Bois complexes of generic determinantal varieties. We show that the first Du Bois complex is isomorphic to the sheaf of Kähler differentials, thereby providing the first example of a class of non-local-complete-intersection varieties with this property. We also show that their second Du Bois complex is isomorphic to the sheaf of reflexive differentials, but not isomorphic to the Kähler differentials. Furthermore, we show that the determinantal varieties of rank-at-most-$k$ matrices have non-vanishing higher cohomology of the third Du Bois complex for $k \geq 2$. The proofs compare ordinary and intersection Du Bois complexes of these varieties, an explicit small resolution, and the mixed Hodge module structure on their local cohomology. We also show that the ordinary and symbolic Ext filtrations on their local cohomology modules coincide, contain the Hodge filtration, and agree with the latter through level one.
\end{abstract}

\maketitle

\setcounter{tocdepth}{1}



\section{Introduction}

In recent years, the study of higher Du Bois complexes through Hodge theoretic methods has attracted significant attention, culminating in the rapid developments of the notions of higher Du Bois and higher rational singularities. They have also found important applications in various other topics including moduli theory and algebraic $K$-theory \cite{Park, BPS}. The story began with the foundational papers \cite{MOPW, JKSY, FL} and subsequently extended in \cite{CDM, CDMO,MPLCI} (also see the references therein). In these papers, $p$-Du Bois singularities are defined for local complete intersection (henceforth abbreviated as LCI) varieties $Z$ by requiring quasi-isomorphisms 
\begin{equation}\label{introdef}
    \Omega_Z^k\cong \duBois_Z^k\textrm{ for all }0\leq k\leq p,
\end{equation}
where $\duBois_Z^k$ is the $k$-th Du Bois complex \cite{DB}. It is evident that the definition makes sense not just for LCIs, but for {\it any} variety. However, condition \eqref{introdef} turns out to be very restrictive for non-LCIs when $p\geq 1$. Observing this fact, \cite{SVV} proposed to call the singularities satisfying the above condition {\it strict-$p$-Du Bois singularities}. They also proposed the weaker notion of {\it pre-$p$-Du Bois singularities}, which are defined through the condition that $\duBois_Z^k$ is a sheaf for all $0\leq k\leq p$. It is observed that strict-$0$-Du Bois singularities are the same as the classical Du Bois singularities. Despite recent rapid developments in the theory of higher singularities beyond the LCI case, examples studying the Du Bois complex in terms of these properties are lacking; some classes for which they are studied are quotient singularities \cite{DB}*{\S5}, toric varieties \cite{GNAPGP}*{V.4}, cones \cite{SVV, PopaShen}, symplectic varieties with isolated singularities \cite{tig}, and secant varieties \cite{ORS, CDOR}.

\smallskip

In this article, we carry out a detailed study of the cohomology of the Du Bois complexes of generic determinantal varieties. As a byproduct, we will show that they provide a class of examples of non-LCI varieties with strict-$1$-Du Bois singularities, thereby providing the first examples of such singularities in the literature. We refer to Section \ref{prelimhdb} for preliminaries on higher singularities.

\smallskip

Let us now turn to details. Let $\X=\C^{m\times n}$ be the space of $m\times n$ complex matrices with $m\geq n$, on which we have the natural action of $\operatorname{GL}=\operatorname{GL}_m(\mathbb{C})\times\operatorname{GL}_n(\mathbb{C})$ via row and column operations. 
For $0\leq k\leq n$, write $\Z_k\subseteq \X$ for the determinantal variety of matrices of rank $\leq k$. We set
\begin{equation}
d_k=\dim(\Z_k)=k(m+n-k),\quad c_k=\operatorname{codim}(\Z_k,\X)=(m-k)(n-k).
\end{equation}

It is classically known that these varieties have rational (whence Du Bois) singularities. Moreover, when $1\leq k\leq n-1$, they are never LCI except in the determinantal hypersurface (i.e., when $m=n$ and $k=n-1$) case (see Remark \ref{nonLCI}). Our main result regarding their Du Bois complexes is the following:

\begin{introthm}\label{main1}
Let $1\leq k< n\leq m$, and consider the determinantal variety $\Z_k$.
\begin{enumerate}
    \item \textnormal{(Theorem \ref{1DB})} It has pre-$1$-Du Bois singularities and 
\[
\mathcal{H}^0(\underline{\Omega}^1_{\Z_k})\cong \mathcal{H}^0(I\underline{\Omega}^1_{\Z_k})\cong \Omega^1_{\Z_k}.
\]
In particular, ${\Omega}^1_{\Z_k}$ is reflexive and $\Z_k$ has strict-$1$-Du Bois singularities.
\item \textnormal{(Theorem \ref{thm:db2})} It has pre-$2$-Du Bois singularities and $$\mathcal{H}^0(\underline{\Omega}^2_{\Z_k})\cong \mathcal{H}^0(I\underline{\Omega}^2_{\Z_k})\cong \Omega_{\Z_k}^{[2]}\ncong\Omega_{\Z_k}^2.$$ 
In particular, $\Z_k$ does not have strict-$2$-Du Bois singularities.
\item \textnormal{(Theorem \ref{thm:notpre3})} If $k\geq 2$, then
$\mathcal{H}^1(\underline{\Omega}^3_{\Z_k})\neq0$.
So for $k\geq 2$, $\Z_k$ does not have pre-$3$-Du Bois singularities.
\end{enumerate}
\end{introthm}
Thus, the varieties $\Z_k$ also produce examples of non-LCI varieties with reflexive K\"ahler differentials (in fact the depth of $\Omega_{\Z_k}^1$ is readily provided by \cite[Theorem 14.12]{BV})\footnote{The question of whether there is any non-LCI variety with reflexive K\"ahler differential was discussed (along with the question of the existence of non-LCIs with strict-$1$-Du Bois singularities) in the AIM Workshop ``Higher Du Bois and higher rational singularities'' in October 2024 (see questions related to this in \cite[\href{http://aimpl.org/higherdubois/1/}{AimPL}]{AIM}).}. We note that Theorem \ref{main1}(1) is discovered independently by Chen--Dirks--Olano  in the upcoming  \cite{CDOs} using completely different methods (we have been notified that special cases of this result are observed also by Oliver Li and Haoming Ning). Theorem \ref{main1} also answers a question of Musta\c{t}\u{a}--Popa \cite[Question 5.10]{MP4} in the negative (this question was already answered in the negative in \cite[Example 7.9]{PSV}, but our examples have the additional  feature of being strict-$1$-Du Bois; see Remark \ref{MPQ}). 

\smallskip

In the determinantal hypersurface case (i.e., when $m=n$, $k=n-1$), Theorem \ref{main1}(1) follows from the fact that the minimal exponent $\widetilde{\alpha}_f$ of the generic determinant $f$ is $2$, see \cite[Theorem 1.1]{MOPW}. In this case, the fact that they have pre-$2$-Du Bois singularities can also be seen using the {\it Hodge ideals} \cite{MPhodge}, which were calculated explcitly in \cite{perlmanraicu}, see Remark \ref{mircea} for details. 

\smallskip

The key to the proof of Theorem \ref{main1} is to understand the cohomology table of the intersection Du Bois complex $I\duBois_{\Z_k}^p$ (which should be viewed as a topic of independent interest), and the natural comparison map 
\begin{equation}\label{intromap}
    \duBois_{\Z_k}^p\to I\duBois_{\Z_k}^p.
\end{equation}
The map above can be realized through Saito's theory of mixed Hodge modules which is discussed later. 

\smallskip

Our main result regarding the cohomology table of the intersection Du Bois complex is as follows:

\begin{introthm}[Theorem \ref{diagonal}, Theorem \ref{thm:idb2}]\label{main2} Let $1\leq k< n\leq m$, and consider the variety $\Z_k$. Then:
    \begin{enumerate}
        \item $\mathcal{H}^q(I\underline{\Omega}^p_{\Z_k})=0$ for all $q>p$.
        \item $\cH^q(I\duBois_{\Z_k}^p)=0$ whenever $p+q\geq d_k$
      and $(p,q)\neq(d_k,0)$.
        \item $\mathcal{H}^p(I\underline{\Omega}^{p}_{\Z_k})\neq 0$ if and only if $0\leq p\leq k(n-k)$.
        \item If $k\geq 2$, then $\cH^{1}(I\duBois_{\Z_{k}}^{2})\neq 0$.
\end{enumerate}
\end{introthm}


A visualization of the cohomology tables of the intersection Du Bois and Du Bois complexes of $\Z_k$ is given below (strictly speaking, the diagrams are given when $d_k$ is even). The former follows directly from Theorem \ref{main2}. For the latter, in addition to Theorem \ref{main1}, we also use Steenbrink Vanishing, the ``sliding rule'' (\cite{PSV}*{Proposition F}), and the fact that $\duBois_{\Z_k}^p\cong I\duBois_{\Z_k}^p$ for $p\geq d_k-1$ (see Theorem \ref{dbdiagonal})\footnote{The question about the shape of the cohomology table of the Du Bois complexes was also discussed in \cite[Problem 3.45, \href{http://aimpl.org/higherdubois/3/}{AimPL}]{AIM}. Here we carry this out for determinantal varieties with the hope that it would motivate further research.}:

\begin{figure}[H]
\centering
\definecolor{DBtblInk}{HTML}{152B3C}
\definecolor{DBtblZero}{HTML}{D6EEE3}
\definecolor{DBtblZeroInk}{HTML}{126044}
\definecolor{DBtblNonzero}{HTML}{F7D9DC}
\definecolor{DBtblNonzeroInk}{HTML}{A3293C}
\definecolor{DBtblGrey}{HTML}{EDF0F3}
\definecolor{DBtblDiagonal}{HTML}{345B83}
\newcommand{\DBtblPanel}[1]{%
\pgfmathsetlengthmacro{\DBtblUnit}{\linewidth/13.2}%
\begin{tikzpicture}[x=\DBtblUnit,y=-\DBtblUnit,line join=round,
  every node/.style={font=\fontsize{7}{8}\selectfont}]
  \foreach \DBc in {0,...,10}{
    \foreach \DBr in {0,...,10}{
      \def\DBfill{DBtblGrey}\def\DBentry{}\def\DBink{DBtblInk}
      \ifnum\DBr=0
        \def\DBfill{DBtblNonzero}\def\DBentry{\mathord{\ne}0}\def\DBink{DBtblNonzeroInk}
      \else
        \ifnum#1=0 
          \pgfmathtruncatemacro{\DBzero}{(\DBr>\DBc)||(\DBr+\DBc>=10)}
          \ifnum\DBzero=1
            \def\DBfill{DBtblZero}\def\DBentry{0}\def\DBink{DBtblZeroInk}
          \else
            \ifnum\DBr=\DBc
              \ifnum\DBr<5
                \def\DBfill{DBtblNonzero}\def\DBentry{\mathord{\ne}0}\def\DBink{DBtblNonzeroInk}
              \else
                \def\DBfill{DBtblZero}\def\DBentry{0}\def\DBink{DBtblZeroInk}
              \fi
            \fi
          \fi
          \ifnum\DBc=2
            \ifnum\DBr=1
              \def\DBfill{DBtblNonzero}\def\DBentry{\mathord{\ne}0}\def\DBink{DBtblNonzeroInk}
            \fi
          \fi
          \ifnum\DBc=4
            \ifnum\DBr=4
              \def\DBfill{DBtblNonzero}\def\DBentry{\mathord{\ne}0}\def\DBink{DBtblNonzeroInk}
            \fi
          \fi
        \else 
          \pgfmathtruncatemacro{\DBzero}{(\DBc<=2)||(\DBc>=9)||(\DBr+\DBc>10)}
          \ifnum\DBzero=1
            \def\DBfill{DBtblZero}\def\DBentry{0}\def\DBink{DBtblZeroInk}
          \fi
          \ifnum\DBc=3
            \ifnum\DBr=1
              \def\DBfill{DBtblNonzero}\def\DBentry{\mathord{\ne}0}\def\DBink{DBtblNonzeroInk}
            \fi
            \ifnum\DBr=7
              \def\DBfill{DBtblZero}\def\DBentry{0}\def\DBink{DBtblZeroInk}
            \fi
          \fi
        \fi
      \fi
      \filldraw[fill=\DBfill,draw=white,line width=.45pt]
        (\DBc,\DBr) rectangle ++(1,1);
      \node[text=\DBink] at (\DBc+.5,\DBr+.5) {$\DBentry$};
    }
  }
  \foreach \DBi in {0,...,10}{
    \draw[DBtblDiagonal,line width=.45pt]
      (\DBi+.12,\DBi+.12) rectangle ++(.76,.76);
    \pgfmathtruncatemacro{\DBj}{10-\DBi}
    \draw[DBtblZeroInk,line width=.6pt]
      (\DBi+.045,\DBj+.045) rectangle ++(.91,.91);
  }
  \ifnum#1=0
    \foreach \DBi/\DBlabel in {0/0,1/1,2/2,4/{k(n-k)},9/{d_k-1},10/{d_k}}{
      \ifnum\DBi=3
        \node[overlay,anchor=east] at (-.13,\DBi+.5) {$\DBlabel$};
      \else\ifnum\DBi=4
        \node[overlay,anchor=east] at (-.13,\DBi+.5) {$\DBlabel$};
      \else
        \node[anchor=east] at (-.13,\DBi+.5) {$\DBlabel$};
      \fi\fi
    }
    \foreach \DBi/\DBlabel in {0/0,1/1,2/2,4/{k(n-k)},9/{d_k-1},10/{d_k}}{
      \ifnum\DBi=3
        \node[anchor=south] at (\DBi+.5,-.13) {$\DBlabel$};
      \else
        \node[anchor=south] at (\DBi+.5,-.13) {$\DBlabel$};
      \fi
    }
    \node[anchor=east] at (-.13,3.5) {$\vdots$};
    \node[anchor=south] at (3.5,-.13) {$\cdots$};
    \foreach \DBi in {6,8}{
      \node[anchor=east] at (-.13,\DBi+.5) {$\vdots$};
    }
    \foreach \DBi in {6,8}{
      \node[anchor=south] at (\DBi+.5,-.15) {$\cdots$};
    }
  \else
    \foreach \DBi/\DBlabel in {0/0,1/1,2/2,3/3,7/{d_k-3},8/{d_k-2},9/{d_k-1},10/{d_k}}{
      \node[anchor=east] at (-.13,\DBi+.5) {$\DBlabel$};
    }
    \foreach \DBi/\DBlabel in {0/0,1/1,2/2,3/3,9/{d_k-1},10/{d_k}}{
      \node[anchor=south] at (\DBi+.5,-.13) {$\DBlabel$};
    }
    \node[anchor=east] at (-.13,5.5) {$\vdots$};
    \node[anchor=south] at (5.5,-.15) {$\cdots$};
  \fi
  \node[font=\scriptsize] at (5.5,-1.35) {$p$};
  \node[font=\scriptsize] at (-1.8,5.5) {$q$};
\end{tikzpicture}%
}
\begin{minipage}[t]{.485\linewidth}
\centering
\DBtblPanel{0}
\par\smallskip
{\scriptsize\qquad\qquad\quad\(\mathcal H^q(I\underline\Omega_{Z_k}^{p})\) for $m\geq n>k>1$.\par}
\end{minipage}\hfill
\begin{minipage}[t]{.485\linewidth}
\centering
\DBtblPanel{1}
\par\smallskip
{\scriptsize\qquad\qquad\quad\(\mathcal H^q(\underline\Omega_{Z_k}^{p})\) for $m\geq n>k>1$.\par}
\end{minipage}
\par\medskip
{\fontsize{7}{8}\selectfont
\colorbox{DBtblZero}{\textcolor{DBtblZeroInk}{$\,0\,$}}~vanishing
\quad
\colorbox{DBtblNonzero}{\textcolor{DBtblNonzeroInk}{$\,\ne0\,$}}~nonvanishing
\quad
\colorbox{DBtblGrey}{\strut\hspace{7pt}}~undetermined here
\par\smallskip
\textcolor{DBtblDiagonal}{Main diagonal: $p=q$.}\quad
\textcolor{DBtblZeroInk}{Anti-diagonal: $q=d_k-p$.}
\par}
\ifcsname @captionfont\endcsname
  \expandafter\def\csname @captionfont\endcsname{\normalfont\scriptsize}%
\fi
\ifdefined\captionindent\captionindent=0pt\fi
\caption{Cohomology tables for intersection Du Bois and Du Bois complexes}
\label{fig:determinantal-du-bois-tables}
\end{figure}

\smallskip

The proof of Theorem \ref{main2} exploits an explicit small resolution $f:\Y\to \Z_k$ given by an affine bundle on a Grassmannian that we explain in Section \ref{sec:small}, and Bott's theorem (see Section \ref{prelimBott}). We obtain Theorem \ref{main1} from Theorem \ref{main2} using an inductive argument exploiting the inductive structure of $\Z_k$ that we describe in Section \ref{sec:inductive}. The base case of the induction step is a study of the (intersection) Du Bois complexes of $\Z_1$:

\begin{introthm}[Theorem \ref{Z1}]\label{main3} Assume $n\geq 2$. Then the following statements hold:
\begin{enumerate}
    \item $\Z_1$ has pre-$k$-Du Bois singularities for all $k$.
    \item For any $q>0$, we have $$\mathcal{H}^q(I\underline{\Omega}_{\Z_1}^p)=\begin{cases}
        \mathbb{ C} & \textrm{ if $p=q\leq n-1$},\\
        0 & \textrm{otherwise.}
    \end{cases}$$
    \end{enumerate}
\end{introthm}

In order to analyze \eqref{intromap}, it is necessary to understand the structures of the non-vanishing cohomology pieces of the intersection Du Bois complexes. To this end, we establish isomorphisms:
\begin{equation}\label{intro1}
    \cH^0(I\duBois_{\Z_k}^1)\cong \Omega_{\Z_k}^1,\quad \cH^1(I\duBois_{\Z_k}^1)\cong \mathbb{C}[\Z_{k-1}],
\end{equation}
in the category of $\GL$-equivariant $\C[\X]$-modules, and when $k\geq 2$, we have
\begin{equation}\label{intro2}
\mathcal{H}^0(I\underline{\Omega}^2_{\Z_k})\cong \Omega_{\Z_k}^{[2]},\quad \mathcal{H}^1(I\underline{\Omega}^2_{\Z_k})\cong\mathcal{H}^0(I\underline{\Omega}^1_{\Z_{k-1}}),   
\end{equation}
\begin{equation}\label{intro3}
\mathcal{H}^2(I\underline{\Omega}^2_{\Z_k})=\begin{cases}
\mathbb{C}[\Z_{k-2}] & \textnormal{if $k=n-1$,}\\
\mathbb{C}[\Z_{k-2}]\oplus \mathbb{C}[\Z_{k-1}]   & \textnormal{otherwise.}    
\end{cases}    
\end{equation} 
We refer to Proposition \ref{prop:IDB1} and Theorem \ref{thm:idb2} for \eqref{intro1}, \eqref{intro2} and \eqref{intro3}.
The $\operatorname{GL}$-representation structure of $\mathbb{C}[\Z_k]$ is readily  available in \cite[Chapter 6]{weyman}, and it is straightforward to analyze the $\operatorname{GL}$-representation structure of $\Omega_{\Z_k}^1$ (see \eqref{kahler1form}). Theorem \ref{main2} (and \eqref{intro1}--\eqref{intro3}) follows by  keeping track of the cancellations via Schur's lemma resulting from exact sequences given by filtrations on the exterior power of the relative cotangent sequence of the small resolution of $\Z_k$ mentioned above.  

\smallskip

Finally, we note that our theorems also show that $\Z_k$ does not have pre-$1$-rational singularities (or even $\operatorname{HRH}(\Z_k)=0$ as per \cite{DOR}) for $1\leq k\leq n-1$ (see Remark \ref{dorlevel}).

\smallskip

When $Z\subseteq X$ is LCI of codimension $c$, then the local cohomology module $\cH^q_Z(\cO_X)$ is nonzero if and only if $q=c$. Now, the local cohomology modules are underlying $\mathcal{D}$-modules of mixed Hodge modules, in particular they are equipped with the Hodge filtration $F_{\bullet}$. In addition, the description of local cohomology as the limit \[ \cH^q_Z(\cO_X)= \varinjlim_{p}\cE{\rm xt}^q(\cO_X/\mathcal{J}_Z^{p+1},\cO_X)\]
where $\mathcal{J}_Z$ is the ideal sheaf of $Z\subseteq X$, gives rise to the Ext filtration $E_{\bullet}$ given by
$$E_k\cH_{Z}^q(\cO_X):=\mathrm{Im}\left(\cE\mathrm{xt}^q(\cO_X/\cJ_Z^{k+1},\cO_X)\to \cH_{Z}^q(\cO_X)\right).$$
In the LCI case, it turns out that $F_k\cH_{Z}^c(\cO_X)\subseteq E_k\cH_{Z}^c(\cO_X)$ \cite{MP4}, and moreover $Z$ has (strict-)$p$-Du Bois singularities if and only if $F_k\cH^c_Z(\cO_X)=E_k\cH^c(\cO_X)$ for all $k\leq p$ \cite{CDMO}. This naturally gives rise to the following question of Musta\c{t}\u{a}--Popa \cite[Question 3.5]{MP4}: ``is it the case that $F_k\cH^q_Z(\cO_X)\subseteq E_k\cH^q_Z(\cO_X)$ for all $q,k$ even when $Z$ is not LCI?'' Here we answer the question in the affirmative for generic determinantal varieties. In fact we also consider the {\it symbolic Ext filtration} $E_{(\bullet)}$ defined as   
$$E_{(k)}\cH_{Z}^q(\cO_X):=\mathrm{Im}\left(\cE\mathrm{xt}^q(\cO_X/\cJ_Z^{(k+1)},\cO_X)\to \cH_{Z}^q(\cO_X)\right),$$
where $\cJ_Z^{(k+1)}$ is the symbolic power. Evidently we have that $$E_{(k)}\cH_{Z}^q(\cO_X)\subseteq E_{k}\cH_{Z}^q(\cO_X)\textrm{ for all }q,k.$$

For $\Z_k$, we prove the following result:
\begin{introthm}[Theorem \ref{thm_f}]\label{main4} The following statements hold for all $1\leq k\leq n-1$:
\begin{enumerate}
    \item $F_p\cH_{\Z_k}^q(\mathcal{O}_{\X})\subseteq E_{(p)}\cH_{\Z_k}^q(\mathcal{O}_{\X})=E_p\cH_{\Z_k}^q(\mathcal{O}_{\X})$ for all $p,q$.
    \item $\sup\left\{\ell\mid F_p\cH_{\Z_k}^q(\mathcal{O}_{\X})=E_p\cH_{\Z_k}^q(\mathcal{O}_{\X})\textrm{ for all }q \textrm{ and for all }p\leq \ell\right\}=1$.
\end{enumerate}
\end{introthm}
We note that the containment problem \cite[Question 3.5]{MP4} in its full generality has been answered in the affirmative in \cite{CDOf} very recently (we emphasize that our proof of this in the determinantal case is more direct and independent of their treatment). 

\smallskip

Let us now provide further details of our proof strategy, and in particular the technical details of our analysis of the map \eqref{intromap}.

\subsection*{Details on the strategy of the proofs} We outline our main method to get at the cohomology of $\underline{\Omega}^p_{\Z_k}$, which uses local cohomology and mixed Hodge modules (see Section \ref{prelimMHM}). To begin with, there is a distinguished triangle in $D^b(\operatorname{MHM}(\X))$
\begin{equation}\label{lctriangleIntro}
 \operatorname{IC}^H_{\Z_k}(-c_k)[-c_k] \longrightarrow \mathbb{R}\Gamma_{\Z_k}(\mathcal{O}_{\X}^H)\longrightarrow  Q^{\bullet}\overset{+1}\longrightarrow,
\end{equation}
where $\operatorname{IC}^H_{\Z_k}$ is the intersection cohomology Hodge module, and the cone $Q^{\bullet}$ object measures the defect of $\Z_{k}$ from being a rational homology manifold (see \cite{PP}). The Hodge and weight filtrations on the cohomology of $Q^{\bullet}$ are well-understood by \cites{perlmanraicu,MHMperl}.
For $p\geq 0$, applying the functor $$\mathbb{R}\mathcal{H}om_{\mathcal{O}_{\X}}(\operatorname{Gr}^F_{p-mn}\operatorname{DR}_{\X}(-), \omega_{\X})[p]$$ to (\ref{lctriangleIntro}), we obtain a distinguished triangle in the derived category of coherent sheaves $D^b(\operatorname{Coh}({\X}))$ given by
\begin{equation}
\widetilde{Q}^{\bullet}\longrightarrow \underline{\Omega}^p_{\Z_k}\longrightarrow I\underline{\Omega}^p_{\Z_k}\overset{+1}\lra ,  
\end{equation}
which leads to a long exact sequence of cohomology:
\begin{equation}\label{lesIntro}
0\to \mathcal{H}^0(\widetilde{Q}^{\bullet}) \to \mathcal{H}^0(\underline{\Omega}^p_{\Z_k})\to \mathcal{H}^0 (I\underline{\Omega}^p_{\Z_k})\to  \mathcal{H}^1(\widetilde{Q}^{\bullet}) \to \mathcal{H}^1(\underline{\Omega}^p_{\Z_k})\to \mathcal{H}^1 (I\underline{\Omega}^p_{\Z_k})\to  \cdots
\end{equation}

\noindent The complex $Q^{\bullet}$ is built from extensions of Tate twists of $\operatorname{IC}^H_{\Z_{\ell}}$ for $0\leq \ell< k$, which implies that $\widetilde{Q}^{\bullet}$ is built from extensions of cohomological shifts of modules $I\underline{\Omega}^b_{\Z_{\ell}}$ for $0\leq \ell<k$. Using the long exact sequence (\ref{lesIntro}), we obtain (non-)vanishing of modules $\mathcal{H}^q(\underline{\Omega}^p_{\Z_k})$ from calculations of $\mathcal{H}^a(I\underline{\Omega}^b_{\Z_{\ell}})$ for $0\leq \ell\leq k$ (i.e. Theorem \ref{main2} and \eqref{intro1}--\eqref{intro3}) and the explicit Hodge and weight filtrations of the local cohomology Hodge modules of $\Z_k$ given by \cites{perlmanraicu,MHMperl}.
We obtain representation-theoretic information about the modules $\mathcal{H}^a(I\underline{\Omega}^b_{\Z_{\ell}})$ from two main sources: the first of which is the small resolution of $\Z_{\ell}$ mentioned above, from which we can pass down Hodge-theoretic information using Bott's theorem for Grassmannians. The second strategy uses explicit descriptions of Hodge filtrations on the modules $\operatorname{IC}^H_{\Z_{\ell}}$ \cite{perlmanraicu}, which are related to $I\underline{\Omega}^b_{\Z_{\ell}}$ via the graded de Rham functors. 

Finally, the proof of Theorem \ref{main4} relies on Raicu's study of (symbolic) Ext filtration of local cohomology modules of determinantal varieties \cite{raicu-regcoh}, combining it with the description of the Hodge filtration on them given by \cites{perlmanraicu,MHMperl}. 



\subsection*{Organization}


Section \ref{prelim} is devoted to providing the necessary preliminaries. Here we provide background on representation theory, Bott's theorem on cohomology of bundles on Grassmannians, Saito's theory of mixed Hodge modules, and higher singularities. We also discuss the inductive structure of the generic determinantal varieties, the small resolution, and their local cohomology Hodge modules. Section \ref{sec:Z1} discusses the singularities of $\Z_1$ and proves Theorem \ref{main3}. Section \ref{mainsec:DB1} studies the first (intersection) Du Bois complexes of $\Z_k$. In particular, it contains the proofs of Theorem \ref{main1}(1), and the assertions in Theorem \ref{main2} corresponding to $p=1$ (i.e., about $I\duBois_{\Z_k}^1$). Section \ref{sec:DB2} studies the second (intersection) Du Bois complexes of $\Z_k$ and proves Theorem \ref{main1}(2), and the assertions in Theorem \ref{main2} corresponding to $p=2$. Section \ref{sec:failure3} and Section \ref{sec:DBk} are devoted to proving Theorem \ref{main1}(3), and the remaining assertions of Theorem \ref{main2} respectively. Finally, the proof of Theorem \ref{main4} goes into Section \ref{sec:fil}.

\subsection*{Notation and conventions} We write $\D=\D_{\X}$ for the sheaf of differential operators on $\X$. All $\D$-modules are left $\D$-modules. We write $D_k=\operatorname{IC}_{\Z_k}$ for the intersection homology $\D$-module associated to the trivial local system on $O_k:=\Z_k\setminus \Z_{k-1}$ (see the inductive structure of $\Z_k$ given in Section \ref{sec:inductive}). 

\section{Preliminaries}\label{prelim}

In this section, we provide the background materials necessary to carry out our study.

\subsection{Representation theory}\label{prelimrep} We refer to \cite[Chapter 2]{weyman} for background on
representations of general linear groups and Schur functors.
For $n\geq1$, we write
\[
\mathbb{Z}^n_{\operatorname{dom}}
=
\{\lambda=(\lambda_1,\ldots,\lambda_n)\in\mathbb{Z}^n
\mid \lambda_1\geq\cdots\geq\lambda_n\},
\qquad
\mathcal{P}_n
=
\{\lambda\in\mathbb{Z}^n_{\operatorname{dom}}
\mid \lambda_n\geq0\}.
\]
The elements of $\mathcal{P}_n$ are partitions with at most
$n$ parts. We omit trailing zeros in partitions and identify
$\mathcal{P}_n$ with a subset of $\mathcal{P}_{n+1}$ by
appending a zero. For a dominant weight $\lambda$, we write
$|\lambda|=\lambda_1+\cdots+\lambda_n$. For a partition
$\lambda$, we write $\lambda'$ for its transpose.
Exponents denote repeated entries, for example
$(a^b)=(a,\ldots,a)$ with $b$ entries. Given a partition $\lambda$ and a non-negative integer $t$, let
$\mathcal{P}(\lambda,t,1)$ be the set of partitions obtained from
$\lambda$ by adding one box in one of the first $t$ rows.
Let $\mathcal{P}(\lambda,t,-1)$ be the set of dominant weights
obtained by subtracting one from one of the first $t$ entries of
$\lambda$, after appending zeros if $\lambda$ has fewer than $t$ parts.

Let $V$ be a complex vector space of dimension $n$.
For $\lambda\in\mathbb{Z}^n_{\operatorname{dom}}$, we write
$\mathbb{S}_{\lambda}V$ for the irreducible rational
$\GL(V)$-representation with highest weight $\lambda$.
In particular,
\[
\mathbb{S}_{(a)}V=\operatorname{Sym}^aV,\qquad
\mathbb{S}_{(1^b)}V=\bigwedge^bV,\qquad
\mathbb{S}_{(1^n)}V=\det(V),
\]
where $a\geq0$ and $0\leq b\leq n$.
We use the same notation for Schur functors of vector bundles.
For $\lambda\in\mathbb{Z}^n_{\operatorname{dom}}$, set
\[
\lambda^\vee=(-\lambda_n,\ldots,-\lambda_1).
\]
Then
\[
(\mathbb{S}_{\lambda}V)^*
\cong
\mathbb{S}_{\lambda}(V^*)
\cong
\mathbb{S}_{\lambda^\vee}V.
\]
The scalar matrix $a\operatorname{id}_V$, for $a\in\C^*$,
acts on $\mathbb{S}_{\lambda}V$ by $a^{|\lambda|}$.

For partitions $\lambda\subseteq\mu$, we write
$\mu/\lambda$ for the corresponding skew diagram.
A horizontal strip has at most one box in each column,
and a vertical strip has at most one box in each row. Writing $\operatorname{HS}$ for the set of horizontal strips and $\operatorname{VS}$ for the set of vertical strips, we have Pieri's rule \cite[Corollary 2.3.5]{weyman}
\begin{equation}\label{pieri}
\operatorname{Sym}^dV\otimes \mathbb{S}_{\lambda}V=\bigoplus_{\substack{\mu\in \mathcal{P}_n\\|\mu|=|\lambda|+d\\\mu/\lambda\in \operatorname{HS}}} \mathbb{S}_{\mu}V,\quad \textnormal{and}\quad \bigwedge^dV\otimes \mathbb{S}_{\lambda}V=\bigoplus_{\substack{\mu\in \mathcal{P}_n \\|\mu|=|\lambda|+d\\\mu/\lambda\in \operatorname{VS}}} \mathbb{S}_{\mu}V .   
\end{equation}
The dual version of the Pieri rule can also be obtained by
$$ (\Sym^{d}V)^{\ast} \otimes \bb{S}_{\lambda} V = \Sym^{d} V^{\ast} \otimes \bb{S}_{\lambda\dual} V^{\ast}, \quad \textnormal{and} \quad \bigwedge^{d} V^{\ast} \otimes \bb{S}_{\lambda} V = \bigwedge^{d} V^{\ast} \otimes \bb{S}_{\lambda\dual} V^{\ast} $$
and applying the Pieri rule to $V^{\ast}$, and then dualizing back to get the formula with respect to $V$.
Write $\GL=\GL(V_1)\times\GL(V_2)$ with $\dim(V_1)=m\geq \dim(V_2)=n$.
Its irreducible rational representations are
\[
\mathbb{S}_{\alpha}V_1\otimes\mathbb{S}_{\beta}V_2,
\qquad
\alpha\in\mathbb{Z}^m_{\operatorname{dom}},
\quad
\beta\in\mathbb{Z}^n_{\operatorname{dom}}.
\]
We have the Cauchy formula and the skew Cauchy formula \cite[Theorem 2.3.2]{weyman}
\begin{equation}\label{cauchy}
    \operatorname{Sym}^d(V_1\otimes V_2)=\bigoplus_{\substack{\lambda\in \mathcal{P}_n\\ |\lambda|=d}} \mathbb{S}_{\lambda}V_1\otimes \mathbb{S}_{\lambda}V_2,\quad\textnormal{and}\quad \bigwedge^d(V_1\otimes V_2)=\bigoplus_{\substack{\lambda\in \mathcal{P}_n\\ |\lambda|=d}} \mathbb{S}_{\lambda'}V_1\otimes \mathbb{S}_{\lambda}V_2.
\end{equation}
For a rational $\GL$-representation $M$ and an irreducible
representation $U$, we write
\[
[M:U]=\dim_{\C}\operatorname{Hom}_{\GL}(U,M)
\]
for its multiplicity. When discussing the representation structure of a sheaf
on an affine variety, we mean its space of global sections.

Throughout, we write $V_1$ for a vector space of dimension $m$, and write $V_2$ for a vector space of dimension $n$, with $m\geq n$. We write $\X=V_1^{\ast}\otimes V_2^{\ast}$ for the space of $m\times n$ matrices, whose coordinate ring is 
\begin{equation}
\C[\X]=\Sym(V_1\otimes V_2),
\end{equation}
which can be decomposed via the Cauchy formula. We freely identify quasi-coherent sheaves on $\X$ with modules over $\C[\X]$. For instance, writing $\Z_r\subseteq \X$ for the determinantal variety of matrices with rank $\leq r$, its coordinate ring is (see \cite[Chapter 6]{weyman})
\begin{equation}\label{eq:coordRing}
    \C[\Z_r]=\bigoplus_{\lambda \in \mathcal{P}_r}\mathbb{S}_{\lambda}V_1\otimes \mathbb{S}_{\lambda}V_2.
\end{equation}

\subsection{Grassmannians, tautological bundles, and Bott's theorem}\label{prelimBott} Let $V$ be an $n$-dimensional complex vector space. Given $1\leq k\leq n-1$, we write $\mathbb{G}(k,V)$ for the Grassmannian of $k$-dimensional quotients of $V$. It admits a tautological quotient sheaf $\mathcal{Q}$, which has rank $k$, and a tautological subsheaf $\mathcal{R}$, which has rank $n-k$. These sheaves fit into a short exact sequence
\begin{equation}
0\lra \mathcal{R}\lra \mathcal{O}_{\mathbb{G}(k,V)} \otimes V\lra \mathcal{Q}\lra 0.   
\end{equation}
Let $\lambda=(\lambda_1\geq \cdots \geq \lambda_k)$ and $\mu=(\mu_1\geq \cdots \geq \mu_{n-k})$ be dominant weights. Bott's theorem for Grassmannians is concerned with cohomology of sheaves of the form
\begin{equation}
    \mathbb{S}_{\lambda}(\mathcal{Q})\otimes \mathbb{S}_{\mu}(\mathcal{R}).
\end{equation}
For instance, the cotangent sheaf on the Grassmannian is given by
\begin{equation}\label{cotangent}
\Omega^1_{\mathbb{G}(k,V)}=\mathcal{Q}^{\ast}\otimes \mathcal{R}.    
\end{equation}
We recall Bott's theorem for bundles of this form. We write $\rho=(n-1,n-2,\cdots, 1,0)\in \mathbb{Z}^n$.

\begin{theorem}[{\cite{weyman}*{Corollary 4.1.9}}]\label{bott}
Using notation as above, set
\begin{equation}
\gamma=(\lambda_1,\cdots,\lambda_k,\mu_1,\cdots,\mu_{n-k}).   
\end{equation}
\begin{enumerate}
\item If $\gamma+\rho$ has a repeated entry, then 
\[
H^i(\mathbb{G}(k,V),\mathbb{S}_{\lambda}(\mathcal{Q})\otimes \mathbb{S}_{\mu}(\mathcal{R}))=0,\qquad \textnormal{for all $i\geq 0$.}
\]

\item Otherwise, there is a unique permutation $\sigma\in \mathfrak{S}_n$ that puts $\gamma+\rho$ into strictly decreasing order. Write $\operatorname{sort}(\gamma+\rho)$ for the resulting weight and write $\ell(\sigma)$ for the minimal number of simple transpositions required to express $\sigma$. Then
\[
H^{\ell(\sigma)}(\mathbb{G}(k,V),\mathbb{S}_{\lambda}(\mathcal{Q})\otimes \mathbb{S}_{\mu}(\mathcal{R}))=\mathbb{S}_{\operatorname{sort}(\gamma+\rho)-\rho}V,
\]
and all other cohomology of $\mathbb{S}_{\lambda}(\mathcal{Q})\otimes \mathbb{S}_{\mu}(\mathcal{R})$ vanishes.
\end{enumerate}
\end{theorem}

\subsection{Mixed Hodge modules and local cohomology}\label{prelimMHM} We review some relevant notions from the theory of mixed Hodge modules; we refer to \cite{SaitoMHP, Sai90} for details. Given a smooth variety $X$, Saito's theory allows us to consider the category of mixed Hodge modules $\operatorname{MHM}(X)$ on $X$. Any object $M\in\operatorname{MHM}(X)$ comes equipped with the triple $(\mathcal{M}, F_{\bullet}, W_{\bullet})$ where $\mathcal{M}$ is a regular holonomic $\mathcal{D}_X$-module equipped with a good filtration $F_{\bullet}\mathcal{M}$, and $W_{\bullet}\mathcal{M}$ is a finite filtration by $\mathcal{D}_X$-modules, satisfying various compatibility conditions. The associated de Rham complex is given by
$$\operatorname{DR}_X(M):=\left[\mathcal{M}\xrightarrow{\nabla}\Omega_X^1\otimes_{\mathcal{O}}\mathcal{M}\xrightarrow{\nabla}\cdots\xrightarrow{\nabla}\omega_X\otimes_{\mathcal{O}}\mathcal{M}\right]$$ concentrated in degrees $-\dim X,\cdots, 0$. The filtration $F_{\bullet}$ on $\mathcal{M}$ induces a filtration on the $\operatorname{DR}_X(M)$:
$$F_k\operatorname{DR}_X(M):=\left[F_k\mathcal{M}\to\Omega_X^1\otimes_{\mathcal{O}}F_{k+1}\mathcal{M}\to\cdots\to\omega_X\otimes_{\mathcal{O}}F_{k+\dim X}\mathcal{M}\right]$$ with associated graded in degrees $-\dim X,\cdots,0$ given by $$\Gr_k^F\operatorname{DR}_X(M)=\left[\Gr^F_k\mathcal{M}\to\Omega_X^1\otimes_{\mathcal{O}}\Gr^F_{k+1}\mathcal{M}\to\cdots\to\omega_X\otimes_{\mathcal{O}}\Gr^F_{k+\dim X}\mathcal{M}\right]\in D^b(\operatorname{Coh}(X)).$$
The bounded derived category $D^b(\operatorname{MHM}(X))$ is endowed with the six functor formalism; in particular, given a morphism $f:X\to Y$ between smooth varieties, there are functors $$f_*,f_!:D^b(\operatorname{MHM}(X))\to D^b(\operatorname{MHM}(Y))\textrm{ and }f^*,f^!:D^b(\operatorname{MHM}(Y))\to D^b(\operatorname{MHM}(X)).$$ For an arbitrary variety $Z$, using local embeddings into smooth varieties, one can make sense of the categories $\operatorname{MHM}(Z)$ and $D^b(\operatorname{MHM}(Z))$, the latter of which is also endowed with the six functor formalism. In this case, for any object $M\in D^b(\operatorname{MHM}(Z))$, we have  $\Gr_k^F\operatorname{DR}_Z(M)\in D^b(\operatorname{Coh}(Z))$.

When $X$ is smooth, the constant Hodge module $\mathcal{O}_X^H$ has the underlying $\mathcal{D}_X$-module $\mathcal{O}_X$ that satisfies $$\Gr_0^F(\mathcal{O}_X)=\Gr_{\dim X}^W(\mathcal{O}_X)=\mathcal{O}_X.$$
In general, for an arbitrary variety $Z$, the constant Hodge module $\mathcal{O}_Z^H$ is defined as $\mathcal{O}_Z^H=a_Z^*\mathcal{O}_{\operatorname{pt}}^H[\dim Z]$, where $a_Z:Z\to\left\{\operatorname{pt}\right\}$ is the constant morphism and $\mathcal{O}_{\operatorname{pt}}^H$ is the Hodge module corresponding to the Tate Hodge structure of weight zero. We note that $\cO_{Z}^{H}$ is in general an object in $D^{b}(\MHM(Z))$, the derived category of mixed Hodge modules on $Z$. We also consider the intersection cohomology Hodge module $\operatorname{IC}_Z^H=\Gr_{\dim Z}^W\mathcal{H}^0(\mathcal{O}_Z^H)$. If we choose an embedding $i:Z\hookrightarrow X$ into a smooth variety $X$, the underlying $\mathcal{D}_X$-module of $\operatorname{IC}_Z^H$ is the intersection homology module of Brylinski–Kashiwara \cite[Definition 3.4.1]{htt}. For $k\in \mathbb{Z}$, the $k$-th Tate twist of $\operatorname{IC}_Z^H$, written $\operatorname{IC}_Z^H(k)$, has weight $\dim(Z)-2k$. Its Hodge filtration $F_{\bullet}$ satisfies
\begin{equation}
    F_p(\operatorname{IC}_Z^H(k))=0\textnormal{ for $p<\dim(X)-\dim(Z)+k$},\quad F_{\dim(X)-\dim(Z)+k}(\operatorname{IC}_Z^H(k))\neq 0.
\end{equation}

The following formula will be useful for us in the sequel, and will be used often without any further reference:
\begin{proposition}[\cite{SaitoMHP}*{Lemma 2.3.6}] \label{prop-GrDRProps} Let $f\colon X \to Y$ be a proper morphism between smooth varieties and let $M\in D^b(\operatorname{MHM}(X))$. Then, for any $p\in \ZZ$ there is a quasi-isomorphism
\[ {\Gr}^F_p \operatorname{DR}_Y(f_*(M)) \cong  \mathbb{R}f_* {\Gr}^F_p \operatorname{DR}_X(M).\]
\end{proposition}
Given an embedding $i:Z\hookrightarrow X$ of a variety $Z$ into a smooth variety $X$, the local cohomology modules $\mathcal{H}^q_Z(\mathcal{O}_X)$ are $\mathcal{D}_X$-modules that underlie $\mathcal{H}^q(i_*i^!\mathcal{O}_X^H)$. In particular, they carry the Hodge and the weight filtrations $F_{\bullet}$ and $W_{\bullet}$. Their descriptions for determinantal varieties are studied in \cites{perlmanraicu,MHMperl}, which we recall in Section \ref{PR}.

We remark that the varieties $\Z_k$ admit a prefered embedding to $\X$. Throughout the paper, we will treat various Hodge modules on $\Z_k$ as filtered $\cD_{\X}$-modules supported on $\Z_k$.

\subsection{The (intersection) Du Bois complexes and higher singularities}\label{prelimhdb} In this subsection, we recall some notions of higher singularities for a variety $Z$. The $k$-th Du Bois (resp. intersection Du Bois) complex of $Z$ can be expressed as follows:
$$\underline{\Omega}_Z^k=\Gr_{-k}^F\operatorname{DR}_Z(\mathcal{O}_Z^H)[k-\dim Z]\,\,\left(\textrm{resp. }I\underline{\Omega}_Z^k=\Gr_{-k}^F\operatorname{DR}_Z(\operatorname{IC}_Z^H)[k-\dim Z]\right).$$ Setting $\mathbb{D}_Z(-):=\mathbb{ R}\mathcal{H}\textit{om}_{\mathcal{O}_Z}(-,\omega_Z^{\bullet})[-\dim Z]$, we have natural maps 
\begin{equation}\label{comp}
    \Omega_Z^k\to \underline{\Omega}_Z^k\to I\underline{\Omega}_Z^k\to \mathbb{D}_Z(\underline{\Omega}_Z^{\dim Z-k}).
\end{equation}
Building on and refining \cite{MOPW, JKSY, FL}, \cite{SVV} defines the following:
\begin{definition} Let $p\in\mathbb{N}$.
\begin{enumerate}
    \item The singularities of $Z$ are said to be {\it pre-$p$-Du Bois} if $$\mathcal{H}^i(\underline{\Omega}_Z^k)=0\,\textrm{ for all }\,i\geq 1, 0\leq k\leq p.$$ They are {\it strict-$p$-Du Bois} if the natural maps $\Omega_Z^k\to \underline{\Omega}_Z^k$ are quasi-isomorphisms for all $0\leq k\leq p$.
    \item The singularities of $Z$ are said to be {\it pre-$p$-rational} for $p\in\mathbb{N}$ if $$\mathcal{H}^i(\mathbb{D}_Z(\underline{\Omega}_Z^{\dim Z-k}))=0\,\textrm{ for all }\, i\geq 1,0\leq k\leq p.$$ They are {\it strict-$p$-rational} if the maps $\Omega_Z^k\to \mathbb{D}_Z(\underline{\Omega}_Z^{\dim Z-k})$ are quasi-isomorphisms for all $0\leq k\leq p$.
\end{enumerate}
\end{definition}
It is known that strict-$0$-Du Bois (resp. strict-$0$-rational) singularities are the same as the classical Du Bois (resp. rational) singularities. Moreover, for normal varieties, pre-$p$-rational singularities are pre-$p$-Du Bois. The difference between higher Du Bois and higher rational singularities is encoded in the second map in \eqref{comp} which gives rise to the invariant 
\[
\begin{aligned}
    \operatorname{HRH}(Z) 
     & =\operatorname{sup}\left\{p\mid \underline{\Omega}_Z^k\to \mathbb{D}_Z(\underline{\Omega}_Z^{\dim Z-k})\textrm{ is a quasi isomorphism for all }k\leq p\right\}\\
     & =\operatorname{sup}\left\{p\mid \underline{\Omega}_Z^k\to I\underline{\Omega}_Z^k\textrm{ is a quasi isomorphism for all }k\leq p\right\}
\end{aligned}
\]
studied in \cite{DOR, PP}. The connection between higher singularities and this invariant can be summarized as follows:
\begin{theorem}[\cite{PSV, DOR}]\label{dor}
    Let $Z$ be a normal variety. Its singularities are pre-$p$-rational if and only if they are pre-$p$-Du Bois and $\operatorname{HRH}(Z)\geq p$.
\end{theorem}

\subsection{Inductive structure of determinantal varieties}\label{sec:inductive}We choose coordinates $(x_{i,j})_{1\leq i\leq m, 1\leq j\leq n}$ on the space of matrices $\X$, and we let $\X_1$ denote the open subset of $\X$ defined by non-vanishing of the top left coordinate $x_{1,1}$. By performing row and column operations to eliminate entries in the first row and column of the generic matrix, we obtain an isomorphism:
$$
\X_1\cong \X'\times \C^{m-1}\times \C^{n-1}\times \C^{\ast},
$$
where $\X'$ is isomorphic to the space of matrices $\C^{(m-1)\times (n-1)}$, with coordinates
\begin{equation}\label{newcoord}
x_{i,j}'=x_{i,j}-\frac{x_{i,1}\cdot x_{1,j}}{x_{1,1}}.
\end{equation}
The copy of $\C^{\ast}$ above corresponds to the coordinate $x_{1,1}$, and the spaces $\C^{m-1}$ and $\C^{n-1}$ correspond to the remaining entries of the first column and row of $\X$, respectively.

For $p=0,\cdots ,n-1$, we write $\Z'_p\subseteq \X'$ for the determinantal variety of $(m-1)\times(n-1)$ matrices of rank $\leq p$. For $1\leq p\leq n$ we have
\begin{equation}
\Z_p\cap \X_1 \cong \Z_{p-1}'\times \C^{m-1}\times \C^{n-1}\times \C^{\ast}.    
\end{equation}
Recall that $\Z_p$ has rational (hence Du Bois) singularities.
In the following, we allow $\Z_{-1}=\emptyset$.

\begin{lemma}\label{lem:inductiveSupp}
Let $m\geq n\geq k>l\geq -1$ and $q\geq 1$. 

\begin{enumerate}
    \item If $\operatorname{Supp}(\mathcal{H}^q(\underline{\Omega}^r_{\Z'_{k-1}}))\subseteq \Z'_l$ for all $r \leq p$, then $\operatorname{Supp}(\mathcal{H}^q(\underline{\Omega}^p_{\Z_{k}}))\subseteq \Z_{l+1}$.    
    \item If $\operatorname{Supp}(\mathcal{H}^q(I\underline{\Omega}^r_{\Z'_{k-1}}))\subseteq \Z'_l$ for all $r \leq p$, then $\operatorname{Supp}(\mathcal{H}^q(I\underline{\Omega}^p_{\Z_{k}}))\subseteq \Z_{l+1}$.   

    \item If
$\mathcal{H}^q(\underline{\Omega}^r_{\Z'_{k-1}})\neq0$,
then
$\mathcal{H}^q(\underline{\Omega}^r_{\Z_k})\neq0$.

\item If
$\mathcal{H}^q(I\underline{\Omega}^r_{\Z'_{k-1}})\neq0$,
then
$\mathcal{H}^q(I\underline{\Omega}^r_{\Z_k})\neq0$.
\end{enumerate}
\end{lemma}

\begin{proof}
It is enough to verify this outside of the origin. As in the inductive step, $\Z_{k} \setminus \{ 0\}$ is covered by affine open sets isomorphic to $\Z_{k-1}'\times Y$ where $Y=\C^{m-1}\times \C^{n-1}\times \C^{\ast}$, such that the locus $\Z_{l} \subset \Z_{k}$ corresponds to $\Z'_{l-1} \subset \Z'_{k-1}$. Note that
$$ \duBois_{\Z'_{k-1} \times Y}^{p} \simeq \bigoplus_{r+ s = p} \duBois_{\Z'_{k-1}}^{r} \boxtimes \Omega_{Y}^{s},$$ and consequently 
\begin{equation}\label{restricted}
\cH^q(\duBois_{\Z'_{k-1} \times Y}^{p}) \simeq \bigoplus_{r+ s = p} \cH^q(\duBois_{\Z'_{k-1}}^{r}) \boxtimes \Omega_{Y}^{s}
\end{equation}
since $Y$ is smooth. Since $\operatorname{Supp}(\mathcal{H}^q(\underline{\Omega}^r_{\Z'_{k-1}}))\subseteq \Z'_l$ by assumption, we have $\operatorname{Supp}(\mathcal{H}^q(\underline{\Omega}^p_{\Z_{k}}))\subseteq \Z_{l+1}$ and (1) follows. 
The proof of (2) is similar.
Then (3) follows immediately from (\ref{restricted}) and (4) follows immediately from its intersection Du Bois analogue.
\end{proof}

\subsection{Small resolutions and intersection Du Bois complexes}\label{sec:small} We will often use a resolution of singularities to get information about intersection Du Bois complexes. Let $\mathbb{G}:=\mathbb{G}(k,V_2)$, and let
\[
f:\Y=\operatorname{Spec}_{\mathbb{G}}\operatorname{Sym}(V_1\otimes \mathcal{Q}_2)\to \Z_k\subseteq \X.
\]
Here, $\Y$ is a bundle on $\mathbb{G}$, and $f$ is a resolution of singularities (see \cite{weyman}). 

\begin{lemma}
If $m\geq n>k\geq 0$, then $f$ is a small resolution of $\Z_k$.    
\end{lemma}

\begin{proof}
Let $0\leq l<k$ and let $x_l\in O_l=\Z_l\setminus \Z_{l-1}$. Then
\[
f^{-1}(x_l)\cong \mathbb{G}(k-l,n-l),
\]
which has dimension $(k-l)(n-k)$. By \cite[Definition 8.2.29]{htt}, we need to show that
\[
\operatorname{codim}(O_l,\Z_k)> 2(k-l)(n-k).
\]
We have $d_l=l(m+n-l)$ and $d_k=k(m+n-k)$ so,
\[
\operatorname{codim}(O_l,\Z_k)=(k-l)(m+n-k-l),
\]
and it suffices to show that $(m+n-k-l)>2(n-k)$. This follows, as $m\geq n$ and $k>l$.
\end{proof}

\begin{remark}
One could also consider the resolution
\[
f':\Y'=\operatorname{Spec}_{\mathbb{G}(k,V_1)}\operatorname{Sym}(\mathcal{Q}_1\otimes V_2)\to \Z_k\subseteq \X.
\]
If $m>n$, then this resolution is not generally a small resolution. Nonetheless, we use this resolution in Section \ref{sec:red} to get partial information about $I\underline{\Omega}^2_{\Z_k}$.
\end{remark}

By \cite[Proposition 8.2.30]{htt} we have $f_{+}(\mathcal{O}_{\Y})=\operatorname{IC}_{\Z_k}$ (where $f_+$ is the $\mathcal{D}$-module theoretic pushdown), so by Proposition \ref{prop-GrDRProps} 
\[
\mathbb{R}f_{\ast}\operatorname{Gr}^F_{-p}\operatorname{DR}_{\Y}(\mathcal{O}_{\Y}^H)\cong \operatorname{Gr}^F_{-p}\operatorname{DR}_{\X}\left(\operatorname{IC}^H_{\Z_k}\right).
\]
Since $\operatorname{Gr}^F_{-p}\operatorname{DR}_{\Y}(\mathcal{O}_{\Y}^H)=\Omega^p_{\Y}[d_{\Y}-p]$, we have
\begin{equation}\label{eq:smallResolutionDB}
\mathbb{R}f_{\ast}\Omega^p_{\Y}\cong \operatorname{Gr}^F_{-p}\operatorname{DR}_{\X}\left(\operatorname{IC}^H_{\Z_k}\right)[p-d_{\Y}]=I\underline{\Omega}^p_{\Z_k}.
\end{equation}

We store the following consequence, writing $\mathfrak{m}\subseteq \C[\X]$ for the homogeneous maximal ideal.

\begin{proposition}\label{p:depthIDB}
We have $\operatorname{depth}(\mathfrak{m},I\underline{\Omega}^p_{\Z_k})\geq mk$.    
\end{proposition}

\begin{proof}
Writing $\mathcal{H}^q_{\mathbb{G}}(\Omega^p_{\Y})$ for local cohomology with support in the zero section of $\Y$, we have $\mathcal{H}^q_{\mathbb{G}}(\Omega^p_{\Y})= 0$ for $q\neq mk$. On the other hand,
\[
\mathbb{R}f_{\ast}\mathbb{R}\mathcal{H}^0_{\mathbb{G}}(\Omega^p_{\Y})=\mathbb{R}\Gamma_{\{0\}}(I\underline{\Omega}^p_{\Z_k}).
\]
Thus, there is a spectral sequence
\[
E_2^{i,j}=\mathbb{R}^if_{\ast}\mathcal{H}^j_{\mathbb{G}}(\Omega^p_{\Y})\implies H^{i+j}_{\{0\}}(I\underline{\Omega}^p_{\Z_k}).
\]
We conclude that $H^{q}_{\{0\}}(I\underline{\Omega}^p_{\Z_k})=0$ for $q<mk$.
\end{proof}

\subsection{Local cohomology Hodge modules supported in determinantal varieties}\label{PR} 

We recall information about the Hodge and weight filtrations on $\mathcal{H}^j_{\Z_q}(\mathcal{O}_{\X})$ that is relevant for our purposes. The $\D_{\X}$-simple composition factors of these modules are known by Raicu--Weyman \cite{raicu2016local}, and their $\D_{\X}$-indecomposable summands are known by L\H{o}rincz--Raicu \cite{iterated}. In particular, writing $D_p$ for the intersection cohomology $\D_{\X}$-module associated to the trivial local system on $\Z_p\setminus \Z_{p-1}$, we have the following formula in the Grothendieck group of $\D_{\X}$-modules \cite[Main Theorem]{raicu2016local}: for $0\leq q<n$
\begin{equation}\label{RWcomp}
\sum_{j\geq 0}\left[\mathcal{H}^j_{\Z_q}(\mathcal{O}_{\X}) \right] \cdot t^j= \sum_{p=0}^q [D_p]\cdot t^{(n-q)^2+(n-p)\cdot (m-n)}\cdot \binom{n-p-1}{q-p}_{t^2}.   
\end{equation}
Here, $\binom{a}{b}_t$ is a Gaussian binomial coefficient
\begin{equation}
\binom{a}{b}_t=\frac{(1-t^a)(1-t^{a-1})\cdots (1-t^{a-b+1})}{(1-t^b)(1-t^{b-1})\cdots (1-t)},   
\end{equation}
with the convention that $\binom{a}{a}_t=\binom{a}{0}_t=1$. We store the following consequence for use in our calculations.

\begin{lemma}\label{lem:jmax}
Let $0\leq p\leq q<n\leq m$. The maximal $j\geq 0$ for which $D_p$ appears as a composition factor $\mathcal{H}^j_{\Z_q}(\mathcal{O}_{\X})$ is
\[
j_{\max}=c_p-(q-p)(q-p+2).
\]
In this degree $D_p$ occurs with multiplicity one. Every degree
in which $D_p$ occurs is of the form $j_{\max}-2k$ for some
integer $k\geq0$.
\end{lemma}

\noindent This follows from (\ref{RWcomp}), using that the degree of $\binom{a}{b}_{t^2}$ is $2b(a-b)$.

\begin{remark}\label{nonLCI}
Note that Lemma \ref{lem:jmax} shows that $$\operatorname{lcdef}(\Z_q)=\max\left\{j\mid \mathcal{H}^j_{\Z_q}(\mathcal{O}_{\X})\neq 0\right\}-c_q=q(m+n-2q-2).$$ 
If $\Z_q$ is LCI, then $\operatorname{lcdef}(\Z_q)=0$ \cite{PopaShen}. Consequently we find that for $1\leq q\leq n-1$, $\Z_q$ is never LCI except in the determinantal hypersurface case.
\end{remark}

In \cites{perlmanraicu,MHMperl}, the Hodge and weight filtrations on local cohomology modules are calculated (see also \cite[Section 4.5]{Schubert}), as are the indecomposable summands in the category of mixed Hodge modules. Important for our purposes is the following consequence of \cite[Theorem 3.1]{MHMperl}.

\begin{theorem}\label{lem:local-cohom-twists}
Let $0\leq q<n\leq m$ and $j\geq 0$.
\begin{enumerate}
\item All composition factors of $\mathcal{H}^j_{\Z_q}(\mathcal{O}_{\X}^H)$ are isomorphic to $\operatorname{IC}^H_{\Z_p}(k)$ for some $0\leq p\leq q$ and $k\in \mathbb{Z}$.

\item Let $0\leq p\leq q$. If $\mathcal{M}$ is a composition factor of $\mathcal{H}^j_{\Z_q}(\mathcal{O}_{\X}^H)$ overlying a copy of $D_p$, then $\mathcal{M}$ is isomorphic to $\operatorname{IC}^H_{\Z_p}((-c_p+p-q-j)/2)$.
\end{enumerate}
\end{theorem}

We next recall the $\GL$-characters of the Hodge filtration.
For $0\leq p\leq n$, set
\begin{equation}
W^p=\left\{
\lambda\in\mathbb{Z}^n_{\operatorname{dom}}
\ \middle|\ 
\lambda_p\geq p-n,\ \lambda_{p+1}\leq p-m
\right\}.
\end{equation}
For $\lambda\in W^p$, write
\begin{equation}\label{eq:lambdap}
\lambda(p)=
\bigl(\lambda_1,\ldots,\lambda_p,(p-n)^{m-n},
\lambda_{p+1}+m-n,\ldots,\lambda_n+m-n\bigr).
\end{equation}
The representations $\mathbb{S}_{\lambda(p)}(V_1)\otimes\mathbb{S}_{\lambda}(V_2)$ for $\lambda\in W^p$ are precisely the irreducible constituents of $D_p$ \cite{raicu-dmods}.
Equipping $D_p$ with the Hodge filtration underlying the
module $\operatorname{IC}^H_{\Z_p}$, we have
\cite{perlmanraicu}*{Theorem~3.1}
\begin{equation}\label{eq:ic-hodge-character}
F_{c_p+b}D_p\cong
\bigoplus_{\substack{\lambda\in W^p\\ \lambda_{p+1}+\cdots +\lambda_n\geq -c_p-b }} \mathbb{S}_{\lambda(p)} V_1\otimes\mathbb{S}_{\lambda}V_2,\quad b\geq 0.
\end{equation}

Write $a_p^{j,q}$
for the multiplicity of $D_p$ in
$\mathcal{H}^j_{\Z_q}(\mathcal{O}_{\X})$, as given by
\eqref{RWcomp}. By Theorem~\ref{lem:local-cohom-twists} and strictness of the Hodge
filtration, \eqref{eq:ic-hodge-character} gives \cite{MHMperl}*{Corollary~1.4}
\begin{equation}\label{e0}
    F_k\mathcal{H}_{\Z_q}^j(\mathcal{O}_{\X})= \bigoplus_{p=0}^q \bigoplus_{\substack{\lambda\in W^p\\ \lambda_{p+1}+\cdots +\lambda_n \geq -k+(p-q-c_p-j)/2}} \left(\mathbb{S}_{\lambda(p)}V_1\otimes \mathbb{S}_{\lambda}V_2\right)^{\oplus a_p^{j,q}}.
\end{equation}

\section{The (intersection) Du Bois complex of $\Z_1$}\label{sec:Z1}

This section is dedicated to calculation of cohomology of Du Bois complexes and intersection Du Bois complexes for $\Z_1$, which is the affine cone over the Segre embedding of $\mathbb{P}(V_1)\times \mathbb{P}(V_2)$. Since $\Z_1$ is an affine toric variety, it has pre-$k$-Du Bois singularities  for all $k\geq 0$.
For completeness, we give a proof of this fact. In addition, we describe the cohomology of the (intersection) Du Bois complexes as representations of $\GL$.

\smallskip

The goal of this section is to prove the following:
\begin{theorem}\label{Z1} Assume $n\geq 2$. Then the following statements hold:
\begin{enumerate}
    \item $\Z_1$ has pre-$k$-Du Bois singularities for all $k$.
    \item For any $q>0$, we have $$\mathcal{H}^q(I\underline{\Omega}_{\Z_1}^p)=\begin{cases}
        \mathbb{ C} & \textrm{ if $p=q\leq n-1$},\\
        0 & \textrm{otherwise.}
    \end{cases}$$

    \item We have isomorphism of 
$\GL$-representations
    \begin{equation}\label{p0case}
    \mathcal{H}^0(I\underline{\Omega}^0_{\Z_1})\cong \mathcal{H}^0(\underline{\Omega}^0_{\Z_1})
\cong \C[\Z_1]\cong \bigoplus_{d\geq 0} \Sym^dV_1\otimes \Sym^dV_2,   
    \end{equation}
    and for $p\geq1$ we have 
\begin{equation}\label{eq:rankone-h0}
\mathcal{H}^0(I\underline{\Omega}^p_{\Z_1})\cong \mathcal{H}^0(\underline{\Omega}^p_{\Z_1})
\cong\bigoplus_{l\geq1}\Bigg(
\bigoplus_{\substack{t,t'\geq0\\t+t'=p}}
\mathbb{S}_{(l-t,1^t)}V_1\otimes
\mathbb{S}_{(l-t',1^{t'})}V_2
\oplus
\bigoplus_{\substack{t,t'\geq0\\t+t'=p-1}}
\mathbb{S}_{(l-t,1^t)}V_1\otimes
\mathbb{S}_{(l-t',1^{t'})}V_2\Bigg),
\end{equation}
where a summand is understood to be zero unless
$t\leq m-1$, $t'\leq n-1$, and $l>\max\{t,t'\}$. 
\end{enumerate}

\end{theorem}
To prove this, we use that $\Z_1$ is the affine cone over $\mathbb{ P}:=\mathbb{ P}(V_1)\times\mathbb{ P}(V_2)\cong \mathbb{ P}^{m-1}\times \mathbb{ P}^{n-1}$ with conormal bundle $\mathcal{O}_\mathbb{ P}(1):=\mathcal{O}_{\mathbb{ P}^{m-1}\times\mathbb{ P}^{n-1}}(1,1)$. Du Bois complexes for cones over smooth projective varieties have been computed in \cite{SVV}. It follows from {\it loc. cit.} that 
\begin{equation}\label{svv}
\mathcal{H}^q(\underline{\Omega}_{\Z_1}^p)=\bigoplus_{m\geq 1}H^q(\Omega_\mathbb{ P}^p(m))\oplus\bigoplus_{m\geq 1}H^q(\Omega_\mathbb{ P}^{p-1}(m))\textrm{ for all }q\geq 1.
\end{equation}
We aim to prove an analogue of the above for intersection Du Bois complexes of cones.

Let $Z$ be a smooth projective variety of dimension $d$, and let $L$ be an ample line bundle on $Z$. Set $$X=C(Z,L)=\operatorname{Spec}\left(\bigoplus_{m\geq 0} H^0(Z,L^{\otimes m})\right).$$
It turns out that $X$ has a strong log resolution $f_X:\tilde{X}=\operatorname{Spec}_Z\left(\bigoplus_{m\geq 0} L^{\otimes m}\right)\to X$ with exceptional divisor $E\cong Z$. By \cite{CDO}, we have the following formula
\begin{equation}\label{cdo}
    f_{X, *}\mathcal{O}^H_{\tilde{X}}\cong \operatorname{IC}_X^H\oplus H^{d+1}(Z)\oplus \bigoplus_{l=1}^{d-1}\left(H^{d+1+l}(Z)[-l]\oplus H^{d+1+l}(Z)(l)[l]\right).
\end{equation}
We treat the Hodge structures in the summand on the right hand side as Hodge modules supported at the origin. Setting $l=c_1(L)$, the $(p,q)$th primitive cohomology (with respect to $L$) is defined as 
\begin{equation}\label{cdo'}
    H^{p,q}_{\operatorname{prim}}(Z)=\operatorname{Ker}\left( H^q(Z, \Omega_Z^p)\xrightarrow{l^{d-p-q+1}}H^{d-p+1}(\Omega_Z^{d-q+1})\right),
\end{equation}
where the above is zero if $p+q\geq d+1$. 

\smallskip

We have the following:
\begin{proposition}\label{prop:cone-IDB} For all $p, q\geq 0$, we have (non-canonical) isomorphisms  
$$\mathcal{H}^q(I\underline{\Omega}_X^p)\cong H^{p,q}_{\operatorname{prim}}(Z)\oplus \bigoplus_{m\geq 1}H^q(Z, \Omega_{Z}^p\otimes L^{\otimes m})\oplus\bigoplus_{m\geq 1}H^q(Z,\Omega_{Z}^{p-1}\otimes L^{\otimes m}).$$
(By convention, the last term does not contribute anything when $p=0$.)
\end{proposition}
\begin{proof}
Apply $\operatorname{Gr}_{-p}^F\operatorname{DR}(-)[p-d-1]$ to \eqref{cdo} to obtain
\small
\begin{equation*}
    \mathbb{ R}f_{X,*}\Omega_{\tilde{X}}^p\cong I\underline{\Omega}_X^p\oplus \underbrace{H^{p, d+1-p}(Z)[p-d-1]}_{(i)}\oplus \underbrace{\bigoplus_{l=1}^{d-1}H^{p,d+1+l-p}(Z)[p-l-d-1]}_{(ii)}\oplus\underbrace{\bigoplus_{l=1}^{d-1}H^{p+l,d+1-p}(Z)[p+l-d-1]}_{(iii)}.
\end{equation*}
\normalsize

We apply $\mathcal{H}^q(-)$ to the above. Note that term (i) contributes only when $p+q=d+1$. The terms (ii) and (iii) contributes only when $p+q=d+1+l$ and $p+q=d+1-l$ respectively. Combining the contributions, we obtain
\begin{equation}
    R^qf_{X,*}\Omega_{\tilde{X}}^p\cong \mathcal{H}^q(I\underline{\Omega}_X^p)\oplus \begin{cases}
        H^{d+1-p}(Z,\Omega_Z^{d+1-q}) & \textrm{ if $p+q\leq d$},\\
        H^q(Z,\Omega_Z^p) & \textrm{ if $p+q\geq d+1$}
    \end{cases}.
\end{equation}
On the other hand, using \cite[Appendix]{SVV}, we have 
\begin{equation}
    R^qf_{X,*}\Omega_{\tilde{X}}^p\cong H^q(\Omega_{\tilde{X}}^p)= H^q(Z,\Omega_Z^p)\oplus \bigoplus_{m\geq 1}H^q(Z, \Omega_{Z}^p\otimes L^{\otimes m})\oplus\bigoplus_{m\geq 1}H^q(Z,\Omega_{Z}^{p-1}\otimes L^{\otimes m}).
\end{equation}
It remains to cancel terms comparing the two previous displays. If $p+q\geq d+1$ then $H^q(Z,\Omega_Z^p)$ gets canceled. If $p+q\leq d$, then by Hard Lefschetz, canceling $H^{d+1-p}(Z,\Omega_Z^{d+1-q})$ from $H^q(Z,\Omega_Z^p)$, we are left with $H^{p,q}_{\operatorname{prim}}(Z)$. This finishes the proof.
\end{proof}
We are now ready to provide the 
\begin{proof}[Proof of Theorem \ref{Z1}]
Item (1) is immediate from \eqref{svv} and Bott Vanishing. For (2), notice that $$\Omega_{\mathbb{ P}}^p=\bigoplus_{a+b=p}\Omega_{\mathbb{ P}^{m-1}}^a\boxtimes\Omega_{\mathbb{ P}^{n-1}}^b.$$ For $q>0$, by Bott Vanishing, and the previous proposition, we only need to compute the primitive cohomology. Note that $H^q(\mathbb{ P},\Omega_\mathbb{ P}^p)=0$ if $p\neq q$ by the above decomposition, whence the primitive cohomology is also zero. So we assume $p=q$. Now, since $H^{p,q}_{\operatorname{prim}}(\mathbb{ P})=0$ for $p+q\geq m+n-1$, hence, under our assumption $p=q$, we only need to consider the primitive cohomology when $p\leq m-1$. So we break this up into two cases. 

When $p\leq n-1$, the dimension of $H^{p,p}_{\operatorname{prim}}(\mathbb{ P})$ is the difference 
\[
\#\left\{(p,0),\cdots, (0,p)\right\}-\#\left\{(m-1,n-p),\cdots,(m-p,n-1)\right\}=1.
\]
When $n\leq p\leq m-1$, the dimension of $H^{p,p}_{\operatorname{prim}}(\mathbb{ P})$ is the difference 
\[
\#\left\{(p-n+1,n-1),\cdots, (p,0)\right\}-\#\left\{(m+n-p-1,0),\cdots,(m-p,n-1)\right\}=0.
\]
This finishes the proof of (2).

(3) The equation (\ref{p0case}) follows from the fact that $\Z_1$ has rational singularities and (\ref{eq:coordRing}). To prove (\ref{eq:rankone-h0}), write $\mathbb{ P}=\mathbb{ P}(V_1)\times\mathbb{ P}(V_2)$ and
$L=\mathcal{O}_\mathbb{ P}(1,1)$.
Since $H^0(\mathbb{ P},\Omega_\mathbb{ P}^p)=0$ for $p\geq1$,
we have $H^{p,0}_{\operatorname{prim}}(\mathbb{ P})=0$. Proposition \ref{prop:cone-IDB} and \cite[Theorem 2.6(1)]{PopaShen}, applied with
$q=0$, therefore give
\begin{equation}\label{eq:rankone-positive-degrees}
\mathcal{H}^0(I\underline{\Omega}^p_{\Z_1})
\cong \mathcal{H}^0(\underline{\Omega}^p_{\Z_1})\cong
\bigoplus_{l\geq1}H^0(\mathbb{ P},\Omega_\mathbb{ P}^p\otimes L^l)
\oplus
\bigoplus_{l\geq1}H^0(\mathbb{ P},\Omega_\mathbb{ P}^{p-1}\otimes L^l).
\end{equation}    
Let $U$ be a vector space of dimension $r$, and write
$\mathcal{Q}$ and $\mathcal{R}$ for the tautological
quotient line bundle and subbundle on
$\mathbb{ P}(U)=\operatorname{Gr}(1,U)$.
For $0\leq t\leq r-1$ and $l\geq1$, the skew Cauchy formula (\ref{cauchy}) and (\ref{cotangent}) give
\[
\Omega_{\mathbb{ P}(U)}^t(l)
=\bigwedge^t\mathcal{R}\otimes
\mathcal{Q}^{\otimes(l-t)}.
\]
The weight $\gamma$ in Bott's theorem (Theorem \ref{bott}) is
$\gamma=(l-t,1^t,0^{r-t-1})$.
If $l>t$, this weight is dominant.
If $1\leq l\leq t$, adding
$\rho=(r-1,r-2,\ldots,0)$ gives a repeated entry. Thus
\begin{equation}\label{eq:rankone-projective-Bott}
H^q(\mathbb{ P}(U),\Omega_{\mathbb{ P}(U)}^t(l))
=\begin{cases}
\mathbb{S}_{(l-t,1^t)}U
&\textnormal{if $q=0$ and $l>t$,}\\
0&\textnormal{otherwise.}
\end{cases}
\end{equation}
Using the decomposition
\[
\Omega_\mathbb{ P}^a\otimes L^l
=\bigoplus_{t+t'=a}
\Omega_{\mathbb{ P}(V_1)}^t(l)\boxtimes
\Omega_{\mathbb{ P}(V_2)}^{t'}(l),
\]
the K\"unneth formula and
(\ref{eq:rankone-projective-Bott}) give
\[
H^0(\mathbb{ P},\Omega_\mathbb{ P}^a\otimes L^l)
=\bigoplus_{t+t'=a}
\mathbb{S}_{(l-t,1^t)}V_1\otimes
\mathbb{S}_{(l-t',1^{t'})}V_2.
\]
Substituting $a=p$ and $a=p-1$ into
(\ref{eq:rankone-positive-degrees}) proves
(\ref{eq:rankone-h0}).
\end{proof}

\begin{remark}
Theorem \ref{Z1} can also be recovered using toric methods. First, by \cite{Kim-Venkatesh:ICTV}*{Theorem 1.1}, the characters of the intersection Du Bois complex are completely determined by the stalks of the intersection complex on various strata. Then one can obtain Theorem \ref{Z1}(2) as a consequence of the calculation of the decomposition formula (3.3). Also, for Theorem \ref{Z1}(3), it is possible to calculate the characters of the torus action (see \cite{Kim-Venkatesh:LCDTV}*{Proposition 4.7}), where the torus can be chosen as the diagonal matrices in $\GL(V_{1}) \times \GL(V_{2})$ after fixing a suitable basis of $V_{1}$ and $V_{2}$. The weight multiplicities with respect to the maximal torus uniquely determine the $\mathrm{GL}(V_{1}) \times \GL(V_{2})$-representation up to isomorphism.
\end{remark}

\section{Kähler differentials and the first (intersection) Du Bois complexes} \label{mainsec:DB1}

This section is devoted to studying the K\"ahler differentials on $\Z_k$, their intersection Du Bois and Du Bois complexes. We start with some preliminaries on their K\"ahler differentials.

\subsection{Kähler differentials}

For $0\leq k\leq n-1$ we write $I_{k+1}$ for the ideal of $(k+1)\times (k+1)$ minors, which is the defining ideal of $\Z_k$. There is a short exact sequence
\begin{equation}\label{e:conormal}
0 \to I_{k+1}/I_{k+1}^{(2)}\to \Omega^1_{\X}\otimes_{\mathbb{C}[\X]} \mathbb{C}[\Z_{k}]\to \Omega^1_{\Z_k}\to 0.
\end{equation}
By \cite{DEP80} we have
\begin{equation*}
I_{k+1}=\bigoplus_{\substack{\lambda\in \mathcal{P}_n\\\lambda_{k+1}\geq 1 }}   \mathbb{S}_{\lambda}V_1\otimes  \mathbb{S}_{\lambda}V_2,\quad 
\textrm{ and }\quad
I_{k+1}^{(2)}=\bigoplus_{\substack{\lambda\in \mathcal{P}_n\\\lambda_{k+2}\geq 1 \textnormal{ or } \lambda_{k+1}\geq 2 }}   \mathbb{S}_{\lambda}V_1\otimes  \mathbb{S}_{\lambda}V_2.    
\end{equation*}
Therefore,
\begin{equation}\label{ImodIsymb}
I_{k+1}/I_{k+1}^{(2)}=\bigoplus_{\substack{\lambda\in \mathcal{P}_n\\\lambda_{k+1}= 1 \textnormal{ and } \lambda_{k+2}=0 }}   \mathbb{S}_{\lambda}V_1\otimes  \mathbb{S}_{\lambda}V_2.     
\end{equation}
Given a partition $\lambda\in \mathcal{P}_n$ and $t\in \mathbb{Z}_{\geq 0}$, we write $\mathcal{P}(\lambda,t,1)$ for the set of partitions obtained from $\lambda$ by adding one box, in one of the rows $1,\cdots,t$. Since $\Omega^1_{\X}=\C[\X]\otimes_{\C} V_1\otimes V_2$, by Cauchy's formula (\ref{cauchy}), Pieri's rule (\ref{pieri}), and the coordinate ring formula (\ref{eq:coordRing}), we have
\[
\Omega^1_{\X}\otimes \mathbb{C}[\Z_{k}]=\bigoplus_{\lambda\in \mathcal{P}_k} \bigoplus_{\substack{\alpha,\beta\in \mathcal{P}(\lambda,k+1,1)}} \mathbb{S}_{\alpha}(V_1)\otimes \mathbb{S}_{\beta}(V_2).
\]
By (\ref{e:conormal}) we obtain
\begin{equation}\label{kahler1form}
\Omega^1_{\Z_k}
=
\bigoplus_{\lambda\in \mathcal{P}_k}
\bigoplus_{\substack{
\alpha,\beta\in \mathcal{P}(\lambda,k+1,1)\\
(\alpha,\beta)\neq ((\lambda_1,\ldots,\lambda_k,1),(\lambda_1,\ldots,\lambda_k,1))
}}
\mathbb{S}_{\alpha}(V_1)\otimes \mathbb{S}_{\beta}(V_2).    
\end{equation}
This is seen to be the same as the calculation of $\mathcal{H}^0(I\underline{\Omega}^1_{\Z_k})$ in Section \ref{ICDBSec}.

\smallskip

We next discuss the depth of $\Omega^1_{\Z_k}$ as a $\mathbb{C}[\X]$-module. Assume that $k\geq 1$. We have the following.

\begin{theorem}[Bruns--Vetter {\cite[Theorem 14.12]{BV}}]\label{thm:depth}
For $k\geq 1$ we have
\[
\operatorname{depth}(\Omega^1_{\Z_k})=d_{k-1}+2.
\]
\end{theorem}

Indeed, by \cite[Theorem 14.12]{BV} we have $\operatorname{depth}(\Omega^1_{\Z_k})=d_k-(d_k-d_{k-1})+2$. We remark that this can also be recovered using (\ref{e:conormal}) and \cite[Theorem 2.5]{raicu-regcoh}, using that $I_{k+1}/I_{k+1}^{(2)}=J_{(1^{k+1}),k}$.

\subsection{The first intersection Du Bois complex}\label{ICDBSec} 

The main result of this subsection is the following.

\begin{proposition}\label{prop:IDB1}
For all $1\leq k\leq n-1$, we have the following isomorphisms in the category of $\GL$-representations:
\[
\mathcal{H}^0(I\underline{\Omega}^1_{\Z_k})\cong \Omega^1_{\Z_k},\quad \textnormal{and}\quad \mathcal{H}^1(I\underline{\Omega}^1_{\Z_k})\cong \mathbb{C}[\Z_{k-1}],
\]
and $\mathcal{H}^q(I\underline{\Omega}^1_{\Z_k})=0$ for $q\geq 2$.
\end{proposition}

\noindent In Section \ref{sec:DB1}, we show that the above isomorphisms are also isomorphisms in the category of $\C[\Z_k]$-modules.

Let $f:\Y \to \Z_k\subseteq\X$ be the small resolution described in Section \ref{sec:small}. We have that (see (\ref{eq:smallResolutionDB}))
\begin{equation}\label{eq:small1}
\mathbb{R}^qf_{\ast}(\Omega^p_{\Y})\cong \mathcal{H}^q(I\underline{\Omega}_{\Z_k}^p).
\end{equation}
We will use Bott's theorem (Theorem \ref{bott}) and (\ref{eq:small1}) to prove Proposition \ref{prop:IDB1}.

Let $\pi:\Y\to \mathbb{G}$ be the structure map. We have a short exact sequence
\begin{equation}\label{eq:conormalp1}
0 \to \Omega^1_{\mathbb{G}}\otimes \Sym(V_1\otimes \mathcal{Q}_2)\to \pi_{\ast}(\Omega^1_{\Y})\to \Sym(V_1 \otimes \mathcal{Q}_2)\otimes (V_1 \otimes \mathcal{Q}_2)\to 0.
\end{equation}
First, we consider cohomology of $\Sym(V_1\otimes \mathcal{Q}_2)\otimes (V_1\otimes \mathcal{Q}_2)$. By the Cauchy formula (\ref{cauchy}) and Pieri's rule (\ref{pieri}), we have
\[
\Sym(V_1\otimes \mathcal{Q}_2)\otimes (V_1\otimes \mathcal{Q}_2)=\bigoplus_{\lambda\in \mathcal{P}_k} \bigoplus_{\substack{\alpha\in \mathcal{P}(\lambda,k+1,1)\\
\beta \in \mathcal{P}(\lambda,k,1)}} \mathbb{S}_{\alpha}(V_1)\otimes \mathbb{S}_{\beta}(\mathcal{Q}_2),
\]
where $\mathcal{P}(\lambda,t,1)$ is the set of partitions obtained from $\lambda$ by adding one box, in one of the rows $1,\cdots,t$. By Bott's theorem, this sheaf has no $H^{\geq 1}$, and global sections
\begin{equation}\label{firstbigsummand}
H^0(\mathbb{G}, \Sym(V_1\otimes \mathcal{Q}_2)\otimes (V_1\otimes \mathcal{Q}_2))= \bigoplus_{\lambda\in \mathcal{P}_k} \bigoplus_{\substack{\alpha\in \mathcal{P}(\lambda,k+1,1)\\
\beta \in \mathcal{P}(\lambda,k,1)}} \mathbb{S}_{\alpha}(V_1)\otimes \mathbb{S}_{\beta}(V_2).
\end{equation}

Next, we consider cohomology of $\Omega^1_{\mathbb{G}}\otimes \Sym(V_1\otimes \mathcal{Q}_2)$, recalling that $\Omega^1_{\mathbb{G}}=\mathcal{Q}_2^{\ast}\otimes \mathcal{R}_2$. For $\mu\in \mathcal{P}_k$, we write $\mathcal{P}(\mu,k,-1)$ for the set of dominant weights with $k$ entries, obtained from $\mu$ by subtracting $1$ from one entry of $\mu$. By the Cauchy formula and Pieri's rule, we have
\[
\Omega^1_{\mathbb{G}}\otimes \Sym(V_1\otimes \mathcal{Q}_2) =
\bigoplus_{\mu\in \mathcal{P}_k}
\bigoplus_{\gamma\in \mathcal{P}(\mu,k,-1)}
\mathbb{S}_{\mu}(V_1)\otimes \mathbb{S}_{\gamma}(\mathcal{Q}_2)\otimes \mathcal{R}_2.
\]
We consider cohomology of $\mathbb{S}_{\gamma}(\mathcal{Q}_2)\otimes \mathcal{R}_2$ for $\gamma\in \mathcal{P}(\mu,k,-1)$. By Bott's theorem:

\begin{itemize}
    \item If $\mu_k=0$ and $\gamma_k=-1$, then $\mu=(\gamma_1,\cdots,\gamma_{k-1},0)$. We have $H^1(\mathbb{S}_{\gamma}(\mathcal{Q}_2)\otimes \mathcal{R}_2)=\mathbb{S}_{\mu}(V_2)$.

    \item If $\mu_k=0,1$ and $\gamma_k=0$, then there is no cohomology.

    \item If $\mu_k\geq 1$ and $\gamma_k\geq 1$ then $H^0(\mathbb{S}_{\gamma}(\mathcal{Q}_2)\otimes \mathcal{R}_2)=\mathbb{S}_{(\gamma_1,\cdots,\gamma_k,1)}(V_2)$.
\end{itemize}

Therefore, $\Omega^1_{\mathbb{G}}\otimes \Sym(V_1\otimes \mathcal{Q}_2)$ only has $H^0$ and $H^1$, given by
\begin{equation}\label{secondBigSum}
H^0(\mathbb{G},\Omega^1_{\mathbb{G}}\otimes \Sym(V_1\otimes \mathcal{Q}_2))=\bigoplus_{\substack{\mu \in \mathcal{P}_k \\ \mu_{k} \geq 1}} \bigoplus_{\substack{\gamma\in \mathcal{P}(\mu,k,-1)\\ \gamma_k\geq 1 }} \mathbb{S}_{\mu}(V_1)\otimes \mathbb{S}_{(\gamma_1,\cdots,\gamma_k,1)}(V_2) ,   
\end{equation}
and
\begin{equation}
H^1(\mathbb{G},\Omega^1_{\mathbb{G}}\otimes \Sym(V_1\otimes \mathcal{Q}_2))= \bigoplus_{\mu\in \mathcal{P}_{k-1}} \mathbb{S}_{\mu}(V_1)\otimes \mathbb{S}_{\mu}(V_2),  
\end{equation}
which is isomorphic, as a representation, to the coordinate ring of $\Z_{k-1}$ (see (\ref{eq:coordRing})).

Altogether, we have a long exact sequence
\[
0 \to H^0(\mathbb{G},\Omega^1_{\mathbb{G}}\otimes \Sym(V_1\otimes \mathcal{Q}_2))\to \mathcal{H}^0(I\underline{\Omega}^1_{\Z_k})\to H^0(\mathbb{G}, \Sym(V_1\otimes \mathcal{Q}_2)\otimes (V_1\otimes \mathcal{Q}_2))
\]
\[
\overset{\delta}\longrightarrow  H^1(\mathbb{G},\Omega^1_{\mathbb{G}}\otimes \Sym(V_1\otimes \mathcal{Q}_2))\to\mathcal{H}^1(I\underline{\Omega}^1_{\Z_k})\to 0,
\]
and $\mathcal{H}^q(I\underline{\Omega}^1_{\Z_k})=0$ for $q\geq 2$.

\begin{lemma}\label{lem:connHom}
The connecting homomorphism $\delta$ is zero.    
\end{lemma}

\begin{proof}
The $\CC^{\ast}$ action on $\Y$ gives a $\ZZ$-grading on the short exact sequence (\ref{eq:conormalp1}) with degree $\ell$ piece
$$ 0 \to \Omega_{\mathbb{G}}^{1} \otimes \Sym^{\ell} (V_{1} \otimes \cQ_{2}) \to \pi\lsta (\Omega_{\Y}^1)_{\ell} \to (V_{1} \otimes \cQ_{2}) \otimes \Sym^{\ell-1} (V_{1} \otimes \cQ_{2}) \to 0.$$
We also note that $\pi\lsta (\Omega_{\Y}^1)_{1}$ is the first jet bundle of the vector bundle $V_{1} \otimes \cQ_{2}$. Therefore, the short exact sequence splits as sheaves of vector spaces. To be more precise, the map
$$V_{1} \otimes \cQ_{2} \simeq (\pi\lsta \cO_{\Y})_{1} \xrightarrow{d} (\pi\lsta \Omega_{\Y})_{1}$$
(which is not $\cO_{\mathbb{G}}$-linear) induces the splitting of the short exact sequence. Therefore, the connecting homomorphism in degree one
$$ \delta_{1} \colon H^0(\mathbb{G},  V_1\otimes \mathcal{Q}_2) \to H^1(\mathbb{G},\Omega^1_{\mathbb{G}}\otimes (V_1\otimes \mathcal{Q}_2)),$$
is zero. The three terms of (\ref{eq:conormalp1}) naturally have structures as graded $\CC[\X]$-modules. In order to show $\delta = 0$, it suffices to show that $H^0(\mathbb{G}, \Sym(V_1\otimes \mathcal{Q}_2)\otimes (V_1\otimes \mathcal{Q}_2))$ is generated in degree 1 as a $\CC[\X]$-module. For this, we have to check that the composition of the natural maps
\begin{align*}
    & H^{0}(\mathbb{G}, V_{1} \otimes \cQ_{2}) \otimes H^{0}(\mathbb{G}, V_{1} \otimes \cQ_{2} \otimes \Sym^{\ell - 1} (V_{1} \otimes \cQ_{2}) )\\
    & \overset{\varphi}\lra H^{0}(\mathbb{G}, V_{1} \otimes \cQ_{2} \otimes V_{1} \otimes \cQ_{2} \otimes \Sym^{\ell -1}(V_{1} \otimes \cQ_{2}))\\
    & \overset{\psi}\lra H^{0}(\mathbb{G}, V_{1} \otimes \cQ_{2} \otimes \Sym^{\ell} (V_{1} \otimes \cQ_{2}))
\end{align*}
is surjective. The map $\psi$ is surjective since multiplication
onto $\Sym^{\ell}(V_1\otimes\mathcal{Q}_2)$ is a split surjection
of vector bundles. Thus, to complete the proof, it suffices to show that $\varphi$ is surjective. For ease of notation, set
\[
\mathcal{F}:=(V_1\otimes\mathcal{Q}_2)\otimes
\Sym^{\ell-1}(V_1\otimes\mathcal{Q}_2).
\]
Since $H^0(\mathbb{G},\mathcal{Q}_2)=V_2$, the map $\varphi$ is induced
by the tautological quotient
$V_2\otimes\mathcal{O}_{\mathbb{G}}\twoheadrightarrow\mathcal{Q}_2$
after tensoring with $V_1\otimes\mathcal{F}$. Thus it suffices to show
that $H^1(\mathbb{G},\mathcal{R}_2\otimes\mathcal{F})=0$.
By \eqref{cauchy} and \eqref{pieri}, $\mathcal{F}$ is a direct sum
of bundles $\mathbb{S}_{\beta}\mathcal{Q}_2$, with multiplicities,
where $\beta\in\mathcal{P}_k$. The weight for
$\mathbb{S}_{\beta}\mathcal{Q}_2\otimes\mathcal{R}_2$ is
$\gamma=(\beta,1,0^{n-k-1})$. If $\beta_k\geq 1$, then weight $\gamma$ is dominant, giving only $H^0$ by Bott's theorem.
If $\beta_k=0$, then the $k$-th and $(k+1)$-st entries of $\gamma$ agree after
adding $\rho$, yielding no cohomology. In particular, $H^1(\mathbb{G},\mathcal{R}_2\otimes\mathcal{F})=0$, as claimed.
\end{proof}

\begin{proof}[Proof of Proposition \ref{prop:IDB1}]
We already showed that $\mathcal{H}^q(I\underline{\Omega}^1_{\Z_k})=0$ for $q\geq 2$. By Lemma \ref{lem:connHom} we have a direct sum decomposition

\begin{equation}\label{eq:coho1}
\mathcal{H}^0(I\underline{\Omega}^1_{\Z_k})=H^0(\mathbb{G}, \Sym(V_1\otimes \mathcal{Q}_2)\otimes (V_1\otimes \mathcal{Q}_2))\oplus H^0(\mathbb{G},\Omega^1_{\mathbb{G}}\otimes \Sym(V_1\otimes \mathcal{Q}_2)),     
\end{equation}
and an isomorphism as representations 
\begin{equation}
\mathcal{H}^1(I\underline{\Omega}^1_{\Z_k}) =  H^1(\mathbb{G},\Omega^1_{\mathbb{G}}\otimes \Sym(V_1\otimes \mathcal{Q}_2))\cong \mathbb{C}[\Z_{k-1}]. 
\end{equation}  
By inspection of (\ref{firstbigsummand}), (\ref{secondBigSum}), and (\ref{kahler1form}), we see that $\mathcal{H}^0(I\underline{\Omega}^1_{\Z_k})\cong \Omega^1_{\Z_k}$ in the category of representations of $\GL$, completing the proof.
\end{proof}

\begin{remark}
    We emphasize that the decomposition (\ref{eq:coho1}) of $\cH^{0}(I\duBois_{\Z_{k}}^{1})$ is \textbf{not} a decomposition of $\mathbb{C}[\X]$-modules, as the splitting in the short exact sequence is only $\GL$-equivariant.
\end{remark}

\subsection{The first Du Bois complex}\label{sec:DB1} The goal of this section is to prove:

\begin{theorem}\label{1DB}
For all $0\leq k\leq n\leq m$, the determinantal variety $\Z_k$ is pre-$1$-Du Bois and 
\[
\mathcal{H}^0(\underline{\Omega}^1_{\Z_k})\cong \mathcal{H}^0(I\underline{\Omega}^1_{\Z_k})\cong \Omega^1_{\Z_k}.
\]
These are isomorphisms in the category of $\C[\X]$-modules.
\end{theorem}

By Theorem~\ref{lem:local-cohom-twists} and Lemma~\ref{lem:jmax} there is a distinguished triangle in $D^b(\mathcal{O}_{\X})$
\[
F_1\left( \operatorname{IC}^H_{\Z_k}(-c_k)\right)[-c_k] \longrightarrow F_1\left(\mathbb{R}\Gamma_{\Z_k}(\mathcal{O}_{\X}^{H})\right)\longrightarrow F_1\left( \operatorname{IC}^H_{\Z_{k-1}}(-c_{k-1}+1)\right)[-q_{k-1}]\overset{+1}\longrightarrow
\]
(this expression makes sense after choosing a representative of $\mathbb{R}\Gamma_{\Z_k}(\mathcal{O}_{\X}^{H})$, such as the \v{C}ech complex), where
\begin{equation}\label{eq:qk1}
q_{k-1}=(n-k)^2+(n-k+1)(m-n)+2(n-k-1)=c_{k-1}-3.
\end{equation}
Since 
\[
F_1\left( \operatorname{IC}^H_{\Z_{k-1}}(-c_{k-1}+1)\right)=F_0\left( \operatorname{IC}^H_{\Z_{k-1}}(-c_{k-1})\right),
\]
is the first nonzero level of the Hodge filtration on $\operatorname{IC}_{\Z_{k-1}}^{H}(-c_{k-1}+1)$, we have
\[
\mathbb{R}\mathcal{H}om_{\mathcal{O}_{\X}}\left(\operatorname{Gr}^F_{1-mn}\operatorname{DR}_{\X}\left(\operatorname{IC}^H_{\Z_{k-1}}(-c_{k-1}+1)\right),\omega_{\X}\right)[1]=I\underline{\Omega}^0_{\Z_{k-1}}[-c_{k-1}+1].
\]
By \cite[Proposition 5.5]{MP4}, we obtain a distinguished triangle
\[
I\underline{\Omega}^0_{\Z_{k-1}}[-2]\longrightarrow \underline{\Omega}^1_{\Z_k}\longrightarrow I\underline{\Omega}^1_{\Z_k}\overset{+1}\longrightarrow
\]
Using Proposition \ref{prop:IDB1}, we get a long exact sequence of cohomology
\[
0\to \mathcal{H}^0(\underline{\Omega}^1_{\Z_k})\to \mathcal{H}^0(I\underline{\Omega}^1_{\Z_k})\to 0\to \mathcal{H}^1(\underline{\Omega}^1_{\Z_k})\to \mathcal{H}^1(I\underline{\Omega}^1_{\Z_k})\overset{\alpha}\to \mathcal{H}^0(I\underline{\Omega}^0_{\Z_{k-1}})\to \mathcal{H}^2(\underline{\Omega}^1_{\Z_k})\to 0,
\]
and 
\[
\mathcal{H}^q(\underline{\Omega}^1_{\Z_k})=0\;\textnormal{for $q\geq 3$.}
\]
Therefore,
\begin{equation}
\mathcal{H}^0(\underline{\Omega}^1_{\Z_k})\cong \mathcal{H}^0(I\underline{\Omega}^1_{\Z_k}),    
\end{equation}
where the latter is calculated in Section \ref{ICDBSec}.

\begin{proposition}
For $k\geq 1$ we have $\Omega^1_{\Z_k}\cong \mathcal{H}^0(\underline{\Omega}^1_{\Z_k})\cong \mathcal{H}^0(I\underline{\Omega}^1_{\Z_k})$ .   
\end{proposition}

\begin{proof}
 We have a chain of isomorphisms $\Omega_{\Z_{k}}^{1} \cong \Omega_{\Z_{k}}^{[1]} \cong \cH^{0}\duBois_{\Z_{k}}^{1} \cong f\lsta \Omega_{\Y}^1 \cong \cH^{0} (I\duBois_{\Z_{k}}^{1})$. The first isomorphism follows from \cite[Theorem~14.10]{BV},
since $\Omega^1_{\Z_k}$ is a second syzygy over the normal
domain $\C[\Z_k]$ and hence is reflexive. The second and the third follow from \cite{KS}*{Corollary 1.12} and the fact that $\Z_{k}$ has rational singularities. The last isomorphism holds since $\Y \to \Z_{k}$ is a small resolution.
\end{proof}

Next, we have, as representations:
\begin{equation}\label{sourceTarget}
\mathcal{H}^1(I\underline{\Omega}^1_{\Z_k})\cong \mathbb{C}[\Z_{k-1}],\quad \mathcal{H}^0(I\underline{\Omega}^0_{\Z_{k-1}})\cong \mathbb{C}[\Z_{k-1}],
\end{equation}
and we claim that $\alpha$ is an isomorphism. 

\begin{lemma}\label{l:depthIDB1}
For $k\geq 2$ we have $\operatorname{depth}(\mathcal{H}^1(I\underline{\Omega}^1_{\Z_k}))\geq 1$.    
\end{lemma}

\begin{proof}
We consider the spectral sequence
\[
E_2^{i,j}=H^i_{\{0\}}(\mathcal{H}^j(I\underline{\Omega}^1_{\Z_k}))\implies H^{i+j}_{\{0\}}(I\underline{\Omega}^1_{\Z_k}),
\]
which has two nonzero rows, one corresponding to $\mathcal{H}^0(I\underline{\Omega}^1_{\Z_k})\cong \Omega^1_{\Z_k}$, the other corresponding to $\mathcal{H}^1(I\underline{\Omega}^1_{\Z_k})$. By Proposition \ref{p:depthIDB}, we have that $H^i_{\{0\}}(I\underline{\Omega}^1_{\Z_k})=0$ for $i<mk$. On the other hand, using Theorem \ref{thm:depth}, we have $H^2_{\{0\}}(\Omega^1_{\Z_k})=0$ since $k\geq 2$. This forces $H^0_{\{0\}}(\mathcal{H}^1(I\underline{\Omega}^1_{\Z_k}))=0$.
\end{proof}

\begin{proof}[Proof of Theorem \ref{1DB}]
It remains to show that $\alpha$ is an isomorphism. We proceed by induction on $k\geq 1$. The base case $k=1$ follows from Theorem \ref{Z1}, so the kernel and cokernel of $\alpha$ are zero. For the inductive step, we use Lemma \ref{lem:inductiveSupp}. By the induction hypothesis, the kernel of $\alpha$ is supported on the origin. By Lemma \ref{l:depthIDB1}, the kernel of $\alpha$ is zero, so $\alpha$ is injective. Since the source and target of $\alpha$ are the same as representations, we conclude that $\alpha$ is an isomorphism.   
\end{proof}

Proposition \ref{prop:IDB1} verifies the following isomorphism in the category of $\GL$-representations. We upgrade as follows.

\begin{corollary}\label{cor:Siso}
There is a $\GL$-equivariant isomorphism of $\C[\X]$-modules $\mathcal{H}^1(I\underline{\Omega}^1_{\Z_k}) \cong \mathbb{C}[\Z_{k-1}]$.   
\end{corollary}

\begin{remark}
Theorem \ref{1DB} shows that $\Z_k$ has strict-$1$-Du Bois singularities. Recall that they are never LCI when $1\leq k\leq n-1$ except the determinantal hypersurface case (see Remark \ref{nonLCI}). So we obtain examples of non-LCI varieties whose singularities are strict-$1$-Du Bois and rational. We note that \cite{CDOs} also discovered this result independently with more theoretical buildup.  
\end{remark}

\begin{remark}\label{dorlevel}
Since $\Z_k$ has rational singularities, it follows from Theorem \ref{dor} that $\operatorname{HRH}(\Z_k)\geq 0$. Furthermore, recall that for $1\leq k\leq n-1$, we have $$\operatorname{HRH}(\Z_k)=\operatorname{sup}\left\{p\mid \underline{\Omega}_{\Z_k}^m\to I\underline{\Omega}_{\Z_k}^m\textrm{ is a quasi isomorphism for all }m\leq p\right\},$$ whence $\operatorname{HRH}(\Z_k)=0$ by Proposition \ref{prop:IDB1} and Theorem \ref{1DB} (an alternate proof of this fact is given in \cite[Proposition 10.10]{DOR}). Hence by Theorem \ref{dor} again, we conclude that the singularities of $\Z_k$ are not pre-$1$-rational when $1\leq k\leq n-1$. 
\end{remark}

\section{Second (intersection) Du Bois complexes}\label{sec:DB2}

The goal of this section is to prove the following two theorems.

\begin{theorem}\label{thm:idb2}
Let $2\leq k\leq n-1$. We have that $\mathcal{H}^q(I\underline{\Omega}^2_{\Z_k})=0$ for $q\geq 3$ and, as $\GL$-equivariant $\C[\X]$-modules:
\begin{equation}
\mathcal{H}^0(I\underline{\Omega}^2_{\Z_k})\simeq \Omega_{\Z_k}^{[2]},\quad \mathcal{H}^1(I\underline{\Omega}^2_{\Z_k})\cong\mathcal{H}^0(I\underline{\Omega}^1_{\Z_{k-1}}) \simeq \Omega_{\Z_{k-1}}^{1},   
\end{equation}
\begin{equation}\label{h2io2}
\mathcal{H}^2(I\underline{\Omega}^2_{\Z_k})=\begin{cases}
\mathbb{C}[\Z_{k-2}] & \textnormal{if $k=n-1$,}\\
\mathbb{C}[\Z_{k-2}]\oplus \mathbb{C}[\Z_{k-1}]   & \textnormal{otherwise.}    
\end{cases}    
\end{equation}    
\end{theorem}

\begin{theorem}\label{thm:db2}
Let $2\leq k\leq n-1$. We have $$\underline{\Omega}^2_{\Z_k}\cong \Omega_{\Z_k}^{[2]}\ncong\Omega_{\Z_k}^2.$$  
\end{theorem}

We prove these two results in parallel. The most involved part is proving that $\mathcal{H}^1(\underline{\Omega}^2_{\Z_k})=0$.

\noindent At the end of the section, we show that $\Z_k$ is not strict-$2$-Du Bois for $1\leq k\leq n-1$ (Theorem \ref{thm:notstrict2}).

\subsection{Cohomology of the second cotangent bundle of the resolution}\label{sec:red} Let $f:\Y \to \Z_k\subseteq\X$ be the small resolution described in Section \ref{sec:small}, and let $\pi:\Y \to \mathbb{G}$ be the structure map.

To prove Theorem \ref{thm:idb2} and Theorem \ref{thm:db2}, we need to understand the cohomology of $\pi_{\ast}(\Omega^2_{\Y})$, which is controlled by two short exact sequences
\begin{equation}\label{ses1}
0 \to \Omega^2_{\mathbb{G}}\otimes \Sym(V_1\otimes \mathcal{Q}_2) \to  \pi_{\ast}(\Omega^2_{\Y}) \to  N \to 0,  
\end{equation}
\begin{equation}\label{ses2}
0 \to \left(\Omega^1_{\mathbb{G}}\otimes V_1\otimes \mathcal{Q}_2\right)\otimes\Sym(V_1\otimes \mathcal{Q}_2) \to N \to \left(\bigwedge^2(V_1\otimes \mathcal{Q}_2)\right)  \otimes \Sym(V_1\otimes \mathcal{Q}_2)\to 0.   
\end{equation}

In the following statement, all isomorphisms are meant in the category of $\GL$-representations.

\begin{proposition}\label{coh2}
    The following statements hold:
    \begin{enumerate}
        \item $H^{\geq 1}\left(\mathbb{G}, \left(\bigwedge^2(V_1\otimes \mathcal{Q}_2)\right)\otimes \Sym(V_1\otimes \mathcal{Q}_2)\right)=0$.
    
    \item $H^{\geq 2}\left(\mathbb{G}, \left(\Omega^1_{\mathbb{G}}\otimes V_1\otimes \mathcal{Q}_2\right)\otimes \Sym(V_1\otimes \mathcal{Q}_2)\right)=0$ and 
    \begin{equation}
H^{1}\left(\mathbb{G}, \left(\Omega^1_{\mathbb{G}}\otimes V_1\otimes \mathcal{Q}_2\right)\otimes \Sym(V_1\otimes \mathcal{Q}_2)\right)=\bigoplus_{\substack{\lambda\in \mathcal{P}_{k-1}\\ \gamma\in \mathcal{P}(\lambda,k,1)\\\delta\in \mathcal{P}(\lambda,k-1,1)}} \mathbb{S}_{\gamma}(V_1)\otimes \mathbb{S}_{\delta}(V_2).
    \end{equation}
    \item We have 
    \begin{equation}\label{o2s3}
        H^{\geq 3}\left(\bb{G}, \Omega^2_{\mathbb{G}}\otimes \Sym(V_1\otimes \mathcal{Q}_2)\right)=0,
    \end{equation}
    \begin{equation}\label{o2s2}
    H^2(\mathbb{G},\Omega^2_{\mathbb{G}}\otimes \Sym(V_1\otimes \mathcal{Q}_2))=\begin{cases}
\mathbb{C}[\Z_{k-2}] & \textnormal{if $k=n-1$,}\\
\mathbb{C}[\Z_{k-2}]\oplus \mathbb{C}[\Z_{k-1}]   & \textnormal{otherwise,}    
\end{cases}
    \end{equation}
    and
    \begin{equation}\label{o2s1}
H^1\left(\bb{G}, \Omega^2_{\mathbb{G}}\otimes \Sym(V_1\otimes \mathcal{Q}_2)\right)=A\oplus B,
    \end{equation}
    where
\[
A=
\bigoplus_{\substack{
\lambda\in\mathcal{P}_{k-1}\\
\lambda_{k-1}\geq1
}}
\ \bigoplus_{\substack{
\gamma\in\mathcal{P}(\lambda,k-1,-1)\\
\gamma_{k-1}\geq1
}}
\mathbb{S}_{\lambda}(V_1)
\otimes
\mathbb{S}_{(\gamma_1,\ldots,\gamma_{k-1},1)}(V_2),
\]
and
\[
B=
\bigoplus_{\lambda\in\mathcal{P}_k}
\ \bigoplus_{\substack{
\gamma\in\mathcal{P}_{k-1}\\
\gamma_{k-1}\geq1\\
\lambda/\gamma\in\operatorname{VS},\;|\lambda/\gamma|=2
}}
\mathbb{S}_{\lambda}(V_1)
\otimes
\mathbb{S}_{(\gamma_1,\ldots,\gamma_{k-1},1,1)}(V_2).
\]
Here, partitions are extended by zeros: in the definition of $A$,
we have $\lambda_k=0$, while in the definition of $B$, we set
$\gamma_k=0$ when forming the skew diagram $\lambda/\gamma$.
\end{enumerate}
\end{proposition}

\begin{proof}
Item (1) is straightforward from Bott's theorem (Theorem \ref{bott}), the Cauchy formulas (\ref{cauchy}), and Pieri's rule (\ref{pieri}).
For (2), we look at cohomology of
\begin{equation}\label{eq:mixedDecomposition}
\left(\Omega^1_{\mathbb{G}}\otimes V_1\otimes \mathcal{Q}_2\right)\otimes \Sym(V_1\otimes \mathcal{Q}_2)=\left((V_1\otimes \mathcal{R}_2)\oplus(V_1\otimes\mathbb{S}_{(1,0,\cdots, 0,-1)}(\mathcal{Q}_2)\otimes \mathcal{R}_2)\right)\otimes \Sym(V_1\otimes \mathcal{Q}_2).
\end{equation}
The summand $(V_1\otimes \mathcal{R}_2)\otimes \Sym(V_1\otimes \mathcal{Q}_2)$ only has $H^0$. The summand $$(V_1\otimes\mathbb{S}_{(1,0,\cdots, 0,-1)}(\mathcal{Q}_2)\otimes \mathcal{R}_2)\otimes \Sym(V_1\otimes \mathcal{Q}_2)$$ has $H^{\geq 2}=0$, and 
\[
H^1(\bb{G}, (V_1\otimes \mathbb{S}_{(1,0,\cdots, 0,-1)}(\mathcal{Q}_2)\otimes \mathcal{R}_2)\otimes \Sym(V_1\otimes \mathcal{Q}_2))=\bigoplus_{\substack{\lambda\in \mathcal{P}_{k-1}\\ \gamma\in \mathcal{P}(\lambda,k,1)\\\delta\in \mathcal{P}(\lambda,k-1,1)}} \mathbb{S}_{\gamma}(V_1)\otimes \mathbb{S}_{\delta}(V_2).
\]
For (3), we investigate the bundle 
\[
\Omega^2_{\mathbb{G}}\otimes \Sym(V_1\otimes \mathcal{Q}_2)=\left(\left(\Sym^2(\mathcal{Q}_2^{\ast})\otimes \bigwedge^2(\mathcal{R}_2)\right)\oplus\left(\bigwedge^2(\mathcal{Q}_2^{\ast})\otimes \Sym^2(\mathcal{R}_2)\right)\right)\otimes \Sym(V_1\otimes \mathcal{Q}_2).
\]
When $k=n-1$ the bundle $\mathcal{R}_2$ has rank one, and the first summand does not appear. Using this, it is straightforward to deduce \eqref{o2s3} and \eqref{o2s2} using Bott's theorem. Next, we consider $H^1$ of this bundle. Using Bott's theorem, one can show there is a direct sum of representations:
\[
H^1\left(\mathbb{G},\left(\bigwedge^2(\mathcal{Q}_2^{\ast})\otimes \Sym^2(\mathcal{R}_2)\right)\otimes\Sym(V_1\otimes \mathcal{Q}_2) \right)=A\oplus B,
\]
where $A$ and $B$ are as in the statement.

As for the bundle (which only appears for $k<n-1$)
\[
\left(\Sym^2(\mathcal{Q}_2^{\ast})\otimes \bigwedge^2(\mathcal{R}_2)\right)\otimes \Sym(V_1\otimes \mathcal{Q}_2),
\]
one can show that it only has $H^0$ and $H^2$ (the latter of which leads to the summand $\C[\Z_{k-1}]$ above).
\end{proof}

\begin{remark}
By inspection of the formulas, we see that $H^{1}\left(\bb{G}, \left(\Omega^1_{\mathbb{G}}\otimes V_1\otimes \mathcal{Q}_2\right)\otimes \Sym(V_1\otimes \mathcal{Q}_2)\right)$ and $A$ are both summands of $\mathcal{H}^0(I\underline{\Omega}^1_{\Z_{k-1}})$, and in fact, as representations, we have
\begin{equation}\label{remsum}
\Omega^1_{\Z_{k-1}}=A\oplus H^1\left(\mathbb{G},\left(\Omega^1_{\mathbb{G}}\otimes V_1\otimes \mathcal{Q}_2\right)\otimes\Sym(V_1\otimes \mathcal{Q}_2)\right).
\end{equation}
\end{remark}

\begin{corollary}\label{cor:les} The following statements hold:
\begin{enumerate}
    \item The short exact sequence (\ref{ses2}) gives a long exact sequence of cohomology:
\begin{equation}\label{delta1}
    \begin{array}{c}
    0\to H^0\left(\mathbb{G},\left(\Omega^1_{\mathbb{G}}\otimes V_1\otimes \mathcal{Q}_2\right)\otimes\Sym(V_1\otimes \mathcal{Q}_2)\right)\to H^0(\mathbb{G},N)\to H^0\left(\mathbb{G},\left(\bigwedge^2(V_1\otimes \mathcal{Q}_2)\right)  \otimes \Sym(V_1\otimes \mathcal{Q}_2)\right)\\
    \overset{\delta_1}\longrightarrow H^1\left(\mathbb{G},\left(\Omega^1_{\mathbb{G}}\otimes V_1\otimes \mathcal{Q}_2\right)\otimes\Sym(V_1\otimes \mathcal{Q}_2)\right)\to H^1(\mathbb{G},N) \to 0,
    \end{array}
\end{equation}
and $H^i(\mathbb{G},N)=0$ for $i\geq 2$.
\item The short exact sequence (\ref{ses1}) gives a long exact sequence of cohomology:
\begin{equation}\label{delta}
\begin{array}{c}
0\to H^0\left(\mathbb{G},\Omega^2_{\mathbb{G}}\otimes \Sym(V_1\otimes \mathcal{Q}_2) \right)\to H^0(\Y,\Omega^2_{\Y})\to H^0(\mathbb{G},N)\\
\overset{\delta_2}\longrightarrow H^1\left(\mathbb{G},\Omega^2_{\mathbb{G}}\otimes \Sym(V_1\otimes \mathcal{Q}_2) \right)\to H^1(\Y,\Omega^2_{\Y})\to H^1(\mathbb{G},N)\\
\overset{\delta_3}\longrightarrow H^2\left(\mathbb{G},\Omega^2_{\mathbb{G}}\otimes \Sym(V_1\otimes \mathcal{Q}_2) \right)\to H^2(\Y,\Omega^2_{\Y})\to 0,
\end{array}
\end{equation}
and $H^i(\Y,\Omega^2_{\Y})=0$ for $i\geq 3$. In particular, $\mathcal{H}^q(I\underline{\Omega}^2_{\Z_k})=0$ for $q\geq 3$.
    \end{enumerate}
\end{corollary}
\begin{proof}
    Item (1) follows immediately from Proposition \ref{coh2} (1) and (2). Item (2) follows immediately from Proposition \ref{coh2} (3), and the first part above. The last assertion is immediate.
\end{proof}

Later, we show that $\delta_1=\delta_3=0$. Let us first analyze $\delta_2$ in \eqref{delta}. Recall from Proposition \ref{coh2} that the target of $\delta_2$ contains $B$ as a subrepresentation.

\begin{proposition}\label{prop:noB}
The image of $\delta_2$ contains $B$ as a subrepresentation. Equivalently, no irreducible summand of $B$ is a subrepresentation of $H^1(\Y,\Omega^2_{\Y})$.    
\end{proposition}

\begin{proof}
We use a different resolution of $\Z_k$. Let
\[
\mathbb{G}'=\mathbb{G}(k,V_1),\quad \Y'=\operatorname{Spec}_{\mathbb{G}'}\operatorname{Sym}(\mathcal{Q}_1\otimes V_2 ).
\]
Then $f':\Y'\to \Z_k$ is a resolution of singularities. By the decomposition theorem, we have that $I\underline{\Omega}^2_{\Z_k}$ is a direct summand of $\mathbb{R}f'_{\ast}\Omega^2_{\Y'}$. Since $\mathbb{R}f_{\ast}\Omega^2_{\Y}\cong I\underline{\Omega}^2_{\Z_k}$, it follows that 
\begin{equation}
\textnormal{$H^1(\Y,\Omega^2_{\Y})$ is an equivariant direct summand of $H^1(\Y',\Omega^2_{\Y'})$.}    
\end{equation}
To complete the proof, it suffices to show that no irreducible summand of $B$ appears as a summand of $H^1(\Y',\Omega^2_{\Y'})$. Writing $\pi^{\Y'}:\Y'\to\mathbb{G}'$ for the projection, we have two short exact sequences
\begin{equation}
0\to
\Omega^2_{\mathbb{G}'}\otimes\Sym(\mathcal{Q}_1\otimes V_2)
\to
\pi^{\Y'}_{\ast}(\Omega^2_{\Y'})
\to N'\to 0,
\end{equation}
\begin{equation}\label{altex2}
0\to
\left(\Omega^1_{\mathbb{G}'}\otimes\mathcal{Q}_1\otimes V_2\right)
\otimes\Sym(\mathcal{Q}_1\otimes V_2)
\to N'\to
\left(\bigwedge^2(\mathcal{Q}_1\otimes V_2)\right)
\otimes\Sym(\mathcal{Q}_1\otimes V_2)
\to 0.
\end{equation}
The first sequence gives a long exact sequence of cohomology:
\begin{equation}\label{alt1}
\cdots\to
H^1\left(
\mathbb{G}',
\Omega^2_{\mathbb{G}'}\otimes\Sym(\mathcal{Q}_1\otimes V_2)
\right)
\to
H^1(\Y',\Omega^2_{\Y'})
\to
H^1(\mathbb{G}',N')
\to\cdots
\end{equation}
By Bott's theorem, the bundle
\[
\left(\bigwedge^2(\mathcal{Q}_1\otimes V_2)\right)
\otimes\Sym(\mathcal{Q}_1\otimes V_2)
\]
only has $H^0$. Therefore, the sequence \eqref{altex2} gives the surjection
\begin{equation}
H^1\left(
\mathbb{G}',
\left(\Omega^1_{\mathbb{G}'}\otimes\mathcal{Q}_1\otimes V_2\right)
\otimes\Sym(\mathcal{Q}_1\otimes V_2)
\right)
\to
H^1(\mathbb{G}',N')
\to 0.
\end{equation}
Consequently, by \eqref{alt1}, it suffices to show that no irreducible summand of $B$ occurs in either
\begin{equation}\label{two}
H^1\left(
\mathbb{G}',
\Omega^2_{\mathbb{G}'}\otimes\Sym(\mathcal{Q}_1\otimes V_2)
\right)
\quad\textnormal{or}\quad
H^1\left(
\mathbb{G}',
\left(\Omega^1_{\mathbb{G}'}\otimes\mathcal{Q}_1\otimes V_2\right)
\otimes\Sym(\mathcal{Q}_1\otimes V_2)
\right).
\end{equation}
By Cauchy's formula, we have
\[
\Sym(\mathcal{Q}_1\otimes V_2)
=
\bigoplus_{\lambda\in \mathcal{P}_k}
\mathbb{S}_{\lambda}(\mathcal{Q}_1)\otimes
\mathbb{S}_{\lambda}(V_2).
\]
Therefore, every irreducible $\GL(V_2)$-representation occurring in
\[
H^1\left(
\mathbb{G}',
\Omega^2_{\mathbb{G}'}\otimes\Sym(\mathcal{Q}_1\otimes V_2)
\right)
\]
is indexed by a partition with at most $k$ rows. On the other hand, every summand of $B$ has $\GL(V_2)$-factor
\[
\mathbb{S}_{(\gamma_1,\ldots,\gamma_{k-1},1,1)}(V_2),
\]
which is indexed by a partition with exactly $k+1$ rows. Thus, no summand of $B$ occurs in this group.

Next, using $\Omega^1_{\mathbb{G}'}=\mathcal{Q}_1^{\ast}\otimes\mathcal{R}_1$,
the second group in \eqref{two} is
\begin{equation}\label{eq:H1}
\bigoplus_{\lambda\in \mathcal{P}_k}
\left(V_2\otimes\mathbb{S}_{\lambda}(V_2)\right)
\otimes
H^1\left(
\mathbb{G}',
\mathcal{Q}_1^{\ast}\otimes\mathcal{Q}_1
\otimes\mathbb{S}_{\lambda}(\mathcal{Q}_1)
\otimes\mathcal{R}_1
\right).
\end{equation}
We claim that the cohomology group in this expression is zero whenever
$\lambda_k\geq1$. Indeed, by Pieri's rule, every dominant weight $\mu$
occurring in
\[
\mathcal{Q}_1^{\ast}\otimes\mathcal{Q}_1
\otimes\mathbb{S}_{\lambda}(\mathcal{Q}_1)
\]
is obtained from $\lambda$ by adding one box and then subtracting one box.
In particular, $\mu_k\geq0$. To apply Bott's theorem to
$\mathbb{S}_{\mu}(\mathcal{Q}_1)\otimes\mathcal{R}_1$, we consider the weight
\[
(\mu_1,\ldots,\mu_k,1,0,\ldots,0).
\]
If $\mu_k\geq1$, this weight is dominant, so the bundle only has $H^0$.
If $\mu_k=0$, adding $(m-1,m-2,\ldots,0)$ gives equal entries in positions
$k$ and $k+1$, so all cohomology vanishes. This proves the claim.

Consequently, only partitions $\lambda$ with $\lambda_k=0$ contribute
to $H^1$. Such a partition has at most $k-1$ rows, so every
irreducible summand of $V_2\otimes\mathbb{S}_{\lambda}(V_2)$ has at most
$k$ rows by Pieri's rule. By the same reasoning as above, we conclude that no summand
of $B$ occurs in either group in \eqref{two}, and hence no summand of $B$ occurs in
$H^1(\Y',\Omega^2_{\Y'})$. 
\end{proof}

\subsection{Cohomology of the second (intersection) Du Bois complex} In this subsection, we complete the proof of Theorem \ref{thm:idb2} and Theorem \ref{thm:db2}.

By Theorem~\ref{lem:local-cohom-twists} and Lemma~\ref{lem:jmax} there is a distinguished triangle in $D^b(\mathcal{O}_{\X})$
\[
F_2\left( \operatorname{IC}^H_{\Z_k}(-c_k)\right)[-c_k] \longrightarrow F_2\left(\mathbb{R}\Gamma_{\Z_k}(\mathcal{O}_{\X})\right)\longrightarrow C_{k-1}\overset{+1}\longrightarrow,
\]
where $C_{k-1}$ is the semi-simple complex
\begin{equation}
C_{k-1}=\begin{cases}
F_2\left( \operatorname{IC}^H_{\Z_{k-1}}(-c_{k-1}+1)\right)[-q_{k-1}] & \textnormal{if $k=n-1$,}\\
F_2\left( \operatorname{IC}^H_{\Z_{k-1}}(-c_{k-1}+1)\right)[-q_{k-1}]\oplus F_2\left( \operatorname{IC}^H_{\Z_{k-1}}(-c_{k-1}+2)\right)[-q_{k-1}+2] & \textnormal{otherwise,}
\end{cases}
\end{equation}
and $q_{k-1}$ is as in $(\ref{eq:qk1})$. The reason that $C_{k-1}$ is semi-simple is because it is a Hodge filtered piece of a pure complex, and pure complexes are semi-simple.
As in the previous subsection, we obtain a triangle
\[
K_{k-1}\longrightarrow \underline{\Omega}^2_{\Z_k}\longrightarrow I\underline{\Omega}^2_{\Z_k}\overset{+1}\longrightarrow,
\]
where
\begin{equation}\label{eq:Kdescrip}
K_{k-1}=\begin{cases}
I\underline{\Omega}^1_{\Z_{k-1}} [-2] & \textnormal{if $k=n-1$,}\\
I\underline{\Omega}^1_{\Z_{k-1}} [-2]\oplus I\underline{\Omega}^0_{\Z_{k-1}} [-3] & \textnormal{otherwise.}
\end{cases}
\end{equation}
Taking the long exact sequence of the triangle, we have $\mathcal{H}^0(\underline{\Omega}^2_{\Z_k})\cong \mathcal{H}^0(I\underline{\Omega}^2_{\Z_k})$, and a long exact sequence
\begin{equation}\label{eq:lesImp}
0\to \mathcal{H}^1(\underline{\Omega}^2_{\Z_k})\to \mathcal{H}^1(I\underline{\Omega}^2_{\Z_k})\overset{\alpha}\to \mathcal{H}^2(K_{k-1})\to \mathcal{H}^2(\underline{\Omega}^2_{\Z_k})\to \mathcal{H}^2(I\underline{\Omega}^2_{\Z_k})\overset{\beta}\to \mathcal{H}^3(K_{k-1})\to \mathcal{H}^3(\underline{\Omega}^2_{\Z_k})\to 0
\end{equation}
and 
\begin{equation}\label{2db4}
\mathcal{H}^q(\underline{\Omega}^2_{\Z_k})=0\, \textrm{for $q\geq 4$.}
\end{equation}
From Section \ref{ICDBSec}, there is the following description as $\C[\X]$-modules
\begin{equation}\label{eq:Kdes}
\mathcal{H}^3(K_{k-1})=\begin{cases}
\mathbb{C}[\Z_{k-2}] & \textnormal{if $k=n-1$,}\\
\mathbb{C}[\Z_{k-2}]\oplus \mathbb{C}[\Z_{k-1}]   & \textnormal{otherwise.}
\end{cases}
\end{equation}
In what follows, we set $P_k:=\operatorname{Proj}(\mathbb{ C}[\Z_k])$ and $L:=\mathcal{O}_{P_k}(1)$. We recall the map $\delta_3$ from Corollary \ref{cor:les}.

\begin{proposition}\label{beta}
The following statements hold:
\begin{enumerate}
    \item The map $\beta$ is an isomorphism. In particular, $\mathcal{H}^3(\underline{\Omega}^2_{\Z_k})=0$.
    \item The map $\delta_3=0$. In particular, \eqref{h2io2} holds.
\end{enumerate} 
\end{proposition}

\begin{proof}
The long exact sequence \eqref{delta} implies that there is a surjection  
\begin{equation}
H^2\left(\mathbb{G},\Omega^2_{\mathbb{G}}\otimes \Sym(V_1\otimes \mathcal{Q}_2) \right)\twoheadrightarrow    H^2(\Y,\Omega^2_{\Y})\cong \mathcal{H}^2(I\underline{\Omega}^2_{\Z_k}),
\end{equation}
where by \eqref{o2s2}, we have, as $\GL$-representations
\[
H^2(\mathbb{G},\Omega^2_{\mathbb{G}}\otimes \Sym(V_1\otimes \mathcal{Q}_2))=\begin{cases}
\mathbb{C}[\Z_{k-2}] & \textnormal{if $k=n-1$,}\\
\mathbb{C}[\Z_{k-2}]\oplus \mathbb{C}[\Z_{k-1}]   & \textnormal{otherwise.}    
\end{cases}
\]
By (\ref{eq:Kdes}), the codomain of $\beta$ has the same representation structure as $H^2(\mathbb{G},\Omega^2_{\mathbb{G}}\otimes \Sym(V_1\otimes \mathcal{Q}_2))$ and is generated in degree zero as a $\C[\X]$-module. Therefore, to show (1) and (2), it suffices to show that $\beta$ is a surjection in degree zero. To this end, recall from \cite[Theorem 2.6]{PopaShen} that 
\begin{equation}\label{psf}
\mathcal{H}^i(\underline{\Omega}^j_{\Z_k})\cong\bigoplus_{m\geq 1}\mathbb{ H}^i(\underline{\Omega}^j_{P_k}\otimes L^{\otimes m})\oplus\bigoplus_{m\geq 1} \mathbb{ H}^i(\underline{\Omega}_{P_k}^{j-1}\otimes L^{\otimes m})\,\textrm{ for all }j\geq 1.
\end{equation}
It follows immediately from the above that $\mathcal{H}^3(\underline{\Omega}^2_{\Z_k})_0=0$ noting that $m=0$ does not appear in the formula, whence the exact sequence (\ref{eq:lesImp}) gives the required surjection.
\end{proof}


We now aim to show that $\alpha$ is an isomorphism. 

\begin{lemma}\label{1v}
$\mathcal{H}^1(\underline{\Omega}^2_{\Z_k})_1=0$.   
\end{lemma}
\begin{proof}
 
Since $\Z_k$ is pre-$1$-Du Bois by Theorem \ref{1DB}, it follows that $\bb{H}^{1}(P_{k}, \duBois_{P_{k}}^{1} \otimes L) = 0$ by \eqref{psf}. Therefore, $\mathcal{H}^1(\underline{\Omega}^2_{\Z_k})_1\cong\mathbb{ H}^1(\underline{\Omega}^2_{P_k}\otimes L)$ using \eqref{psf} again. Note that $P_k$ is covered by affine open sets $\Z_{k-1}'\times \mathbb{ C}^{m+n-2}$, whence it has rational and pre-$1$-Du Bois singularities. Arguing inductively on $k$, we can assume that
$$\underline{\Omega}^2_{P_k}\cong \mathcal{H}^0(\underline{\Omega}_{P_k}^2)\cong\Omega_{P_k}^{[2]},$$
where the last equality follows from \cite{KS}, which gives us 
\begin{equation}
\Gamma(\mathcal{H}^1(\underline{\Omega}^2_{\Z_k}))_1\cong{ H}^1({\Omega}^{[2]}_{P_k}\otimes L).
\end{equation}
Thus, it is enough to show that ${ H}^1(P_k,{\Omega}^{[2]}_{P_k}\otimes L)=0$. To this end, we consider the natural maps
\[
\begin{tikzcd}
\overline{Y}:=\operatorname{Proj}_{\mathbb{G}}(\operatorname{Sym}(V_1\otimes\mathcal{Q}_2))\arrow[r, "\pi^{\overline{Y}}"]\arrow[d,"\overline{f}"] & \mathbb{G}\\
    P_k & 
\end{tikzcd}
\]

We set $\overline{L}=\overline{f}^{*}L=\mathcal{O}_{\overline{Y}}(1)$ and we need the following
\begin{claim}\label{claim:projective-twoforms}
$H^1(\overline{Y},\Omega_{\overline{Y}}^2\otimes \overline{L})=0$.
\end{claim}

\begin{proof}
Write $\pi=\pi^{\overline{Y}}$.
The relative cotangent sequence
$$0\to\pi^*\Omega_{\mathbb{G}}^1\to \Omega_{\overline{Y}}^1\to\Omega^1_{\overline{Y}/\mathbb{G}}\to 0$$ gives a filtration 
$F^0=\Omega^2_{\overline{Y}}\otimes\overline{L}\supseteq F^1\supseteq F^2=\pi^*\Omega^2_{\mathbb{G}}\otimes\overline{L}$ that fits into the exact sequences 
$$0\to F^1\to \Omega^2_{\overline{Y}}\otimes\overline{L}\to \Omega^2_{\overline{Y}/\mathbb{G}}\otimes\overline{L}\to 0,$$
$$0\to \pi^*\Omega^2_{\mathbb{G}}\otimes\overline{L}\to F^1\to \pi^*\Omega^1_{\mathbb{G}}\otimes
\Omega^1_{\overline{Y}/\mathbb{G}}\otimes\overline{L}\to 0.$$
On each fiber of $\pi$, the vector bundles $\pi^*\Omega^2_{\mathbb{G}}\otimes\overline{L}$, $\pi^*\Omega^1_{\mathbb{G}}\otimes
\Omega^1_{\overline{Y}/\mathbb{G}}\otimes\overline{L}$, and $\Omega^2_{\overline{Y}/\mathbb{G}}\otimes\overline{L}$ restrict to $$\mathcal{O}_{\mathbb{ P}^{mk-1}}(1)^{\oplus \binom{\dim\mathbb{G}}{2}},\,\, 
\Omega^1_{\mathbb{P}^{mk-1}}(1)^{\oplus \dim\mathbb{G}},\,\,\textrm{ and
}\,\,\Omega^2_{\mathbb{P}^{mk-1}}(1)$$ respectively.
The first one has no higher cohomology. The last two have no cohomology by Bott's theorem.  Consequently, using the above exact sequences and projection formula, we obtain
\[
\mathbb{R}\pi_*
\left(\Omega^2_{\overline{Y}}\otimes\overline{L}\right)
\cong
\Omega^2_{\mathbb{G}}\otimes V_1\otimes\mathcal{Q}_2.
\]
It now follows from the Leray Spectral Sequence that
\[
H^1\left(\overline{Y},
\Omega^2_{\overline{Y}}\otimes\overline{L}\right)
\cong
V_1\otimes
H^1\left(\mathbb{G},
\Omega^2_{\mathbb{G}}\otimes\mathcal{Q}_2\right).
\]
The latter group vanishes by Bott's theorem. Indeed,
\[
\Omega^2_{\mathbb{G}}
=
\left(\bigwedge^2\mathcal{Q}_2^*
      \otimes\operatorname{Sym}^2\mathcal{R}_2\right)
\oplus
\left(\operatorname{Sym}^2\mathcal{Q}_2^*
      \otimes\bigwedge^2\mathcal{R}_2\right),
\]
and Pieri's rule shows that, after tensoring by $\mathcal{Q}_2$,
each summand either has no cohomology or has its only nonzero
cohomology in degree two.
\end{proof}

We continue with the proof of Lemma \ref{1v}. Set $U_k:=(P_k)_{\operatorname{sm}}$ and $j_k:U_k\to P_k$ to be the inclusion. Since $\overline{f}$ is a resolution and $P_k$ has rational singularities, the injective map $$\overline{f}_*\Omega_{\overline{Y}}^2\hookrightarrow (j_k)_*\Omega_{U_k}^2\cong\Omega_{P_k}^{[2]}$$
is an isomorphism by \cite[Corollary 1.8]{KS}.
Consequently the Leray Spectral Sequence $$E_2^{i,j}:=H^i(P_k,R^j\overline{f}_*(\Omega_{\overline{Y}}^2\otimes\overline{L}))\implies H^{i+j}(\overline{Y},\Omega_{\overline{Y}}^2\otimes\overline{L}),$$
being a first quadrant sequence, gives the inclusion $$E_2^{1,0}=H^1(P_k,\Omega_{P_k}^{[2]}\otimes L)\hookrightarrow H^1(\overline{Y},\Omega_{\overline{Y}}^2\otimes\overline{L}).$$
The assertion follows from Claim \ref{claim:projective-twoforms}.
\end{proof}

By virtue of Proposition \ref{beta}, we have the exact sequence 
\begin{equation}\label{modified}
0\to \mathcal{H}^1(\underline{\Omega}^2_{\Z_k})\to \mathcal{H}^1(I\underline{\Omega}^2_{\Z_k})\overset{\alpha}\to \mathcal{H}^2(K_{k-1})\to \mathcal{H}^2(\underline{\Omega}^2_{\Z_k})\to 0.
\end{equation}

For the following statement, we recall the map $\delta_1$ from Corollary \ref{cor:les}.
\begin{proposition}
    The map
$\alpha:\mathcal{H}^1(I\underline{\Omega}^2_{\Z_k})\overset{\alpha}\to \mathcal{H}^2(K_{k-1})$  is an isomorphism. In particular,
\begin{enumerate}
    \item $\Z_k$ has pre-$2$-Du Bois singularities.
    \item  The map $\delta_1=0$. Also, as $\CC[\X]$-modules, we have $\mathcal{H}^1(I\underline{\Omega}^2_{\Z_k})\cong\Omega^1_{\Z_{k-1}}$.
\end{enumerate}
\end{proposition}
\begin{proof}
By (\ref{eq:Kdescrip}) and Theorem \ref{1DB}, we have that, as $\GL$-equivariant $\C[\X]$-modules
\[
\mathcal{H}^2(K_{k-1})\cong \mathcal{H}^0(I\underline{\Omega}^1_{\Z_{k-1}})\cong \Omega^1_{\Z_{k-1}}.
\]
In particular, the codomain of $\alpha$ is generated in degree one by \eqref{e:conormal}. On the other hand, Proposition \ref{prop:noB} and \eqref{delta} show that, as representations:
\[
\mathcal{H}^1(I\underline{\Omega}^2_{\Z_k})\subseteq A\oplus H^1(\mathbb{G},N).
\]
Since $H^1(\mathbb{G},N)$ is a quotient of $H^1\left(\mathbb{G},\left(\Omega^1_{\mathbb{G}}\otimes V_1\otimes \mathcal{Q}_2\right)\otimes\Sym(V_1\otimes \mathcal{Q}_2)\right)$ by \eqref{delta1}, and as representations
\[
\Omega^1_{\Z_{k-1}}=A\oplus H^1\left(\mathbb{G},\left(\Omega^1_{\mathbb{G}}\otimes V_1\otimes \mathcal{Q}_2\right)\otimes\Sym(V_1\otimes \mathcal{Q}_2)\right),
\]
by \eqref{remsum}, we deduce that $\mathcal{H}^1(I\underline{\Omega}^2_{\Z_k})$ is a subrepresentation of $\Omega^1_{\Z_{k-1}}$.
Altogether, we conclude that the domain of $\alpha$ is a subrepresentation of the codomain of $\alpha$.

We now show that $\alpha$ is an isomorphism in degree $\leq 1$. It is clearly an isomorphism in degree $0$ by Popa--Shen formula \eqref{psf} and \eqref{modified}.
Taking degree one in
(\ref{ses2}) gives
\[
N_1\cong
\Omega^1_{\mathbb{G}}\otimes V_1\otimes\mathcal{Q}_2.
\]
By Bott's theorem,
\[
H^1(\mathbb{G},N)_1
\cong
V_1\otimes
H^1\left(\mathbb{G},
\Omega^1_{\mathbb{G}}\otimes\mathcal{Q}_2\right)
\cong V_1\otimes V_2.
\]
On the other hand, the Bott calculations above give
\[
H^1\left(\mathbb{G},
\Omega^2_{\mathbb{G}}\otimes
\operatorname{Sym}(V_1\otimes\mathcal{Q}_2)\right)_1
=
V_1\otimes
H^1\left(\mathbb{G},
\Omega^2_{\mathbb{G}}\otimes\mathcal{Q}_2\right)
=0.
\]
Since $\delta_3=0$ by Proposition \ref{beta}, \eqref{delta} therefore gives
\[
\mathcal{H}^1(I\underline{\Omega}^2_{\Z_k})_1
\cong H^1(\mathbb{G},N)_1
\cong V_1\otimes V_2.
\]
Moreover,
\[
\mathcal{H}^2(K_{k-1})_1
\cong (\Omega^1_{\Z_{k-1}})_1
\cong V_1\otimes V_2.
\]
By Lemma \ref{1v} and (\ref{eq:lesImp}), $\alpha$ is
injective in degree one. Since its source and target have
the same dimension in that degree, it is an isomorphism
in degree one.

Since the codomain of $\alpha$ is generated in degree
one, we conclude that $\alpha$ is surjective. Since the domain of $\alpha$ is a subrepresentation of the codomain, we conclude that $\alpha$ is an isomorphism.

The exact sequence
\eqref{modified}, Proposition \ref{beta} and \eqref{2db4} now show that $\Z_k$ has pre-$2$-Du Bois singularities, which gives (1). This immediately gives the other assertion (2) as well; in particular, it also implies that
\begin{equation}\label{eq:delta2Image}
\operatorname{im}(\delta_2)=B,
\end{equation}
which we use in the proof of the next result.
\end{proof}

This completes the proof of Theorem \ref{thm:idb2} and all except the last part of Theorem \ref{thm:db2}. Before turning to the question of strict-$2$-Du Bois singularities, let us point out that in the determinantal hypersurface case, there is an alternate way of proving the pre-$2$-Du Bois property. We thank Mircea Musta\c{t}\u{a} for the following. 

\begin{remark}\label{mircea}
Assume $m=n\geq 2$ and consider $\Z_{n-1}$. Since $\Z_{n-1}$ is a hypersurface in $\X$, the first local cohomology $\cM = \cH^{1}_{\Z_{n-1}}(\cO_{\X})$ carries the Hodge filtration and the pole order filtration, and they are precisely compared by the Hodge ideals \cite{MPhodge}. More precisely, the calculation of the Hodge ideals for determinantal hypersurfaces in \cite{perlmanraicu}*{Theorem 1.1} gives us that
$$ F_{0} \cM = \cO_{\X}(\Z_{n-1})/\cO_{\X}, \quad F_{1}\cM = \cO_{\X}(2 \Z_{n-1})/\cO_{\X}, \quad F_{2} \cM = I_{n-1}\cdot \cO_{\X}(3 \Z_{n-1})/\cO_{\X},$$
where $I_{n-1}$ is the ideal defined by the $(n-1)\times (n-1)$-minors, hence $V(I_{n-1}) =\Z_{n-2}$.
From this, we have an exact triangle
$$ \Gr_{2-n^{2}}^{F} \DR_{\X}\cM \to \Gr_{2-n^{2}}^{P} \DR_{\X} \cM \to \cO_{\Z_{n-2}} \otimes \omega_{\X}(3\Z_{n-1})\xrightarrow{+1},$$
where the middle term is the graded de Rham complex with respect to the pole order filtration. Applying $\RR \SheafHom_{\cO_{\Z_{n-1}}}(-, \omega_{\Z_{n-1}})$ to this triangle, we have (using that $\omega_{\X}(3\Z_{n-1})=\mathcal{O}_X\otimes (\det V_1\otimes \det V_2)^{\otimes (n-3)}$):
$$ \RR \SheafHom_{\cO_{\Z_{n-1}}}(\cO_{\Z_{n-2}}, \omega_{\Z_{n-1}})\otimes (\det V_1\otimes \det V_2)^{3-n} \to \Omega_{\Z_{n-1}}^{2}[-2] \to \duBois_{\Z_{n-1}}^{2}[-2] \xrightarrow{+1}.$$
Since $\Z_{n-2}$ is Cohen--Macaulay and $\codim_{\Z_{n-1}}(\Z_{n-2}) = 3$, the first term only has cohomology in degree three. As the middle term has cohomology only in degree two, we conclude that $\mathcal{H}^j(\duBois_{\Z_{n-1}}^{2})=0$ for $j\geq 1$.
\end{remark}

We now turn to the question of strict-$2$-Du Bois singularities.
\begin{theorem}\label{thm:notstrict2}
For all $1\leq k\leq n-1$, the variety $\Z_k$ is not strict-$2$-Du Bois. 
\end{theorem}

\begin{proof}
It suffices to show that the representation
$W:=\bigwedge^{k+1}V_1\otimes\bigwedge^{k+1}V_2$
appears in $\mathcal{H}^0(\underline{\Omega}^2_{\Z_k})$
but does not appear in $\Omega^2_{\Z_k}$. 

Let $S=\C[\X]$ and let $R=\C[\Z_k]=S/I$ for ease of notation.
Taking the second exterior power of (\ref{e:conormal}) gives an exact sequence
\begin{equation}\label{eq:secWedgCon}
\left(I/I^{(2)}\right)\otimes_R
\left(\Omega^1_{\X}\otimes_{S}R\right)
\longrightarrow
\bigwedge\nolimits_R^2
\left(\Omega^1_{\X}\otimes_{S}R\right)
\longrightarrow
\Omega^2_{\Z_k}
\longrightarrow0.
\end{equation}
Since $I/I^{(2)}$ is zero in degrees
smaller than $k+1$ (\ref{ImodIsymb}) and
$\Omega^1_{\X}\otimes_{S}R$ is zero in degrees
smaller than one, the first term of (\ref{eq:secWedgCon}) is zero in degrees
smaller than $k+2$. Therefore,
\[
\left(
\bigwedge\nolimits_R^2
\left(\Omega^1_{\X}\otimes_{S}R\right)
\right)_{k+1}
\overset{\sim}{\longrightarrow}
(\Omega^2_{\Z_k})_{k+1}.
\]
We use this isomorphism to show that $W$ does not appear in $(\Omega^2_{\Z_k})_{k+1}$ (which implies that $W$ does not appear in $\Omega^2_{\Z_k}$). Since $\Omega^1_{\X}\otimes_S R$ is free over $R$
with generators $V_1\otimes V_2$ in degree one, we have
\[
\left(
\bigwedge\nolimits_R^2
\left(\Omega^1_{\X}\otimes_S R\right)
\right)_{k+1}
\cong
R_{k-1}\otimes_{\C}\bigwedge^2(V_1\otimes V_2).
\]
Moreover, $R_{k-1}=S_{k-1}$, since $I$ has no
elements of degree $k-1$. Thus
\[
(\Omega^2_{\Z_k})_{k+1}
\cong
\operatorname{Sym}^{k-1}(V_1\otimes V_2)
\otimes\bigwedge^2(V_1\otimes V_2).
\]
By Cauchy's formula,
\[
\operatorname{Sym}^{k-1}(V_1\otimes V_2)
=
\bigoplus_{\lambda\in \mathcal{P}_n,\;|\lambda|=k-1}
\mathbb{S}_{\lambda}V_1\otimes
\mathbb{S}_{\lambda}V_2,
\]
and
\[
\bigwedge^2(V_1\otimes V_2)
=
\left(\operatorname{Sym}^2V_1\otimes\bigwedge^2V_2\right)
\oplus
\left(\bigwedge^2V_1\otimes\operatorname{Sym}^2V_2\right).
\]
For $i=1,2$, Pieri's rule shows that
$\mathbb{S}_{\lambda}V_i\otimes\operatorname{Sym}^2V_i$
cannot contain $\bigwedge^{k+1}V_i$: the partition
$(1^{k+1})$ cannot be obtained from $\lambda$ by
adding a horizontal strip of size two, since its
boxes all lie in one column.
The first summand therefore cannot contribute the
$\bigwedge^{k+1}V_1$-factor of $W$, and the second
cannot contribute its $\bigwedge^{k+1}V_2$-factor.
Hence $W$ does not appear in $(\Omega^2_{\Z_k})_{k+1}$.

To complete the proof, we show that $W$ appears in $\mathcal{H}^0(\underline{\Omega}^2_{\Z_k})$. When $k=1$, taking $p=l=2$ and $t=t'=1$ in
(\ref{eq:rankone-h0}) shows that $W$ appears in $\mathcal{H}^0(\underline{\Omega}^2_{\Z_1})$.
This proves the assertion for $k=1$, so we assume $k\geq2$
for the remainder of the proof. By (\ref{eq:mixedDecomposition}), the degree-$(k+1)$
part of the first term of (\ref{ses2}) contains
\begin{equation}\label{eq:summandwithW}
(V_1\otimes\mathcal{R}_2)\otimes
\operatorname{Sym}^k(V_1\otimes\mathcal{Q}_2),
\end{equation}
as a direct summand. Cauchy's formula gives
\[
\operatorname{Sym}^k(V_1\otimes\mathcal{Q}_2)
=
\bigoplus_{\substack{\lambda\in \mathcal{P}_k\\|\lambda|=k\\}}
\mathbb{S}_{\lambda}V_1\otimes
\mathbb{S}_{\lambda}\mathcal{Q}_2.
\]
Taking $\lambda=(1^k)$, we obtain the following direct summand of (\ref{eq:summandwithW}):
\[
\left(V_1\otimes\bigwedge^kV_1\right)
\otimes\mathcal{R}_2\otimes\det(\mathcal{Q}_2).
\]
By Pieri's rule, $V_1\otimes\bigwedge^kV_1$ contains
$\bigwedge^{k+1}V_1$. Thus the degree-$(k+1)$ part
of the first term of (\ref{ses2}) contains
\[
\bigwedge^{k+1}V_1\otimes
\mathcal{R}_2\otimes\det(\mathcal{Q}_2),
\]
as a direct summand. The weight $\gamma$ associated to
$\det(\mathcal{Q}_2)\otimes\mathcal{R}_2$ is
$\gamma=(1^k,1,0^{n-k-1})$, which is dominant.
Bott's theorem therefore gives
\begin{equation}\label{eq:strict2Bott}
H^0\left(\mathbb{G},
\det(\mathcal{Q}_2)\otimes\mathcal{R}_2\right)
\cong\bigwedge^{k+1}V_2.
\end{equation}
Consequently, $W$ appears in
\[
H^0\left(\mathbb{G},
\left(\Omega^1_{\mathbb{G}}\otimes V_1
\otimes\mathcal{Q}_2\right)\otimes
\operatorname{Sym}^k(V_1\otimes\mathcal{Q}_2)\right).
\]
The injection on global sections induced by
(\ref{ses2}) shows that this copy of $W$ is a
subrepresentation of $H^0(\mathbb{G},N)_{k+1}$. We next use the long exact sequence associated to
(\ref{ses1}), which gives
\begin{equation}\label{eq:strict2Connecting}
H^0(\Y,\Omega^2_{\Y})_{k+1}
\longrightarrow H^0(\mathbb{G},N)_{k+1}
\overset{\delta_2}{\longrightarrow}
H^1\left(\mathbb{G},
\Omega^2_{\mathbb{G}}\otimes
\operatorname{Sym}^{k+1}(V_1\otimes\mathcal{Q}_2)\right).
\end{equation}
By (\ref{eq:delta2Image}), the image of $\delta_2$
is $B$. Every $\GL(V_1)$-factor appearing in $B$
is indexed by a partition with at most $k$ rows.
Thus $W$ does not appear in $B$. Since $\delta_2$
is equivariant, it vanishes on the copy of $W$
constructed above. Exactness of
(\ref{eq:strict2Connecting}) therefore shows that
$W$ is a subrepresentation of
$H^0(\Y,\Omega^2_{\Y})_{k+1}$. Finally, Theorem \ref{thm:db2} and
(\ref{eq:smallResolutionDB}) give
\[
\mathcal{H}^0(\underline{\Omega}^2_{\Z_k})
\cong H^0(\Y,\Omega^2_{\Y}).
\]
Thus $W$ appears in
$\mathcal{H}^0(\underline{\Omega}^2_{\Z_k})$,
whereas it does not appear in $\Omega^2_{\Z_k}$.
\end{proof}

\section{Failure of the pre-$3$-Du Bois property}\label{sec:failure3}

By Theorem \ref{Z1}, the variety $\Z_1$ is pre-$p$-Du Bois for all $p\geq 0$. We show that this fails for higher rank loci.
The goal of this section is to prove the following result.

\begin{theorem}\label{thm:notpre3}
Suppose that $2\leq k\leq n-1$. Then
\[
\mathcal{H}^1(\underline{\Omega}^3_{\Z_k})\neq0.
\]
In particular, $\Z_k$ is not pre-$3$-Du Bois. Moreover
\begin{equation}
\operatorname{Supp}( \mathcal{H}^1(\underline{\Omega}^3_{\Z_k}))=\Z_{k-2},\quad   2\leq k\leq n-1.
\end{equation}
\end{theorem}

We first point out some consequences:

\begin{remark}\label{MPQ}
Musta\c{t}\u{a}--Popa in \cite[Question 5.10]{MP4} asked if $$\cH^i(\duBois_Z^p)=0\textrm{ for }0<i<\dim Z-\dim Z_{\operatorname{sing}}-p-1$$ for an arbitrary Cohen--Macaulay variety, a result that is known to hold for LCI by \cite[Corollary 5.8]{MP4}. Consider $\Z_2$ when $m=n+1$ and $n\geq 4$. Then for $p=3$, this question amounts to asking if $\cH^i(\duBois_{\Z_2}^3)=0$  for $0<i<2n-6$. Whence we obtain a negative answer to this question of Musta\c{t}\u{a}--Popa by Theorem \ref{thm:notpre3}. These examples are even strict-$1$-Du Bois and have rational singularities. We note that \cite[Question 5.10]{MP4} was answered in the negative by \cite[Example 7.9]{PSV} with cone examples with rational singularities.
\end{remark}

Let us now proceed to the proof of Theorem \ref{thm:notpre3}. We first treat the case $k=2$. We will show that the representation
$\bigwedge^3V_1\otimes\bigwedge^3V_2$ appears with multiplicity one in
$\mathcal{H}^1(\underline{\Omega}^3_{\Z_2})$. Then we use this and the inductive structure of determinantal varieties to show that $\mathcal{H}^1(\underline{\Omega}^3_{\Z_k})\neq0$ for all $k\geq 2$. We first record an important fact about the cohomology of $I\underline{\Omega}^p_{\Z_1}$.

\begin{lemma}\label{lem:rankone-no-wedge3}
Suppose that $m\geq n\geq3$. For $0\leq p\leq2$ and all $q$, the
representation $\bigwedge^3V_1\otimes\bigwedge^3V_2$ does not occur in
$\mathcal{H}^q(I\underline{\Omega}^p_{\Z_1})$.
\end{lemma}

\begin{proof}
This is an immediate consequence of Theorem \ref{Z1}.
\end{proof}

\begin{lemma}\label{lem:ranktwo-hodge-h0}
Suppose that $m\geq n\geq 3$. Then the representation $\bigwedge^3V_1\otimes\bigwedge^3V_2$ appears in $\mathcal{H}^0(I\underline{\Omega}^3_{\Z_2})$.
\end{lemma}

\begin{proof}
For ease of notation, write $W=\bigwedge^3V_1\otimes\bigwedge^3V_2$. Let $c=c_2=(m-2)(n-2)$, $d=d_2=2(m+n-2)$, and let $D_2$ be the
$\mathcal{D}_{\X}$-module underlying $IC^H_{\Z_2}$. Recall that $$I\underline{\Omega}^3_{\Z_2}=\left[\Gr^F_{-3}D_2\to\Omega_{\X}^1\otimes_{\mathcal{O}}\Gr^F_{-2}D_2\to\cdots\to\omega_{\X}\otimes_{\mathcal{O}}\Gr^F_{mn-3}D_2\right][3+c].$$ Equipping
$D_2$ with the Hodge filtration $F_{\bullet}$ which starts
in level $c$, and using representation structures, we see that $I\underline{\Omega}^3_{\Z_2}$ is represented by the complex $$G^{\bullet}=\left[\bigwedge^{c+3}(V_1\otimes V_2)
\otimes\Gr^F_{c}D_2\to\bigwedge^{c+4}(V_1\otimes V_2)
\otimes\Gr^F_{c+1}D_2\to\cdots\to\bigwedge^{mn}(V_1\otimes V_2)
\otimes\Gr^F_{mn-3}D_2\right],$$ concentrated in degrees $0,\cdots, d-3$. Hence, the complex $G^{\bullet}$  has term in cohomological degree $q$ given by 
\begin{equation}\label{eq:ranktwo-hodge-terms}
G^q=
\bigwedge^{c+3+q}(V_1\otimes V_2)
\otimes\Gr^F_{c+q}D_2,
\end{equation}
and we have $G^{-1}=0$.
Thus it suffices to show that $W$ appears in the kernel of
$G^0\to G^1$.

We recall the description of $\Gr^F_{c+q}D_2$
from \cite[Theorem 3.1]{perlmanraicu} (see Section \ref{PR}). Its irreducible
summands are indexed by dominant weights
$\lambda=(\lambda_1,\ldots,\lambda_n)$ satisfying
\begin{equation}\label{eq:ranktwo-hodge-weights}
\lambda_2\geq 2-n,\qquad
\lambda_3\leq 2-m,\qquad
\sum_{i=3}^n\lambda_i=-c-q.
\end{equation}
The summand indexed by $\lambda$ is
\begin{equation}\label{eq:ranktwo-hodge-summand}
\mathbb S_{\lambda(2)}V_1\otimes\mathbb S_{\lambda}V_2,
\end{equation}
where
\[
\lambda(2)=
(\lambda_1,\lambda_2,(2-n)^{m-n},
\lambda_3+m-n,\ldots,\lambda_n+m-n).
\]

Let
\[
\lambda^0=(1,-1,(2-m)^{n-2}),
\]
and let $U_0$ be the summand of
$\Gr^F_cD_2$ indexed by $\lambda^0$ as in
(\ref{eq:ranktwo-hodge-summand}). The action of
$V_1^*\otimes V_2^*$ on $\Gr_{c}^{F}D_{2}$ induces the differential
$G^0\to G^1$. By Pieri's rule, a $V_2$-weight appearing in
the image of $U_0$ is obtained from $\lambda^0$ by
subtracting one from a single entry. By
(\ref{eq:ranktwo-hodge-weights}), the only such weight in
$\Gr^F_{c+1}D_2$ is
\[
\lambda^1=(1,-1,(2-m)^{n-3},1-m).
\]
Let $U_1$ be the summand of $\Gr^F_{c+1}D_2$ indexed by $\lambda^1$.
Therefore, the differential in $G^{\bullet}$ maps
\[
\bigwedge^{c+3}(V_1\otimes V_2)\otimes U_0
\quad\textnormal{into}\quad
\bigwedge^{c+4}(V_1\otimes V_2)\otimes U_1.
\]

We compute the multiplicity of $W$ in these two
representations. Write $\alpha'$ for the transpose of a
partition $\alpha$, and write $\gamma^\vee$ for the dual of
a dominant weight $\gamma$. For $\lambda=\lambda^0$ or $\lambda=\lambda^1$, the skew Cauchy formula gives
\[
\bigwedge^r(V_1\otimes V_2)\otimes \mathbb{S}_{\lambda(2)}V_1\otimes \mathbb{S}_{\lambda}V_2=\bigoplus_{\substack{|\alpha|=r\\\alpha\subseteq (n^m)}}\mathbb{S}_{\alpha}V_1\otimes \mathbb{S}_{\alpha'}V_2\otimes \mathbb{S}_{\lambda(2)}V_1\otimes \mathbb{S}_{\lambda}V_2,
\]
and by Pieri's rule, the summand indexed by $\alpha$ contributes
one copy of $W$ if and only if both
\begin{equation}\label{eq:ranktwo-hodge-pieri}
\alpha-\lambda(2)^\vee
\quad\textnormal{and}\quad
\alpha'-\lambda^\vee
\end{equation}
have entries in $\{0,1\}$ and each has exactly three
entries equal to one. 

First suppose that $n\geq 4$. For $\lambda^0$, the two
weights subtracted in (\ref{eq:ranktwo-hodge-pieri}) are
\[
(\lambda^0(2))^\vee=((n-2)^{m-2},1,-1),
\qquad
(\lambda^0)^\vee=((m-2)^{n-2},1,-1).
\]
The following two partitions and their transposes satisfy
(\ref{eq:ranktwo-hodge-pieri}):
\[
\begin{array}{c|c}
\alpha & \alpha'\\ \hline
(n-1,(n-2)^{m-3},2,0)
&
((m-1)^2,(m-2)^{n-4},1,0)
\\
((n-1)^2,(n-2)^{m-4},1,0)
&
(m-1,(m-2)^{n-3},2,0).
\end{array}
\]
Both partitions have size $c+3$ and lie in $(n^m)$. 
For the first row of the table, the two differences in
(\ref{eq:ranktwo-hodge-pieri}) are
\[
(1,0^{m-3},1,1)
\quad\textnormal{and}\quad
(1,1,0^{n-3},1),
\]
respectively. For the second row, the differences are
\[
(1,1,0^{m-3},1)
\quad\textnormal{and}\quad
(1,0^{n-3},1,1).
\]
Thus each row contributes one copy of $W$. Since the two
partitions are distinct, $W$ appears at least twice in
\[
\bigwedge^{c+3}(V_1\otimes V_2)\otimes U_0.
\]

For $\lambda^1$, the two weights subtracted in
(\ref{eq:ranktwo-hodge-pieri}) are
\[
(\lambda^1(2))^\vee=
(n-1,(n-2)^{m-3},1,-1),
\qquad
(\lambda^1)^\vee=
(m-1,(m-2)^{n-3},1,-1).
\]
Suppose that a partition $\alpha$ contributes a copy of
$W$. By the last entries in
(\ref{eq:ranktwo-hodge-pieri}), we have
\[
\alpha_m+1\in\{0,1\},
\qquad
\alpha'_n+1\in\{0,1\}.
\]
Since the entries of $\alpha$ and $\alpha'$ are
nonnegative, this gives $\alpha_m=\alpha'_n=0$.
The equality $\alpha'_n=0$ implies $\alpha_1\leq n-1$,
whereas the first entry in
(\ref{eq:ranktwo-hodge-pieri}) gives
$\alpha_1\geq n-1$. Similarly,
$\alpha_m=0$ and the first entry on the $V_2$-side give
$\alpha'_1=m-1$. Therefore,
\[
\alpha_1=n-1,\qquad \alpha'_1=m-1.
\]

For $2\leq i\leq m-2$, we have
$\alpha_i\in\{n-2,n-1\}$, and
$\alpha_{m-1}\in\{1,2\}$. Set
\[
a=\#\{i\mid 2\leq i\leq m-2,\ \alpha_i=n-1\},
\qquad
b=\alpha_{m-1}-1.
\]
The first entry of
$\alpha-(\lambda^1(2))^\vee$ is zero and its last entry
is one. Since this difference has exactly three entries
equal to one, we obtain
\[
a+b=2,\qquad b\in\{0,1\}.
\]
Moreover, $\alpha_1=n-1$ and
$\alpha_{m-1}\leq2<n-1$, so
\[
\alpha'_{n-1}=1+a.
\]
The second-to-last entry of $(\lambda^1)^\vee$ is $1$.
Thus (\ref{eq:ranktwo-hodge-pieri}) gives
$\alpha'_{n-1}\leq2$, and hence $a\leq1$.
It follows that $a=b=1$. Since $\alpha$ is a partition,
the unique entry equal to $n-1$ among
$\alpha_2,\ldots,\alpha_{m-2}$ must be $\alpha_2$.
Consequently,
\[
\alpha=((n-1)^2,(n-2)^{m-4},2,0),
\qquad
\alpha'=((m-1)^2,(m-2)^{n-4},2,0).
\]
For this partition, the two differences in
(\ref{eq:ranktwo-hodge-pieri}) are
\[
(0,1,0^{m-4},1,1)
\quad\textnormal{and}\quad
(0,1,0^{n-4},1,1),
\]
respectively. Thus it contributes one copy of $W$,
and no other partition contributes. Therefore, $W$
appears exactly once in
\[
\bigwedge^{c+4}(V_1\otimes V_2)\otimes U_1.
\]

The differential in $G^{\bullet}$ is equivariant and maps
$\bigwedge^{c+3}(V_1\otimes V_2)\otimes U_0$ into
$\bigwedge^{c+4}(V_1\otimes V_2)\otimes U_1$.
Since $W$ appears at least twice in the former and
exactly once in the latter, its kernel contains at
least one copy of $W$. This proves the assertion
when $n\geq4$.

Finally, suppose that $n=3$. For $\lambda^0$, consider
\[
\alpha=(2,2,1^{m-3},0),
\qquad
\alpha'=(m-1,2,0).
\]
The two differences in
(\ref{eq:ranktwo-hodge-pieri}) are
\[
(1,1,0^{m-3},1)
\quad\textnormal{and}\quad
(1,1,1),
\]
respectively. Thus $W$ appears in
\[
\bigwedge^{c+3}(V_1\otimes V_2)\otimes U_0.
\]

For $\lambda^1$, the weights subtracted in
(\ref{eq:ranktwo-hodge-pieri}) are
\[
(\lambda^1(2))^\vee=(2,1^{m-2},-1),
\qquad
(\lambda^1)^\vee=(m-1,1,-1).
\]
Suppose that a partition $\alpha$ contributes a copy
of $W$ to
$\bigwedge^{c+4}(V_1\otimes V_2)\otimes U_1$.
As above, the last entries in
(\ref{eq:ranktwo-hodge-pieri}) force
$\alpha_m=\alpha'_3=0$.
Since $\alpha_m=0$, we have $\alpha'_1\leq m-1$,
while the first entry of $(\lambda^1)^\vee$ gives
$\alpha'_1\geq m-1$. Hence $\alpha'_1=m-1$.
On the other hand, $|\alpha|=c+4=m+2$, so
\[
\alpha'_2
=|\alpha'|-\alpha'_1-\alpha'_3
=(m+2)-(m-1)=3.
\]
This contradicts
$\alpha'_2-1\in\{0,1\}$ from
(\ref{eq:ranktwo-hodge-pieri}). Therefore, $W$ does not appear in
$\bigwedge^{c+4}(V_1\otimes V_2)\otimes U_1$.
By equivariance, the differential vanishes on the
copy of $W$ constructed in
$\bigwedge^{c+3}(V_1\otimes V_2)\otimes U_0$.
Thus $W$ appears in the kernel of $G^0\to G^1$,
which completes the proof.
\end{proof}

\begin{proposition}\label{prop:ranktwo-notpre3}
Suppose that $m\geq n\geq3$. The representation
$\bigwedge^3V_1\otimes\bigwedge^3V_2$ appears with multiplicity one in
$\mathcal{H}^1(I\underline{\Omega}^3_{\Z_2})$ and $\mathcal{H}^1(\underline{\Omega}^3_{\Z_2})$. Furthermore, $\operatorname{Supp}(\mathcal{H}^1(I\underline{\Omega}^3_{\Z_2}))=\Z_1$ and $\operatorname{Supp}(\mathcal{H}^1(\underline{\Omega}^3_{\Z_2}))=\Z_0$.
\end{proposition}

\begin{proof}
Let $W=\bigwedge^3V_1\otimes\bigwedge^3V_2$. We first show that $W$ appears with multiplicity one in $\mathcal{H}^1(I\underline{\Omega}^3_{\Z_2})$. Let
\[
\mathbb{G}=\mathbb{G}(2,V_2),\qquad
\Y=\operatorname{Spec}_{\mathbb{G}}\operatorname{Sym}(V_1\otimes\mathcal{Q}_2),
\]
and write $\pi:\Y\to\mathbb{G}$ for the projection. The map
$f:\Y\to\Z_2$ is the small resolution from Section
\ref{sec:small}. The relative cotangent sequence is
\begin{equation}\label{eq:ranktwo-cotangent}
0\longrightarrow\pi^*\Omega^1_{\mathbb{G}}
\longrightarrow\Omega^1_{\Y}
\longrightarrow\pi^*(V_1\otimes\mathcal{Q}_2)\longrightarrow0.
\end{equation}
For ease of notation, we set $\mathcal{E}=V_1\otimes\mathcal{Q}_2$. Taking the third exterior power of (\ref{eq:ranktwo-cotangent}),
pushing forward by $\pi$, and taking degree three gives four
successive quotients:
\begin{equation}\label{eq:ranktwo-threeform-quotients}
\Omega^3_{\mathbb{G}}\otimes\operatorname{Sym}^3\mathcal{E},
\qquad
\Omega^2_{\mathbb{G}}\otimes\mathcal{E}\otimes
\operatorname{Sym}^2\mathcal{E},\qquad
\Omega^1_{\mathbb{G}}\otimes\bigwedge^2\mathcal{E}\otimes\mathcal{E},
\qquad
\bigwedge^3\mathcal{E}.
\end{equation}
We determine which cohomology groups of these bundles contain
$W$. By Cauchy's formula and Pieri's rule, the coefficient of
$\bigwedge^3V_1$ in
$\bigwedge^b\mathcal{E}\otimes\operatorname{Sym}^{3-b}\mathcal{E}$
is
\begin{equation}\label{eq:ranktwo-wedge-coefficients}
\operatorname{Hom}_{\GL(V_1)}\left(
\bigwedge^3V_1,
\bigwedge^b\mathcal{E}\otimes\operatorname{Sym}^{3-b}\mathcal{E}
\right)
\cong
\begin{cases}
0 & \textnormal{if $b=0$,}\\
\mathbb{S}_{(2,1)}\mathcal{Q}_2 & \textnormal{if $b=1$,}\\
\operatorname{Sym}^3\mathcal{Q}_2\oplus
\mathbb{S}_{(2,1)}\mathcal{Q}_2 & \textnormal{if $b=2$,}\\
\operatorname{Sym}^3\mathcal{Q}_2 & \textnormal{if $b=3$.}
\end{cases}
\end{equation}
We are interested in
\begin{equation}\label{eq:ranktwo-threeform-coefficient}
\mathcal{M}:=\operatorname{Hom}_{\GL(V_1)}
\left(\bigwedge^3V_1,(\pi_*\Omega^3_{\Y})_3\right).
\end{equation}
By (\ref{eq:ranktwo-threeform-quotients}) and (\ref{eq:ranktwo-wedge-coefficients}), we have filtration $\mathcal{M}=\mathcal{M}^{0}\supseteq \mathcal{M}^1\supseteq \mathcal{M}^2\supseteq \mathcal{M}^3=0$ with successive quotients given by $$\mathcal{M}^0/\mathcal{M}^1=\operatorname{Sym}^3\mathcal{Q}_2,\,\, \mathcal{M}^1/\mathcal{M}^2=\Omega_{\mathbb{G}}^1\otimes (\operatorname{Sym}^3\mathcal{Q}_2\oplus
\mathbb{S}_{(2,1)}\mathcal{Q}_2),\,\,\textrm{ and }\mathcal{M}^2/\mathcal{M}^3=\mathcal{M}^2=\Omega_{\mathbb{G}}^2\otimes \mathbb{S}_{(2,1)}\mathcal{Q}_2.$$ Defining $\mathcal{N}=\mathcal{M}^0/\mathcal{M}^2$, the filtration of $\mathcal{M}$ described above gives
short exact sequences
\begin{equation}\label{eq:ranktwo-threeforms-ses1}
0\longrightarrow
\Omega^2_{\mathbb{G}}\otimes\mathbb{S}_{(2,1)}\mathcal{Q}_2
\longrightarrow\mathcal{M}\longrightarrow\mathcal{N}
\longrightarrow0,
\end{equation}
\begin{equation}\label{eq:ranktwo-threeforms-ses2}
0\longrightarrow
\Omega^1_{\mathbb{G}}\otimes
\left(\operatorname{Sym}^3\mathcal{Q}_2\oplus
\mathbb{S}_{(2,1)}\mathcal{Q}_2\right)
\longrightarrow\mathcal{N}\longrightarrow
\operatorname{Sym}^3\mathcal{Q}_2\longrightarrow0.
\end{equation}
We next compute the required cohomology on $\mathbb{G}$. Recall that
\begin{equation}\label{eq:ranktwo-base-forms}
\Omega^1_{\mathbb{G}}=\mathcal{Q}_2^*\otimes\mathcal{R}_2,
\qquad
\Omega^2_{\mathbb{G}}=
\left(\bigwedge^2\mathcal{Q}_2^*\otimes
\operatorname{Sym}^2\mathcal{R}_2\right)
\oplus
\left(\operatorname{Sym}^2\mathcal{Q}_2^*\otimes
\bigwedge^2\mathcal{R}_2\right).
\end{equation}
Since $\mathcal{R}_2$ has rank $n-2$, the term $\bigwedge^2\mathcal{R}_2$ only appears if $n\geq 4$.
Using (\ref{eq:ranktwo-base-forms}) and the fact that
$\mathcal{Q}_2$ has rank two, Pieri's rule gives
\begin{align}
\Omega^1_{\mathbb{G}}\otimes
\mathbb{S}_{(2,1)}\mathcal{Q}_2
&\cong
\left(\operatorname{Sym}^2\mathcal{Q}_2\oplus
\bigwedge^2\mathcal{Q}_2\right)\otimes\mathcal{R}_2,
\label{eq:ranktwo-bott-bundles1}\\
\Omega^1_{\mathbb{G}}\otimes
\operatorname{Sym}^3\mathcal{Q}_2
&\cong
\left(\mathbb{S}_{(3,-1)}\mathcal{Q}_2\oplus
\operatorname{Sym}^2\mathcal{Q}_2\right)\otimes\mathcal{R}_2,
\label{eq:ranktwo-bott-bundles2}\\
\Omega^2_{\mathbb{G}}\otimes
\mathbb{S}_{(2,1)}\mathcal{Q}_2
&\cong
\left(\mathcal{Q}_2\otimes\operatorname{Sym}^2\mathcal{R}_2\right)
\oplus
\left(\left(\mathbb{S}_{(2,-1)}\mathcal{Q}_2\oplus\mathcal{Q}_2\right)
\otimes\bigwedge^2\mathcal{R}_2\right).
\label{eq:ranktwo-bott-bundles3}
\end{align}
We apply Bott's theorem to calculate cohomology. In
(\ref{eq:ranktwo-bott-bundles1}), the weight
$(2,0,1,0,\ldots,0)$ has a repeated entry after adding $\rho$, whereas
$(1,1,1,0,\ldots,0)$ is dominant. In
(\ref{eq:ranktwo-bott-bundles2}), the only weight corresponding to nonzero cohomology is
$(3,-1,1,0,\ldots,0)$. After adding $\rho$, a single transposition
puts it in decreasing order, and subtracting $\rho$ gives
$(3,0,\ldots,0)$. In (\ref{eq:ranktwo-bott-bundles3}), the weight
$(1,0,2,0,\ldots,0)$ requires a single transposition and gives
$(1,1,1,0,\ldots,0)$. The other two weights are
$(2,-1,1,1,0,\ldots,0)$ and $(1,0,1,1,0,\ldots,0)$, both of
which have a repeated entry after adding $\rho$. 
Consequently,
\begin{align}
H^q\left(\mathbb{G},\Omega^1_{\mathbb{G}}\otimes
\mathbb{S}_{(2,1)}\mathcal{Q}_2\right)
&=\begin{cases}
\bigwedge^3V_2 & \textnormal{if $q=0$,}\\
0 & \textnormal{otherwise,}
\end{cases}
\label{eq:ranktwo-bott1}\\
H^q\left(\mathbb{G},\Omega^1_{\mathbb{G}}\otimes
\operatorname{Sym}^3\mathcal{Q}_2\right)
&=\begin{cases}
\operatorname{Sym}^3V_2 & \textnormal{if $q=1$,}\\
0 & \textnormal{otherwise,}
\end{cases}
\label{eq:ranktwo-bott2}\\
H^q\left(\mathbb{G},\Omega^2_{\mathbb{G}}\otimes
\mathbb{S}_{(2,1)}\mathcal{Q}_2\right)
&=\begin{cases}
\bigwedge^3V_2 & \textnormal{if $q=1$,}\\
0 & \textnormal{otherwise.}
\end{cases}
\label{eq:ranktwo-bott3}
\end{align}
Also, $$H^q(\mathbb{G},\operatorname{Sym}^3\mathcal{Q}_2)=
\begin{cases}
   \operatorname{Sym}^3V_2 & \textrm{if $q=0$,}\\
   0 & \textnormal{otherwise.}
\end{cases}$$ 
Consequently, using the long exact sequences of cohomology from (\ref{eq:ranktwo-threeforms-ses1}) and (\ref{eq:ranktwo-threeforms-ses2}), we obtain

\begin{equation}\label{np30}
0\to H^0\left(\mathbb{G},\mathcal{M}\right)\to H^0(\mathbb{G},\mathcal{N})\to H^1\left(\mathbb{G},\Omega^2_{\mathbb{G}}\otimes\mathbb{S}_{(2,1)}\mathcal{Q}_2\right)
\to H^1\left(\mathbb{G},\mathcal{M}\right)\to H^1(\mathbb{G},\mathcal{N})\to 0,
\end{equation}

\begin{equation}\label{np31}
\begin{array}{c}0\to H^0\left(\mathbb{G},\Omega^1_{\mathbb{G}}\otimes
\mathbb{S}_{(2,1)}\mathcal{Q}_2\right)\to H^0(\mathbb{G},\mathcal{N})\to H^0\left(\mathbb{G},\operatorname{Sym}^3\mathcal{Q}_2\right)\\
\to H^1\left(\mathbb{G},\Omega^1_{\mathbb{G}}\otimes
\operatorname{Sym}^3\mathcal{Q}_2\right)\to H^1(\mathbb{G},\mathcal{N})\to H^1\left(\mathbb{G},\operatorname{Sym}^3\mathcal{Q}_2\right)\to \cdots
\end{array}.
\end{equation}
It follows that
\begin{enumerate}
    \item $\bigwedge^3V_2$ has multiplicity one in $H^0(\mathbb{G},\mathcal{N})$ and multiplicity zero in $H^1(\mathbb{G},\mathcal{N})$,

    \item $\bigwedge^3V_2$ has multiplicity one in $H^1(\mathbb{G},\Omega^2_{\mathbb{G}}\otimes\mathbb{S}_{(2,1)}\mathcal{Q}_2),$

    \item $\bigwedge^3V_2$ appears in $H^1(\mathbb{G},\mathcal{M})$ if and only if the connecting map
    \[
    \delta:H^0(\mathbb{G},\mathcal{N})\to H^1(\mathbb{G},\Omega^2_{\mathbb{G}}\otimes\mathbb{S}_{(2,1)}\mathcal{Q}_2),
    \]
    is zero, in which case it appears with multiplicity one.
\end{enumerate}
Therefore, by (\ref{eq:ranktwo-threeform-coefficient}), to show that $W$ appears in $\mathcal{H}^1(I\underline{\Omega}^3_{\Z_2})$, it suffices to show that $\delta$ is zero, in which case $W$ appears with multiplicity one. By Lemma \ref{lem:ranktwo-hodge-h0} and
(\ref{eq:ranktwo-threeform-coefficient}), the representation
$\bigwedge^3V_2$ appears in $H^0(\mathbb{G},\mathcal{M})$.
By (\ref{eq:ranktwo-bott3}) and
(\ref{eq:ranktwo-threeforms-ses1}), the map $H^0(\mathbb{G},\mathcal{M})
\to H^0(\mathbb{G},\mathcal{N})$
is injective. Thus, $\delta=0$. It follows that $W$ appears with multiplicity
one in $\mathcal{H}^1(I\underline{\Omega}^3_{\Z_2})$. This completes the proof of the assertion about $\mathcal{H}^1(I\underline{\Omega}^3_{\Z_2})$.

Next, we show that $W$ appears in
$\mathcal{H}^1(\underline{\Omega}^3_{\Z_2})$.
As in the cases $p=1,2$, consider the distinguished triangle
\begin{equation}\label{eq:failure-local-triangle}
\operatorname{IC}^H_{\Z_2}(-c_2)[-c_2]
\longrightarrow
\mathbb{R}\Gamma_{\Z_2}(\mathcal{O}_{\X})
\longrightarrow C\overset{+1}{\longrightarrow}.
\end{equation}
The complex $C$ is the rational homology manifold defect and has cohomology supported inside $\Z_1$.

Taking the graded de Rham complexes and applying duality
as in the preceding sections, we obtain from
(\ref{eq:failure-local-triangle}) a distinguished triangle
\begin{equation}\label{eq:failure-comparison-triangle}
K\longrightarrow\underline{\Omega}^3_{\Z_2}
\longrightarrow I\underline{\Omega}^3_{\Z_2}
\overset{+1}{\longrightarrow}.
\end{equation}
Using Theorem~\ref{lem:local-cohom-twists} and Lemma~\ref{lem:jmax}, it can be shown that the cohomology of $K$ is built from shifts of $I\underline{\Omega}^q_{\Z_0}$ and $I\underline{\Omega}^q_{\Z_1}$, for $q\leq 2$. Since $\Z_0$ is the origin, $W$ does not appear in the cohomology of $I\underline{\Omega}^q_{\Z_0}$. By Lemma \ref{lem:rankone-no-wedge3}, $W$ does not appear in the cohomology of $I\underline{\Omega}^q_{\Z_1}$ for $q\leq 2$. Therefore, $W$ does not appear in the cohomology of $K$. By (\ref{eq:failure-comparison-triangle}), it follows that 
\[
[\mathcal{H}^1(\underline{\Omega}^3_{\Z_2} ):W]=[\mathcal{H}^1(I\underline{\Omega}^3_{\Z_2}):W]=1,
\]
as required. It remains to determine the supports. By Theorem \ref{Z1}(1),
we have
\[
\mathcal{H}^1(\underline{\Omega}^r_{\Z'_1})=0
\qquad\textnormal{for all }r\geq0.
\]
Lemma \ref{lem:inductiveSupp}(1) therefore gives
\[
\operatorname{Supp}
\bigl(\mathcal{H}^1(\underline{\Omega}^3_{\Z_2})\bigr)
\subseteq \Z_0.
\]
Since this sheaf is nonzero by the multiplicity calculation above,
its support is exactly $\Z_0$.

For the intersection Du Bois complex, recall from Section \ref{sec:inductive} that
\[
\Z_2\cap\X_1\cong \Z'_1\times E,
\qquad
E=\C^{m-1}\times\C^{n-1}\times\C^*.
\]
The product formula and Theorem \ref{Z1}(2) give
\[
\left.
\mathcal{H}^1(I\underline{\Omega}^3_{\Z_2})
\right|_{\Z_2\cap\X_1}
\cong
\bigoplus_{r+s=3}
\mathcal{H}^1(I\underline{\Omega}^r_{\Z'_1})
\boxtimes\Omega_E^s
\cong
\C_{\{0\}}\boxtimes\Omega_E^2,
\]
where $\C_{\{0\}}$ denotes the skyscraper sheaf at the origin
of $\Z'_1$. Since $\Omega_E^2$ is nonzero, this sheaf is
nonzero along the rank-one stratum. On the other hand,
$\mathcal{H}^1(I\underline{\Omega}^3_{\Z_2})$ vanishes on
the smooth rank-two stratum. Its $\GL$-equivariance and the
identity $\overline{O_1}=\Z_1$ therefore imply
$\operatorname{Supp}
\bigl(\mathcal{H}^1(I\underline{\Omega}^3_{\Z_2})\bigr)
=\Z_1$.
\end{proof}

\begin{proof}[Proof of Theorem \ref{thm:notpre3}]
We induct on $k\geq2$. The case $k=2$ follows from Proposition
\ref{prop:ranktwo-notpre3}. The inductive step follows from Lemma \ref{lem:inductiveSupp}.
\end{proof}

\section{Higher (intersection) Du Bois complexes}\label{sec:DBk}
As before, our standing assumption is $m\geq n>k>0$. The goal is to prove the following results:
\begin{theorem}\label{diagonal}The following statements hold:
    \begin{enumerate}
        \item $\mathcal{H}^q(I\underline{\Omega}^p_{\Z_k})=0$ for all $q>p$.
        \item $\cH^{d_k-p}(I\duBois_{\Z_{k}}^{p})=0$ for all $0\leq p<d_k$.
        \item $\cH^{q}(I\duBois_{\Z_{k}}^{p})=0$ if $p+q>d_k$.
        \item $\mathcal{H}^p(I\underline{\Omega}^{p}_{\Z_k})\neq 0$ if and only if $0\leq p\leq k(n-k)$.
    \item $\mathcal{H}^q(I\underline{\Omega}^{p}_{\Z_k})=0$ if $p\geq d_k-1$ and  $q\geq 1$. Moreover, we have that 
\[
\mathcal{H}^0(I\underline{\Omega}_{\Z_k}^{d_k-1})=\bigoplus_{\lambda=(\lambda_1\geq \cdots \geq \lambda_k\geq k-n)} \bigoplus_{\substack{\alpha\in \mathcal{P}(\mu,m,-1)\\ \beta\in \mathcal{P}(\nu,n,-1)\\ \alpha_m\neq k-1 \textnormal{ or }\beta_n\neq k-1 }} \mathbb{S}_{\alpha}(V_1)\otimes \mathbb{S}_{\beta}(V_2),
\]
where
\begin{equation}\label{eq:top-form-weights}
\mu=(\lambda+(n^k),k^{m-k}),
\qquad
\nu=(\lambda+(m^k),k^{n-k}).
\end{equation}
Moreover,
\begin{equation}
\mathcal{H}^0(I\underline{\Omega}_{\Z_k}^{d_k})\cong \omega_{\Z_k}
\cong
(\det V_1)^k \otimes (\det V_2)^k \otimes
\bigoplus_{\lambda\in\mathcal{P}_k}
\mathbb{S}_{\lambda}(V_1)
\otimes
\mathbb{S}_{\lambda+((m-n)^k)}(V_2).
\end{equation}

\end{enumerate}
\end{theorem}

\begin{theorem}\label{dbdiagonal} The following statements hold:
\begin{enumerate}
    \item $\cH^{q}(\duBois_{\Z_{k}}^{p})=0$ if $p+q>d_k$.
    \item If $d_k>3$ then $\cH^{d_k-3}(\duBois_{\Z_{k}}^{3})=0$.
\end{enumerate}
Moreover, we have that $I\underline{\Omega}^{p}_{\Z_k}\cong \underline{\Omega}^{p}_{\Z_k}$ for all $p\geq d_k-1$ (consequently the representation structures of $\cH^q(\underline{\Omega}^{p}_{\Z_k})$ for $p\geq d_k-1$ can be computed from the last part of Theorem \ref{diagonal}).
\end{theorem}

The last assertion of Theorem \ref{dbdiagonal} is straightforward:
\begin{lemma}\label{same}
For all $p\geq d_k-1$, we have
$I\underline{\Omega}^{p}_{\Z_k}\cong\underline{\Omega}^{p}_{\Z_k}.$
\end{lemma}
\begin{proof}
    Let $f:\Y \to \Z_k$ be the small resolution from Section \ref{sec:small}. We use the standard exact triangle where $E=f^{-1}(\Z_{k-1})_{\operatorname{red}}$  \cite[Proposition 4.11]{DB}:
    $$\underline{\Omega}^{p}_{\Z_k}\to \underline{\Omega}^{p}_{\Z_{k-1}}\oplus\mathbb{ R}f_*{\Omega}_{\Y}^p\to \mathbb{ R}f_*\underline{\Omega}_E^p\xrightarrow{+1}$$
    Since $f$ is a small resolution, we have $\dim E\leq d_k-2$. Combining this with $\codim_{\Z_k}(\Z_{k-1})\geq 3$, we obtain $\underline{\Omega}^{p}_{\Z_k}\cong \mathbb{ R}f_*{\Omega}_{\Y}^p$ for $p\geq d_k-1$, and the assertion follows from \eqref{eq:smallResolutionDB}.
\end{proof}

Let us prepare for the proof of Theorem \ref{diagonal}. We first need an auxiliary statement which we deduce from Bott's theorem: 
\begin{proposition}\label{q>p}
    Let $\mathbb{G}=\mathbb{G}(k,V_2)$. For every $\mu\in \mathcal{P}_k$, we have $H^q(\mathbb{G}, \Omega_{\mathbb{G}}^a\otimes \mathbb{S}_{\mu}\mathcal{Q}_2)=0$ for all $q>a$.
\end{proposition}
\begin{proof}
Since $\Omega^1_{\mathbb{G}}=\mathcal{Q}_2^{\ast}\otimes \mathcal{R}_2$, taking the $a$-th exterior power and using the skew Cauchy formula gives
$$\Omega_{\mathbb{G}}^a\otimes \mathbb{S}_{\mu}\mathcal{Q}_2=\left(\bigwedge^a(\mathcal{Q}_2^*\otimes\mathcal{R}_2)\right)\otimes \mathbb{S}_{\mu}\mathcal{Q}_2=\bigoplus_{\substack{\lambda\in \mathcal{P}_k\\\lambda_1\leq n-k\\|\lambda|=a}}\mathbb{S}_{\lambda}\mathcal{Q}_2^*\otimes\mathbb{S}_{\mu}\mathcal{Q}_2\otimes\mathbb{S}_{\lambda'}\mathcal{R}_2.$$ 
\begin{claim}\label{lr}
    For $\alpha\in \mathbb{Z}^k_{\operatorname{dom}}$, if $\mathbb{S}_{\alpha}\mathcal{Q}_2$ is an irreducible summand of $$\mathbb{S}_{\lambda}\mathcal{Q}_2^*\otimes\mathbb{S}_{\mu}\mathcal{Q}_2\left(=\mathbb{S}_{\lambda^{\vee}}\mathcal{Q}_2\otimes\mathbb{S}_{\mu}\mathcal{Q}_2\right),$$ then we have $\alpha_i\geq -\lambda_{k+1-i}$ for all $1\leq i\leq k$.
\end{claim} 
\begin{proof}
    According to Littlewood--Richardson rule \cite[Chapter 2]{weyman}, if $\delta$ is a partition, then every partition corresponding to a summand in $\mathbb{S}_{\delta}\otimes\mathbb{S}_{\mu}$ contains $\delta$. Twisting $\mathbb{S}_{\lambda^{\vee}}\mathcal{Q}_2\otimes\mathbb{S}_{\mu}\mathcal{Q}_2$ by $\det(\mathcal{Q}_2)^{\otimes \lambda_1}$, the Littlewood--Richardson rule gives that $$\alpha_i+\lambda_1\geq -\lambda_{k+1-i}+\lambda_1,$$ whence the assertion follows.
\end{proof}
We continue with the proof of Proposition \ref{q>p}. We are reduced to computing $H^q(\mathbb{S}_{\alpha}\mathcal{Q}_2\otimes\mathbb{S}_{\lambda'}\mathcal{R}_2)$, where $\alpha_i\geq -\lambda_{k+1-i}$ for all $1\leq i\leq k$. We use Bott's theorem applied to $\gamma=(\alpha,\lambda')$. Consider $$\gamma+\rho=(\alpha_1,\cdots,\alpha_k,\lambda_1',\cdots,\lambda_{n-k}')+(n-1,n-2,\cdots,0)=:(u_1,\cdots,u_k,v_1,\cdots,v_{n-k}).$$ Note that in the above, the two blocks in $\gamma+\rho$ are strictly decreasing. We are done already if $\gamma+\rho$ has repeated entries. Assuming all entries of $\gamma+\rho$ are distinct, let $\sigma$ be the permutation that sorts the entries of $\gamma+\rho$ in strictly decreasing order.

\begin{claim}
    $\ell(\sigma)=\#\left\{(i,j)\mid 1\leq i\leq k,\;1\leq j\leq n-k,\; u_i<v_j\right\}.$
\end{claim}

\begin{proof}
     For $b=(b_1,\cdots,b_n)\in \mathbb{Z}^n$ with distinct entries, let $\sigma_b$ be the permutation that sorts the entries of $b$ in strictly decreasing order. Define $o(b):=\#\left\{(i,j)\mid 1\leq i,j\leq n,\; i<j,\; b_i<b_j\right\}$. Note that if $\tilde{b}$ is obtained from $b$ by a simple transposition, 
     then $o(\tilde{b})$ differs from $o(b)$ by at most $1$, hence $\ell(\sigma_b)\geq o(b)$. Moreover, if $b$ is not dominant, then $b$ must have at least one pair of adjacent entries in the wrong order, and if $\tilde{b}$ is obtained by swapping them, then $o(\tilde{b})=o(b)-1$. Repeating the argument gives $o(b)\geq \ell(\sigma_b)$. Thus $o(b)=\ell(\sigma_b)$. The claim follows by applying this to $\gamma+\rho$ since the two blocks of $\gamma+\rho$ are strictly decreasing.
\end{proof}
Thus, to prove that $H^q(\mathbb{G}, \Omega_{\mathbb{G}}^a\otimes \mathbb{S}_{\mu}\mathcal{Q}_2)=0$ for all $q>a$ using Bott's theorem, we need to show $$\#\left\{(i,j)\mid 1\leq i\leq k,\;1\leq j\leq n-k,\; u_i<v_j\right\}\leq a.$$
Note that by setting $r=k+1-i$ and using Claim \ref{lr}, we have $$u_i<v_j\iff \alpha_i+(n-i)<\lambda'_j+n-(j+k)\implies \lambda_{k+1-i}+\lambda_j'>j+k-i\iff \lambda_r+\lambda_j'>r+j-1.$$
Thus $$\#\left\{(i,j)\mid 1\leq i\leq k,1\leq j\leq n-k, u_i<v_j\right\}\leq \#\left\{(r,j)\mid 1\leq r\leq k,1\leq j\leq n-k, \lambda_r+\lambda_j'>r+j-1\right\}.$$
We aim to show that the cardinality of the latter set, which we denote by $\mathcal{A}$, is bounded above by $a$.

Now we fix $j\geq 1$. If there is a box at the $(r,j)$-th spot of the Young diagram of $\lambda$ (i.e. in the $r$-th row and $j$-th column), then $1\leq j\leq \lambda_r$. This implies $1\leq r\leq \lambda_j'$. Together, this implies $\lambda_r+\lambda_j'\geq r+j$. 
On the other hand, if there is no box at the $(r,j)$-th spot of the Young diagram of $\lambda$, then $j>\lambda_r$ whence $r>\lambda_j'$. Consequently $\lambda_r+\lambda_j'< r+j$. Thus we deduce that in fact $|\mathcal{A}|=|\lambda|=a$ and we are done.
\end{proof}

We are now ready to provide the proof of Theorem \ref{diagonal}.

\begin{proof}[Proof of Theorem \ref{diagonal}]
(1) Let $f:\Y\to \Z_k$ be the small resolution from Section \ref{sec:small}, and let $\pi:\Y\to \mathbb{G}=\mathbb{G}(k,V_2)$ be the structure map. As before, we use the  sequence $$0\to \Omega_{\mathbb{G}}^1\otimes \operatorname{Sym}(V_1\otimes \mathcal{Q}_2)\to\pi_*\Omega_{\Y}^1\to(V_1\otimes \mathcal{Q}_2)\otimes \operatorname{Sym}(V_1\otimes \mathcal{Q}_2)\to 0.$$
Using the usual filtration of the exterior power of $\pi_*\Omega_{\Y}^1$, we see that it is enough to establish the vanishing $$H^q\left(\Omega_{\mathbb{G}}^a\otimes\bigwedge^b(V_1\otimes\mathcal{Q}_2)\otimes\operatorname{Sym}^d(V_1\otimes\mathcal{Q}_2)\right)=0\textrm{ if $a+b=p$ and $q>p$}.$$
Since the summands of $$\bigwedge^b(V_1\otimes\mathcal{Q}_2)\otimes\operatorname{Sym}^d(V_1\otimes\mathcal{Q}_2)$$ are $\mathbb{S}_{\mu}\mathcal{Q}_2$ with $\mu=(\mu_1\geq\mu_2\geq\cdots\geq\mu_k\geq 0)$ tensored with appropriate spaces, the required vanishing follows from Proposition \ref{q>p}.

(2) We recall from \cite[Lemma 4.1]{MP4} that the Hodge filtration on a Hodge module $M$ is generated at level $\beta$ if and only if $$\cH^0\Gr_{i-mn}^F\operatorname{DR}_{\X}(M)=0\textrm{ for all }i>\beta.$$ Applying this to $M=\operatorname{IC}^H_{\Z_k}$ and using the fact that the Hodge filtration on it is generated in level $c_k$ (the first nonzero level) \cite[Theorem 3.1]{perlmanraicu}, we have $$\cH^0(I\duBois_{\Z_k}^{mn-i}[d_k-mn+i])=0\textrm{ for all }i>c_k$$ which gives the desired vanishing by setting $p=mn-i$.

(3) Note that $\Gr_{-p}^F\operatorname{DR}_{\X}(\operatorname{IC}_{\Z_k}^H)$ is concentrated in non-positive degrees. Consequently $$\cH^q(I\duBois_{\Z_k}^p)=\cH^q\left(\Gr_{-p}^F\operatorname{DR}_{\X}(\operatorname{IC}_{\Z_k}^H)[p-d_k]\right)=\cH^{p+q-d_k}\left(\Gr_{-p}^F\operatorname{DR}_{\X}(\operatorname{IC}_{\Z_k}^H)\right)=0\textrm{ if }p+q-d_k>0$$ which gives the desired vanishing.

(4) 
Let $f:\Y\to\Z_k$ and
$\pi:\Y\to\mathbb{G}=\mathbb{G}(k,V_2)$ be as in
Section \ref{sec:small}, and let $i:\mathbb{G}\to\Y$
be the zero section. Since $\pi\circ i=\operatorname{id}_{\mathbb{G}}$,
pullback and restriction give maps
\[
\Omega^p_{\mathbb{G}}
\longrightarrow \pi_{\ast}\Omega^p_{\Y}
\longrightarrow \Omega^p_{\mathbb{G}}
\]
whose composition is the identity. Thus
$\Omega^p_{\mathbb{G}}$ is a direct summand of
$\pi_{\ast}\Omega^p_{\Y}$. Since $\pi$ is affine and $f$ is small, we have
\[
H^p(\mathbb{G},\pi_{\ast}\Omega^p_{\Y})
\cong H^p(\Y,\Omega^p_{\Y})
\cong
\mathcal{H}^p(I\underline{\Omega}^p_{\Z_k}),
\]
where the last isomorphism follows from
(\ref{eq:smallResolutionDB}) and the affineness of $\Z_k$.
We have (e.g. using Bott's theorem) that
\[
H^p(\mathbb{G},\Omega^p_{\mathbb{G}})\neq0
\qquad\textnormal{for }0\leq p\leq k(n-k).
\]
Since these spaces are direct summands of
$H^p(\mathbb{G},\pi_{\ast}\Omega^p_{\Y})$, the required
nonvanishing follows. Conversely, suppose that $p>k(n-k)=\dim\mathbb{G}$.
Since $\pi$ is affine, Grothendieck vanishing gives
\[
H^p(\Y,\Omega^p_{\Y})
\cong H^p(\mathbb{G},\pi_{\ast}\Omega^p_{\Y})=0.
\]
It follows that
$\mathcal{H}^p(I\underline{\Omega}^p_{\Z_k})=0$.

(5) The first assertion is a direct consequence of items (2) and (3). We now proceed to describe the representation structures of $\mathcal{H}^0(I\underline{\Omega}^{p}_{\Z_k})$ for $p=d_k-1$ and $p=d_k$. Suppose first that $p=d_k$. Writing $f:\Y\to \Z_k$ for the small resolution, since $\Z_k$ has rational singularities, we have $$I\underline{\Omega}^{d_k}_{\Z_k}\cong \mathbb{R}f_{\ast}\omega_{\Y}=\omega_{\Z_k}.$$ Applying \cite[Theorem~3.3]{raicu-weyman} to
$J_{\underline{0},k}=\C[\Z_k]$ and tensoring with $\omega_{\X}$
gives the $\GL$-decomposition of $\omega_{\Z_k}$.

When $p=d_k-1$ we have
\[
I\underline{\Omega}_{\Z_k}^{d_k-1}=\operatorname{Gr}^F_{-d_k+1}\operatorname{DR}_{\X}\left(\operatorname{IC}^H_{\Z_k}\right)[-1]=\left[\Omega^{mn-1}_{\X}\otimes F_{c_k}\left(\operatorname{IC}^H_{\Z_k}\right)\longrightarrow \omega_{\X}\otimes \operatorname{Gr}^F_{c_k+1}\left(\operatorname{IC}^H_{\Z_k}\right)\right],
\]
which is a complex
concentrated in degrees $0,1$. As discussed in the proof of (2), the Hodge filtration on $\operatorname{IC}^H_{\Z_k}$ is generated in level $c_k$ \cite[Theorem 3.1]{perlmanraicu}, we have \cite[Lemma 4.1]{MP4}
\[
\mathcal{H}^1(I\underline{\Omega}_{\Z_k}^{d_k-1})=0,
\]
and in the Grothendieck group of representations of $\GL$ we have
\[
\left[\mathcal{H}^0(I\underline{\Omega}_{\Z_k}^{d_k-1})\right]=\left[\Omega^{mn-1}_{\X}\otimes F_{c_k}\left(\operatorname{IC}^H_{\Z_k}\right)\right]-\left[ \omega_{\X}\otimes \operatorname{Gr}^F_{c_k+1}\left(\operatorname{IC}^H_{\Z_k}\right)\right].
\]
\color{black} We have the following descriptions (see \ref{eq:ic-hodge-character}):
\begin{equation}\label{t1}
\Omega^{mn-1}_{\X}=\mathcal{O}_{\X}\otimes_{\mathbb{C}} \mathbb{S}_{(n^{m-1},n-1)}(V_1)\otimes \mathbb{S}_{(m^{n-1},m-1)}(V_2),
\end{equation}
\begin{equation}\label{t2}
F_{c_k}\left(\operatorname{IC}^H_{\Z_k}\right)=\bigoplus_{\lambda=(\lambda_1\geq \cdots \geq \lambda_k\geq k-n)} \mathbb{S}_{(\lambda,(k-n)^{m-k})}(V_1)\otimes \mathbb{S}_{(\lambda,(k-m)^{n-k})}(V_2),
\end{equation}
\begin{equation}\label{t3}
\omega_{\X}=\mathcal{O}_{\X}\otimes_{\mathbb{C}} \mathbb{S}_{(n^m)}(V_1)\otimes \mathbb{S}_{(m^n)}(V_2),
\end{equation}
\begin{equation}\label{t4}
\operatorname{Gr}^F_{c_k+1}\left(\operatorname{IC}^H_{\Z_k}\right)=\bigoplus_{\lambda=(\lambda_1\geq \cdots \geq \lambda_k\geq k-n)} \mathbb{S}_{(\lambda,(k-n)^{m-k-1},k-n-1)}(V_1)\otimes \mathbb{S}_{(\lambda,(k-m)^{n-k-1},k-m-1)}(V_2).
\end{equation}
Therefore, combining \eqref{t2}, \eqref{t3}, and \eqref{t4}, we obtain
\[
\omega_{\X}\otimes \operatorname{Gr}^F_{c_k+1}\left(\operatorname{IC}^H_{\Z_k}\right)=\bigoplus_{\lambda=(\lambda_1\geq \cdots \geq \lambda_k\geq k-n)} \mathbb{S}_{(\lambda+(n^k),k^{m-k-1},k-1)}(V_1)\otimes \mathbb{S}_{(\lambda+(m^k),k^{n-k-1},k-1)}(V_2).
\]
Also, combining \eqref{t1} and \eqref{t2} we obtain
\small
\begin{equation*}
\begin{split}
\Omega^{mn-1}_{\X}\otimes F_{c_k}\left(\operatorname{IC}^H_{\Z_k}\right)
= & \bigwedge^{m-1}(V_1)\otimes \bigwedge^{n-1}(V_2)\otimes \left(\bigoplus_{\lambda=(\lambda_1\geq \cdots \geq \lambda_k\geq k-n)} \mathbb{S}_{(\lambda+(n-1)^k,(k-1)^{m-k})}(V_1)\otimes \mathbb{S}_{(\lambda+(m-1)^k,(k-1)^{n-k})}(V_2)\right)\\
= & V_1^{\ast}\otimes V_2^{\ast}\otimes \left(\bigoplus_{\lambda=(\lambda_1\geq \cdots \geq \lambda_k\geq k-n)} \mathbb{S}_{(\lambda+(n^k),k^{m-k})}(V_1)\otimes \mathbb{S}_{(\lambda+(m^k),k^{n-k})}(V_2)\right).
\end{split}
\end{equation*}
\normalsize
Writing $\mu$ and $\nu$ as in (\ref{eq:top-form-weights}),
Pieri's rule gives
\[
\Omega^{mn-1}_{\X}\otimes F_{c_k}\left(\operatorname{IC}^H_{\Z_k}\right)=\bigoplus_{\lambda=(\lambda_1\geq \cdots \geq \lambda_k\geq k-n)} \bigoplus_{\substack{\alpha\in \mathcal{P}(\mu,m,-1)\\ \beta\in \mathcal{P}(\nu,n,-1) }} \mathbb{S}_{\alpha}(V_1)\otimes \mathbb{S}_{\beta}(V_2).
\]

Comparing $\omega_{\X}\otimes \operatorname{Gr}^F_{c_k+1}\left(\operatorname{IC}^H_{\Z_k}\right)$ to $\Omega^{mn-1}_{\X}\otimes F_{c_k}\left(\operatorname{IC}^H_{\Z_k}\right)$, we obtain:
\[
\mathcal{H}^0(I\underline{\Omega}_{\Z_k}^{d_k-1})=\bigoplus_{\lambda=(\lambda_1\geq \cdots \geq \lambda_k\geq k-n)} \bigoplus_{\substack{\alpha\in \mathcal{P}(\mu,m,-1)\\ \beta\in \mathcal{P}(\nu,n,-1)\\ \alpha_m\neq k-1 \textnormal{ or }\beta_n\neq k-1 }} \mathbb{S}_{\alpha}(V_1)\otimes \mathbb{S}_{\beta}(V_2),
\]
as required.
\end{proof}

\begin{proof}[Proof of Theorem \ref{dbdiagonal}] (1) One uses Steenbrink Vanishing \cite[(4.1)]{St2} to deduce the assertion. Alternatively, one can use \eqref{psf} and Kodaira--Akizuki--Nakano Vanishing \cite[Th\'{e}or\`{e}me (5.1)]{GNAPGP}.

(2) As $\Z_k$ has pre-$2$-Du Bois singularities by Theorems \ref{Z1} and \ref{thm:db2}, this follows from \cite[Cor. 3.3]{PSV}.
\end{proof}

\section{Hodge, Ext and Symbolic Ext filtrations}\label{sec:fil}

In this section we write $S=\C[\X]$, and we write $I_{q+1}\subseteq S$ for the determinantal ideal of $(q+1)\times (q+1)$ minors, which is the defining ideal of $\Z_q$. The Ext and the Symbolic Ext filtrations $E_{\bullet}$ and $E_{(\bullet)}$ on local cohomology modules are defined as follows: $$E_kH_{\Z_q}^j(S):=\mathrm{Im}\left(\mathrm{Ext}^j_S(S/I_{q+1}^{k+1},S)\to H_{\Z_q}^j(S)\right),$$ 
$$E_{(k)}H_{\Z_q}^j(S):=\mathrm{Im}\left(\mathrm{Ext}^j_S(S/I_{q+1}^{(k+1)},S)\to H_{\Z_q}^j(S)\right).$$ 

The goal of this section is to prove the following:

\begin{theorem}\label{thm_f} The following statements hold for all $1\leq q\leq n-1$:
\begin{enumerate}
    \item $F_kH_{\Z_q}^j(S)\subseteq E_{(k)}H_{\Z_q}^j(S)=E_kH_{\Z_q}^j(S)$ for all $j,k$.
    \item $\sup\left\{k\mid F_pH_{\Z_q}^j(S)=E_pH_{\Z_q}^j(S)\textrm{ for all }j \textrm{ and for all }p\leq k\right\}=1$.
\end{enumerate}
\end{theorem}

We first compare the Ext and the Symbolic Ext filtrations. The following statement was suggested to us by Claudiu Raicu.

\begin{proposition}\label{symbext prop}
$E_kH_{\Z_p}^j(S)=E_{(k)}H_{\Z_p}^j(S)$ for all $k\geq 0$, $0\leq p\leq n-1$ and for all $j$.
\end{proposition}

By the results of \cite{raicu-regcoh}, the Ext modules relevant for the filtrations $E_k$ and $E_{(k)}$ can be described in terms of the following sets: for $1\leq q\leq n$ and $e\geq 1$ 
\begin{equation}
\mathcal{Z}_q^e:=\left\{({\lambda},l)\middle| \substack{0\leq l\leq q-1,\,\, {\lambda}\in\mathcal{P}_n,\,\, \lambda_1=\cdots=\lambda_{l+1}\leq e-1,\\|{\lambda}|+(e-\lambda_1)l+1\,\leq \, qe \,\leq \,|{\lambda}|+(e-\lambda_1)(l+1)}\right\},
\end{equation}
\begin{equation}
\mathcal{Z}_q^{(e)}:=\left\{({\lambda},q-1)\middle| \substack{{\lambda}\in\mathcal{P}_n,\,\, \lambda_1=\cdots=\lambda_{q},\\ \lambda_q+\lambda_{q+1}+\cdots+\lambda_n\leq e-1}\right\}.
\end{equation}
A little more precisely, by \cite[Theorem 3.2]{raicu-regcoh}, there are $\GL$-equivariant $S$-modules $J_{\mu,p}$ such that, for all $j\geq 0$, there are isomorphisms of $\GL$-representations
\begin{equation}
\operatorname{Ext}_S^j(S/I^e_{q+1},S)  \cong \bigoplus_{(\mu,p)\in \mathcal{Z}_{q+1}^e}  \operatorname{Ext}_S^j(J_{\mu,p},S),\quad \textnormal{and}\quad \operatorname{Ext}_S^j(S/I^{(e)}_{q+1},S)  \cong \bigoplus_{(\mu,p)\in \mathcal{Z}_{q+1}^{(e)}} \operatorname{Ext}_S^j(J_{\mu,p},S).
\end{equation}
There is a formula for the $\GL$-structure of $\operatorname{Ext}_S^j(J_{\mu,p},S)$ \cite[Theorem 3.3]{raicu-weyman}, which we recall below.

We observe the following.
\begin{lemma}\label{lem:ext-index-intersection}
$\mathcal{Z}_q^e\cap\mathcal{Z}_q^{(c_{q-1}\cdot e)}=\mathcal{Z}_q^{(e)}$ for all $1\leq q\leq n, e\geq 1$.
\end{lemma}
\begin{proof}
For ease of notation, we write $c:=c_{q-1}$. We first prove the containment ``$\supseteq$". Note that $\mathcal{Z}_q^{(e)}\subseteq \mathcal{Z}_q^{(e+1)}$ for all $e\geq 1$, whence $\mathcal{Z}_q^{(e)}\subseteq \mathcal{Z}_q^{(ce)}$. Now let $({\lambda},q-1)\in\mathcal{Z}_q^{(e)}$. Since $\lambda_q+\cdots+\lambda_n\leq e-1$, we clearly have $\lambda_q=\lambda_1\leq e-1$. Now $$|{\lambda}|+(e-\lambda_1)(q-1)+1=\lambda_q+\cdots+\lambda_n-e+1+qe\leq qe$$ and 
$$|{\lambda}|+(e-\lambda_1)q=qe+\lambda_q+\cdots+\lambda_n-\lambda_1=qe+\lambda_{q+1}+\cdots +\lambda_n\geq qe$$
whence $({\lambda},q-1)\in\mathcal{Z}_q^e$.

We now prove the containment ``$\subseteq$". Let $({\lambda},l)\in \mathcal{Z}_q^e\cap\mathcal{Z}_q^{(ce)}$. It follows immediately that $l=q-1$, $\lambda_1=\cdots=\lambda_q$ and $$|{\lambda}|+(e-\lambda_1)(q-1)+1\leq qe.$$
The above is equivalent to $|{\lambda}|\leq (q-1)\lambda_1+e-1$. But $|{\lambda}|=(q-1)\lambda_1+\lambda_q+\cdots+\lambda_n$ whence $\lambda_q+\cdots+\lambda_n\leq e-1$, i.e., $({\lambda},l)\in \mathcal{Z}_q^{(e)}$.
\end{proof}
\begin{proof}[Proof of Proposition \ref{symbext prop}]
The injections $I_{p+1}^{(c_p(k+1))}\subseteq I_{p+1}^{k+1}\subseteq I_{p+1}^{(k+1)}$ (see \cite[Theorem A]{ELS} for the first containment) give rise to the commutative diagram 
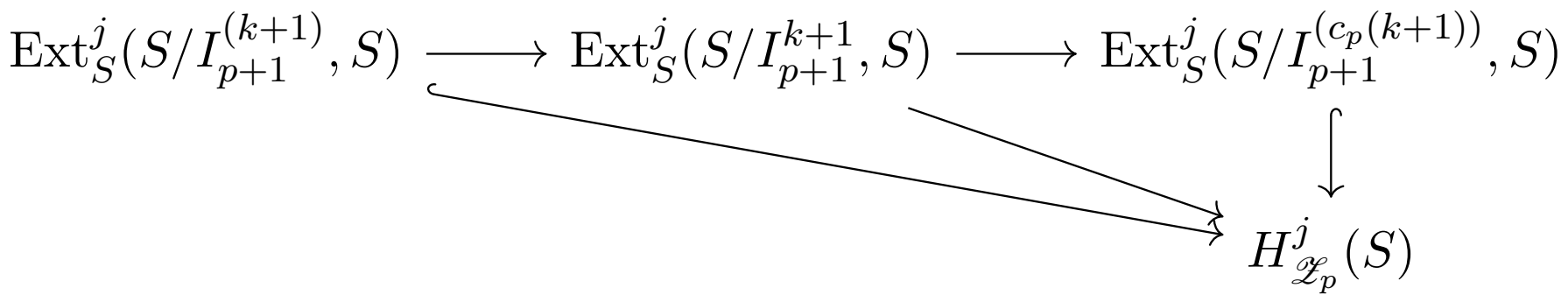
\[
\begin{tikzcd}
\textrm{Ext}^j_S(S/I_{p+1}^{(k+1)},S)\arrow[r]\arrow[drr, hook] & \textrm{Ext}^j_S(S/I_{p+1}^{k+1},S)\arrow[r]\arrow[dr] & \textrm{Ext}^j_S(S/I_{p+1}^{(c_p(k+1))},S)\arrow[d, hook]\\
   & & H_{\Z_p}^j(S)
\end{tikzcd}
\]
where the right vertical and the left-most diagonal maps are injective by \cite[Corollary 5.9]{raicu-regcoh}. Thus, we have $$ E_{(k)}H_{\Z_p}^j(S)\subseteq E_kH_{\Z_p}^j(S)\subseteq E_{(c_p(k+1)-1)}H_{\Z_p}^j(S).$$ 
On the other hand, Lemma \ref{lem:ext-index-intersection} combined with \cite[Theorem 3.2(3.4), Lemma 5.3 and Lemma 5.8]{raicu-regcoh} shows that $$E_{(k)}H_{\Z_p}^j(S)\cap E_{(c_p(k+1)-1)}H_{\Z_p}^j(S)=E_kH_{\Z_p}^j(S)$$ for every $k\geq 0$ and $0\leq p\leq n-1$, which finishes the proof. 
\end{proof}

Given $0\leq s\leq l\leq n-1$, set $$W(s,l):=\left\{\underline{t}=(t_1,\cdots,t_{n-l})\mid 0\leq s\leq t_1\leq\cdots\leq t_{n-l}\leq l\right\}.$$ For $s$ in the given range, $\underline{t}\in W(s,l)$ and $\underline{z}\in\mathcal{P}_n$ with $z_1=\cdots=z_{l+1}$, define  \begin{equation}W(\underline{z}, l;\underline{t},s)_j=\left\{{\lambda}\in W^s\Bigg\vert\begin{array}{l}
        mn-l^2-s(m-n)-2\sum t_i=j  \\
        \lambda_{t_i+i}=t_i-z_{n+1-i}-m\,\forall\, i=1,\cdots,n-l \\
        \lambda_n=l-z_{l+1}-m.
\end{array}\right\}.
\end{equation}

\begin{proof}[Proof of Theorem \ref{thm_f}]
(1) By Proposition \ref{symbext prop}, we just need to prove that $F_k\subseteq E_{(k)}$. By (\ref{e0}), the Hodge filtration on local cohomology has the following structure as a representation of $\GL$
\begin{equation}\label{eq:hodgeChar}
    F_k\mathcal{H}_{\Z_q}^j(S)= \bigoplus_{p=0}^q \bigoplus_{\substack{\lambda\in W^p\\ \lambda_{p+1}+\cdots +\lambda_n \geq -k+(p-q-c_p-j)/2}} \left(\mathbb{S}_{\lambda(p)}V_1\otimes \mathbb{S}_{\lambda}V_2\right)^{\oplus a_p^{j,q}},
\end{equation}
where $a_p^{j,q}$ is the multiplicity of $D_p$ as a simple composition factor of $H_{\Z_q}^j(S)$.

Let ${\lambda}\in W^p$ be such that $\mathbb{S}_{\lambda(p)}V_1\otimes \mathbb{S}_{\lambda}V_2$ occurs in $F_k\mathcal{H}_{\Z_q}^j(S)$ with multiplicity $b_{{\lambda}}(F_k^{j,q})\geq 1$. An important consequence of the formula (\ref{eq:hodgeChar}) is that $\mathbb{S}_{\lambda(p)}V_1\otimes \mathbb{S}_{\lambda}V_2$ does not appear in $\textrm{Gr}_l^F(\mathcal{H}_{\Z_q}^j(S))$ for $l>k$. On the other hand, by Proposition \ref{symbext prop} and \cite[Theorem 2.5]{raicu-regcoh}, we know that \begin{equation}\label{e:symbolicExtForm}
E_{(k)}\mathcal{H}_{\Z_q}^j(S)=\bigoplus\limits_{(\underline{z},q)\in \mathcal{Z}_{q+1}^{(k+1)}}\bigoplus\limits_{\substack{0\leq p\leq q\\\underline{t}\in W(p,q)}} \bigoplus_{\mu \in W(\underline{z},q;\underline{t},p)_j} \mathbb{S}_{\mu(p)}V_1\otimes \mathbb{S}_{\mu}V_2.    
\end{equation}
Since the Ext filtration is exhaustive, we can choose $e\gg0$
such that $E_{(e)}\mathcal{H}_{\Z_q}^j(S)$ contains the entire
$\lambda$-isotypic component. Let
$(\underline{z}',q)\in\mathcal{Z}_{q+1}^{(e+1)}$ and
$\underline{t}'\in W(p,q)$ be any pair such that
$\lambda\in W(\underline{z}',q;\underline{t}',p)_j$.
In order to prove the assertion, we need to show that $$z'_{q+1}+\cdots+ z'_n\leq k.$$ Let $s=n-q$ whence $1\leq s\leq n-1$. Since ${\lambda}\in W(\underline{z}',n-s;\underline{t}',p)_j$ by assumption, we have 
\begin{equation}\label{e2}
    mn-(n-s)^2-p(m-n)-2\left(\sum\limits_{i=1}^s t_i'\right)=j\implies \sum\limits_{i=1}^s t_i'=\frac{mn-(n-s)^2-p(m-n)-j}{2},
\end{equation}
\begin{equation}\label{e'3}
    \lambda_{t_i'+i}=t_i'-z'_{n+1-i}-m\,\textrm{ for all }\,1\leq i\leq s.
\end{equation}
Adding the individual equations of \eqref{e'3} and substituting the value of $\sum t'_i$ from \eqref{e2}, we obtain 
\begin{equation}\label{e3}
    \sum\limits_{i\geq n-s+1}z'_i=\frac{mn-(n-s)^2-p(m-n)-j}{2}-ms-\sum\limits_{i=1}^s\lambda_{t_i'+i}.
\end{equation}
To this end, recall that $b_{{\lambda}}(F_k^{j,n-s})\geq 1$ by assumption, whence using \eqref{eq:hodgeChar} we conclude
\begin{equation}\label{e4}
    \lambda_{p+1}+\cdots+\lambda_n\geq -k+\frac{p-n+s-j-c_p}{2}.
\end{equation}
Observe that $t_1'\geq p$ whence $t_i'+i\geq p+1$ for all $1\leq i\leq s$. Also note that the $(t_i'+i)$'s are pairwise distinct. Thus 
\begin{equation}\label{e5}
    \lambda_{p+1}+\cdots+\lambda_n\leq \sum\limits_{i=1}^s\lambda_{t_i'+i}+(p-m)(n-p-s),
\end{equation}
since $\lambda_{i}\leq p-m$ for $i\geq p+1$. Now, \eqref{e4} and \eqref{e5} combine to give 
\begin{equation}\label{e6}
    \sum\limits_{i=1}^s\lambda_{t_i'+i}\geq -k+\frac{p-n+s-j-c_p}{2}-(p-m)(n-p-s).
\end{equation}
Using \eqref{e3} and \eqref{e6}, we immediately see that it is enough to show the following inequality:
\begin{equation*}
    \frac{p-n+s-j-c_p}{2}-(p-m)(n-p-s)\geq \frac{mn-(n-s)^2-p(m-n)-j}{2}-ms,
\end{equation*}
which is equivalent to 
\begin{equation}
    s^2+s+(n-p)(n-p-2s-1)\geq 0.
\end{equation}
This is obvious as $s^2+s+(n-p)(n-p-2s-1)=(q-p)(q-p-1)$. Since the pair $(\underline{z}',\underline{t}')$ was arbitrary,
every copy of this irreducible already occurs in
$E_{(k)}\mathcal{H}_{\Z_q}^j(S)$. Thus
$F_k\mathcal{H}_{\Z_q}^j(S)
\subseteq E_{(k)}\mathcal{H}_{\Z_q}^j(S)$.

(2) Let us first prove that  
\begin{equation}\label{he}
E_{(1)}\mathcal{H}_{\Z_q}^j(S)\subseteq F_1\mathcal{H}_{\Z_q}^j(S).
\end{equation}
Let $\lambda$ be a dominant weight such that $\mathbb{S}_{\lambda(p)}V_1\otimes \mathbb{S}_{\lambda}V_2$ occurs in the expression of $E_{(1)}H_{\Z_q}^j(S)$ for some $0\leq p\leq q$. By \eqref{e:symbolicExtForm} there exists $$\underline{z}\in \cZ_{q+1}^{(2)},\textrm{ and }\underline{t}\in W(p,q)$$ such that ${\lambda}\in W(\underline{z},q;\underline{t},p)_j$. Note that $\underline{z}\in \cZ_{q+1}^{(2)}$ implies $\underline{z}\in\left\{(0^{n}),(1^{q+1},0^{n-q-1})\right\}$. 

\noindent{\it Case $1$:} when $\underline{z}=(1^{q+1},0^{n-q-1})$. Note that $\lambda\in W(\underline{z},q;\underline{t},p)$ implies $\lambda_n=q-1-m$. But $\lambda_n\leq\lambda_{p+1}\leq p-m$ whence $p\in \left\{q-1,q\right\}$. 

First assume $p=q-1$. If $1\leq i<n-q$, then $\lambda_{t_i+i}=t_i-z_{n+1-i}-m=t_i-m$. Since $\underline{t}\in W(p,q)$, we have $t_i\geq p$, whence $t_i+i\geq p+1$. Consequently $\lambda_{p+1}\leq p-m$ gives $t_i\leq p=q-1$. When $i=n-q$, we have $\lambda_{t_{n-q}+n-q}=t_{n-q}-1-m$. But $\lambda_{t_{n-q}+n-q}\geq \lambda_n=q-m-1$, which gives $t_{n-q}\geq q\implies t_{n-q}=q$. Thus $t=((q-1)^{n-q-1},q)$.  Consequently, if $q\leq n-2$, then $\lambda_{p+1}=\lambda_q=\lambda_{t_1+1}=q-1-m$ whence $\sum_{i=p+1}^n\lambda_i=-c_{q-1}$. If $q=n-1$, then $\lambda_{p+1}=\lambda_q\leq p-m$, but also $\lambda_{q}=\lambda_{n-1}\geq \lambda_n=q-m-1$ whence in this case also, we have $\sum_{i=p+1}^n\lambda_i=-c_{q-1}$. Thus, in this case, we have 
\begin{equation}\label{n1}
   p=q-1,\,\,\underline{t}=((q-1)^{n-q-1},q),\,\, \sum_{i=p+1}^n\lambda_i=-c_{q-1},\,\, j=c_{q-1}-3. 
\end{equation}

Now assume $p=q$. Then $\underline{t}=(q^{n-q})$. In this case, as before, it is straightforward to verify 
\begin{equation}\label{n2}
   p=q,\,\,\underline{t}=(q^{n-q}),\,\, \sum_{i=p+1}^n\lambda_i=-c_{q}-1,\,\, j=c_{q}. 
\end{equation}

\noindent{\it Case $2$:} when $\underline{z}=(0^{n})$. This is the easiest case, and in this case it is straightforward to verify 
\begin{equation}\label{n3}
   p=q,\,\,\underline{t}=(q^{n-q}),\,\, \sum_{i=p+1}^n\lambda_i=-c_{q},\,\, j=c_{q}. 
\end{equation}
Notice that \[
\frac{c_p+p-q-j}{2}=\begin{cases}
    1 & \textrm{if \eqref{n1} holds,}\\
    0 & \textrm{if \eqref{n2} or \eqref{n3} holds.}
\end{cases}
\]
It follows easily that $\lambda_{p+1}+\cdots +\lambda_n\geq -1+(p-q-c_p-j)/2$ and \eqref{he} follows by \eqref{eq:hodgeChar}. Thus by Proposition \ref{symbext prop} and part (1) of this theorem, we have $ F_1\mathcal{H}_{\Z_q}^j(S)=E_{1}\mathcal{H}_{\Z_q}^j(S).$ The proof of $F_0\mathcal{H}_{\Z_q}^j(S)=E_{0}\mathcal{H}_{\Z_q}^j(S)$ is analogous (alternatively, it follows from the fact that $\Z_q$ has Du Bois singularities \cite[Theorem C]{MP4}).

Now set $j=c_{q-1}-3$. We show that $F_{2}\mathcal{H}_{\Z_q}^j(S)\subsetneq E_{(2)}\mathcal{H}_{\Z_q}^j(S).$ For this, it is enough to exhibit ${\lambda}\in W^{n-s-1}$ (where $s=n-q$) such that the following properties hold:
\begin{itemize}
    \item[(a)] there exist $(\underline{z}, n-s)\in\mathcal{Z}_{n-s+1}^{(3)}$ and $\underline{t}\in W(n-s-1,n-s)$ for which ${\lambda}\in W(\underline{z},n-s;\underline{t},n-s-1)_j$,
    \item[(b)] $\lambda_{n-s}+\cdots+\lambda_n\leq -3+\frac{-1-j-c_{n-s-1}}{2}$.
\end{itemize}
Define $\underline{z}$, $\underline{t}$ as follows: $$z_1=\cdots=z_{n-s+1}=2,\, z_{n-s+2}=\cdots=z_n=0,$$
$$t_1=\cdots=t_{s-1}=n-s-1,\, t_s=n-s.$$ 
Choose any ${\lambda}\in W^{n-s-1}$ with the property: $$\lambda_{n-s}=\cdots=\lambda_{n-2}=n-s-m-1,\, \lambda_{n-1}=\lambda_n=n-s-m-2.$$
It is easy to verify that $\underline{z}$, $\underline{t}$, and ${\lambda}$ give us the required object that we were looking for.
\end{proof}

\section*{Acknowledgments}
We thank Claudiu Raicu for suggesting the statement of Proposition \ref{symbext prop}, and we thank Mircea Musta\c{t}\u{a} for suggesting the approach described in Remark \ref{mircea}. We also thank Bradley Dirks and Sebasti\'{a}n Olano for many conversations about the material presented above, and for sharing their preprints \cite{CDOf, CDOs}.  

This project has its origin in the Spring School ``Singularities in Ann Arbor'' held at the University of Michigan in May 2024, and benefited significantly from the AIM Workshop ``Higher Du Bois and higher rational singularities'' in October 2024, and ``Special Session on Riemann-Hilbert and Singularities of Algebraic Varieties'' at the AMS 2026 Spring Eastern Sectional meeting at Boston College. The authors thank the organizers and participants of these conferences for helpful conversations. 

HK would like to thank Mircea Musta\c{t}\u{a} for various conversations and suggestions. Finally, DR wishes to thank the Department of Mathematics of the  University of Alabama (Tuscaloosa) for its warm hospitality and the vibrant working atmosphere while visiting MP in October 2026 during the final stage of the project.

\section*{AI disclosure} ChatGPT \cite{AI} is used for reference searching, proofreading, and error-correcting purposes.

\end{document}